\documentclass[11pt]{article}
\usepackage[margin=1in]{geometry}
\usepackage{amsmath,amssymb,amsthm}
\usepackage{graphicx,booktabs,xcolor}
\usepackage[round,authoryear]{natbib}
\usepackage{titletoc}
\usepackage[hidelinks]{hyperref}

\newenvironment{keywords}{\par\noindent\textit{Keywords:} }{\par}
\newcommand{\kappatot}{\kappa_{\mathrm{tot}}}
\newcommand{\kappatothat}{\widehat{\kappa}_{\mathrm{tot}}}
\newcommand{\Var}{\text{var}}
\newcommand{\Cov}{\text{cov}}

\newcommand{\R}{\mathbb{R}}
\newcommand{\E}{\mathbb{E}}
\newcommand{\Pp}{\mathbb{P}}
\newcommand{\1}{\mathbf{1}}
\newcommand{\as}{\mathrm{a.s.}}
\newcommand{\cF}{\mathcal{F}}
\newcommand{\oplusm}{\mathbin{\oplus}}
\newtheorem{theorem}{Theorem}
\newtheorem{lemma}{Lemma}
\newtheorem{corollary}{Corollary}
\newtheorem{proposition}{Proposition}
\theoremstyle{definition}
\newtheorem{definition}{Definition}
\newtheorem{assumption}{Assumption}
\newtheorem{remark}{Remark}
\newtheorem{example}{Example}
\title{Estimating the total parent intensity of a superposition of Neyman--Scott cluster processes from the pair correlation function at the origin}
\author{{\large KONSTANTINOS FLORAKIS\thanks{Corresponding author.}}\\[-1pt]
\parbox{0.94\textwidth}{\centering\small MICS laboratory -- CentraleSup\'elec -- Universit\'e Paris-Saclay, 3 Rue Joliot Curie, 91190 Gif-sur-Yvette, France; Cybeletech, 2 Rue Chaintron, 92120 Montrouge, France.\\\texttt{konstantinos.florakis@centralesupelec.fr}}\\[7pt]
{\large V\'ERONIQUE LETORT}\\[-1pt]
\parbox{0.94\textwidth}{\centering\small MICS laboratory -- CentraleSup\'elec -- Universit\'e Paris-Saclay, 3 Rue Joliot Curie, 91190 Gif-sur-Yvette, France.\\\texttt{veronique.lechevalier@centralesupelec.fr}}\\[7pt]
{\large GILLES FA\"Y}\\[-1pt]
\parbox{0.94\textwidth}{\centering\small MICS laboratory -- CentraleSup\'elec -- Universit\'e Paris-Saclay, 3 Rue Joliot Curie, 91190 Gif-sur-Yvette, France.\\\texttt{gilles.fay@centralesupelec.fr}}\\[7pt]
{\large SAMIS TREVEZAS}\\[-1pt]
\parbox{0.94\textwidth}{\centering\small Department of Mathematics, National and Kapodistrian University of Athens, Panepistimiopolis, 15784 Athens, Greece; MICS laboratory -- CentraleSup\'elec -- Universit\'e Paris-Saclay, 3 Rue Joliot Curie, 91190 Gif-sur-Yvette, France.\\\texttt{strevezas@math.uoa.gr}}}
\date{}
\makeatletter
\AtBeginDocument{\@ifundefined{r@fig:lidar_projection}{\newlabel{fig:lidar_projection}{{1}{3}{Plan-view projection of LiDAR points over a forest area. The greyscale gradient represents point height, ranging from light grey for lower points to black for higher points}{figure.1}{}}
\newlabel{sec:model_and_preliminaries}{{2}{4}{Model and assumptions}{section.2}{}}
\newlabel{eq:pcf_neymann-scott}{{1}{4}{Preliminaries}{equation.1}{}}
\newlabel{ass:same_scale_family}{{1}{5}{}{assumption.1}{}}
\newlabel{ass:scaling}{{2}{5}{}{assumption.2}{}}
\newlabel{lem:superposed_scale_family}{{1}{5}{}{lemma.1}{}}
\newlabel{eq:g_general}{{2}{5}{}{equation.2}{}}
\newlabel{eq:g_simplified}{{3}{6}{}{equation.3}{}}
\newlabel{sec:identification_at_the_origin}{{3}{6}{Identification at the origin}{section.3}{}}
\newlabel{ass:phi0_smooth}{{3}{6}{}{assumption.3}{}}
\newlabel{rem:sobolev_identification}{{2}{6}{}{remark.2}{}}
\newlabel{thm:sumkappa}{{1}{6}{}{theorem.1}{}}
\newlabel{rem:local_autocorrelation}{{4}{7}{}{remark.4}{}}
\newlabel{sec:est_g0}{{4}{7}{Estimating \texorpdfstring {$g(0)$ and $g^{\prime \prime }(0)$}{g(0) and g''(0)}}{section.4}{}}
\newlabel{sec:kernel_framework}{{4.1}{7}{Kernel framework on the half-line}{subsection.4.1}{}}
\newlabel{ass:kernel_moments}{{4}{8}{}{assumption.4}{}}
\newlabel{eq:rectangular_boundary_kernel}{{4}{8}{}{equation.4}{}}
\newlabel{sec:edge_corrected_pcf}{{4.2}{9}{Edge-corrected kernel estimators of the PCF}{subsection.4.2}{}}
\newlabel{eq:gA_corr}{{5}{9}{Area-transformed estimator and boundary correction at \texorpdfstring {$0$}{0}}{equation.5}{}}
\newlabel{sec:local_lnear_estimation_area_scale}{{4.4}{10}{Local-linear estimation on the area scale}{subsection.4.4}{}}
\newlabel{eq:taylor_g}{{6}{10}{Local-linear estimation on the area scale}{equation.6}{}}
\newlabel{eq:ll_fit}{{7}{10}{Local-linear estimation on the area scale}{equation.7}{}}
\newlabel{eq:ghat0_ghatpp0}{{8}{10}{Local-linear estimation on the area scale}{equation.8}{}}
\newlabel{sec:strong_consistency}{{4.5}{10}{Strong consistency of \texorpdfstring {$\widehat g(0)$}{hat g(0)} and \texorpdfstring {$\widehat g''(0)$}{hat g''(0)}}{subsection.4.5}{}}
\newlabel{prop:uniform_area_rates}{{1}{11}{}{proposition.1}{}}
\newlabel{eq:oracle_stochastic_rate}{{9}{11}{}{equation.9}{}}
\newlabel{eq:oracle_bias_rate}{{10}{11}{}{equation.10}{}}
\newlabel{eq:normalizer_rate}{{11}{11}{}{equation.11}{}}
\newlabel{eq:actual_total_rate}{{12}{11}{}{equation.12}{}}
\newlabel{rem:fixed_interval_rates}{{9}{11}{}{remark.9}{}}
\newlabel{prop:strong_consistency_origin}{{2}{11}{}{proposition.2}{}}
\newlabel{sec:est_kappatot}{{5}{12}{Consistency and asymptotic normality of \texorpdfstring {$\kappatothat $}{the total parent intensity estimator}}{section.5}{}}
\newlabel{eq:kappatot_hat}{{13}{12}{Consistency and asymptotic normality of \texorpdfstring {$\kappatothat $}{the total parent intensity estimator}}{equation.13}{}}
\newlabel{thm:kappatot_hat_consistency}{{2}{12}{}{theorem.2}{}}
\newlabel{rem:mean_scale_sensitivity}{{11}{12}{}{remark.11}{}}
\newlabel{rem:calibration_of_constant}{{12}{12}{}{remark.12}{}}
\newlabel{cor:thomas_rates}{{1}{13}{}{corollary.1}{}}
\newlabel{eq:thomas_rate_g0}{{14}{13}{}{equation.14}{}}
\newlabel{eq:thomas_rate_gpp0}{{15}{13}{}{equation.15}{}}
\newlabel{eq:thomas_rate_kappatot}{{16}{13}{}{equation.16}{}}
\newlabel{sec:origin_clt}{{5.1}{13}{Asymptotic normality}{subsection.5.1}{}}
\newlabel{eq:origin_profiles}{{17}{13}{Asymptotic normality}{equation.17}{}}
\newlabel{eq:origin_centres}{{18}{14}{Asymptotic normality}{equation.18}{}}
\newlabel{eq:origin_se}{{19}{14}{Asymptotic normality}{equation.19}{}}
\newlabel{thm:origin_clt}{{3}{14}{}{theorem.3}{}}
\newlabel{eq:origin_joint_clt}{{20}{14}{}{equation.20}{}}
\newlabel{rem:clt_design_scope}{{13}{14}{}{remark.13}{}}
\newlabel{rem:clt_window_shape}{{14}{15}{}{remark.14}{}}
\newlabel{sec:amse_area_direct}{{6}{15}{AMSE-inspired heuristic choice of the fitting radius}{section.6}{}}
\newlabel{eq:kappatot_aR_def}{{21}{15}{AMSE-inspired heuristic choice of the fitting radius}{equation.21}{}}
\newlabel{rem:higher_order_polynomial}{{15}{16}{}{remark.15}{}}
\newlabel{sec:bandwidth}{{6.1}{17}{Bandwidth choice}{subsection.6.1}{}}
\newlabel{sec:simulation}{{7}{17}{Simulation study}{section.7}{}}
\newlabel{sec:discussion}{{8}{18}{Discussion and extensions}{section.8}{}}
\bibcite{baddeley2025improved}{{1}{2025}{{Baddeley et~al.}}{{Baddeley, Davies \& Hazelton}}}
\bibcite{baddeley2022fundamental}{{2}{2022}{{Baddeley et~al.}}{{Baddeley, Davies, Hazelton, Rakshit \& Turner}}}
\bibcite{baddeley2015spatial}{{3}{2015}{{Baddeley et~al.}}{{Baddeley, Rubak \& Turner}}}
\bibcite{baddeley2000interaction}{{4}{2000}{{Baddeley et~al.}}{{Baddeley, M{\o }ller \& Waagepetersen}}}
\bibcite{chiu2013stochastic}{{5}{2013}{{Chiu et~al.}}{{Chiu, Stoyan, Kendall \& Mecke}}}
\bibcite{daley2003introduction1}{{6}{2003}{{Daley \& Vere-Jones}}{{}}}
\bibcite{fan2018local}{{7}{1996}{{Fan \& Gijbels}}{{}}}
\bibcite{fiksel1988edge}{{8}{1988}{{Fiksel}}{{}}}
\bibcite{guan2007lscv}{{9}{2007}{{Guan}}{{}}}
\bibcite{heinrich2014central}{{10}{2014}{{Heinrich \& Klein}}{{}}}
\bibcite{heinrich1997strong}{{11}{1997}{{Heinrich \& Liebscher}}{{}}}
\bibcite{illian2008statistical}{{12}{2008}{{Illian et~al.}}{{Illian, Penttinen, Stoyan \& Stoyan}}}
\bibcite{jalilian2018fast}{{13}{2018}{{Jalilian \& Waagepetersen}}{{}}}
\bibcite{jones1996simple}{{14}{1996}{{Jones \& Foster}}{{}}}
\bibcite{jones1993simple}{{15}{1993}{{Jones}}{{}}}
\bibcite{moller2003statistical}{{16}{2003}{{M{\o }ller \& Waagepetersen}}{{}}}
\bibcite{stoyan1994fractals}{{17}{1994}{{Stoyan \& Stoyan}}{{}}}
\bibcite{tanaka2014identification}{{18}{2014}{{Tanaka \& Ogata}}{{}}}
\bibcite{tanaka2008parameter}{{19}{2008}{{Tanaka et~al.}}{{Tanaka, Ogata \& Stoyan}}}
\bibcite{wand1991transformations}{{20}{1991}{{Wand et~al.}}{{Wand, Marron \& Ruppert}}}
\newlabel{fig:simulation-main}{{2}{21}{Panel (a), from the nested-window experiment, shows the median absolute relative error of $\kappatothat $ against window side on a logarithmic vertical scale, together with empirical 10th--90th pathwise percentiles. At each window side, the curves and their intervals are offset horizontally for visibility. Colour denotes $K$; degree-two and degree-four local polynomials are represented by solid lines with filled circles and dot-dashed lines with open circles, respectively. Panel (b), from the near-Poisson experiment, shows the percentage of problematic cases for the practical degree-two estimator using the estimated bandwidth and AMSE-selected $c_R$. For each true $\kappatot $, the stacked bar separates failed estimates from computable but non-positive estimates. Panels (c) and (d), from the stable-window experiment, show, respectively, the relative bias and relative root mean squared error of the practical degree-two estimator against the true total parent intensity. In these panels, $K$ is encoded by colour and point symbol (square, triangle, or diamond) and $c_\mu $ by line type (solid for $c_\mu = 300$ and dashed for $c_\mu = 900$)}{figure.2}{}}
\newlabel{sm:rate_assumptions}{{S1.1}{24}{Conditions for the strong uniform rates}{subsection.supp.1.1}{}}
\newlabel{ass:windows_edge}{{S1.1}{24}{Windows and edge correction}{assumption.supp.1.1}{}}
\newlabel{eq:edge_unbiasedness}{{S1.1}{24}{Windows and edge correction}{equation.supp.1.1}{}}
\newlabel{eq:edge_bounds}{{S1.2}{24}{Windows and edge correction}{equation.supp.1.2}{}}
\newlabel{rem:general_windows_rates}{{3}{25}{}{remark.supp.1.3}{}}
\newlabel{def:absolute_regularity}{{S1.5}{25}{Absolute regularity}{definition.supp.1.5}{}}
\newlabel{ass:mixing_moments}{{S1.2}{25}{Absolute regularity or $\beta $-mixing, moments, and product densities}{assumption.supp.1.2}{}}
\newlabel{eq:local_moment}{{S1.3}{25}{Absolute regularity or $\beta $-mixing, moments, and product densities}{equation.supp.1.3}{}}
\newlabel{eq:rho2_bound}{{S1.4}{25}{Absolute regularity or $\beta $-mixing, moments, and product densities}{equation.supp.1.4}{}}
\newlabel{example:thomas_superposition_mixing_bound_rate}{{S1.1}{26}{}{example.supp.1.1}{}}
\newlabel{ass:kernel_appendix}{{S1.3}{26}{Kernel and smoothing range}{assumption.supp.1.3}{}}
\newlabel{eq:fitting_inside_boundary}{{S1.5}{26}{Kernel and smoothing range}{equation.supp.1.5}{}}
\newlabel{ass:blocking}{{S1.4}{27}{Blocking sequence}{assumption.supp.1.4}{}}
\newlabel{eq:sn_definition}{{S1.6}{27}{Conditions for the strong uniform rates}{equation.supp.1.6}{}}
\newlabel{eq:qn_definition}{{S1.7}{27}{Conditions for the strong uniform rates}{equation.supp.1.7}{}}
\newlabel{ass:scale_compatibility}{{S1.5}{28}{Compatibility of smoothing and fitting scales}{assumption.supp.1.5}{}}
\newlabel{sm:proof_of_superposed_scale_family_lemma}{{S2}{28}{Proof of Lemma~\ref {lem:superposed_scale_family}}{section.supp.2}{}}
\newlabel{eq:pcf_g_i}{{S2.1}{28}{Proof of Lemma~\ref {lem:superposed_scale_family}}{equation.supp.2.1}{}}
\newlabel{appendix:fuk_nagaev}{{S3}{28}{The Fuk--Nagaev inequality}{section.supp.3}{}}
\newlabel{lem:fuk_nagaev}{{S3.1}{28}{Fuk--Nagaev inequality}{lemma.supp.3.1}{}}
\newlabel{eq:fuk_nagaev}{{S3.1}{28}{Fuk--Nagaev inequality}{equation.supp.3.1}{}}
\newlabel{Appendix:independent_block_approximation}{{S4}{29}{Independent approximation of separated blocks}{section.supp.4}{}}
\newlabel{eq:block_definition}{{S4.1}{29}{Independent approximation of separated blocks}{equation.supp.4.1}{}}
\newlabel{prop:independent_block_approximation}{{S4.1}{29}{Independent-block approximation}{proposition.supp.4.1}{}}
\newlabel{eq:independent_block_approximation}{{S4.2}{29}{Independent-block approximation}{equation.supp.4.2}{}}
\newlabel{eq:block_beta_bound}{{S4.3}{30}{Independent approximation of separated blocks}{equation.supp.4.3}{}}
\newlabel{Appendix:proof_proposition_uniform_area_rates}{{S5}{30}{Proof of Proposition~\ref {prop:uniform_area_rates}}{section.supp.5}{}}
\newlabel{eq:area_identity}{{S5.1}{30}{Expectation and uniform bias}{equation.supp.5.1}{}}
\newlabel{eq:oracle_expectation}{{S5.2}{31}{Expectation and uniform bias}{equation.supp.5.2}{}}
\newlabel{eq:block_sum}{{S5.3}{31}{Block decomposition}{equation.supp.5.3}{}}
\newlabel{eq:coupling_cost}{{S5.4}{31}{Block decomposition}{equation.supp.5.4}{}}
\newlabel{eq:mesh_definition}{{S5.5}{31}{Discretization and oscillation envelope}{equation.supp.5.5}{}}
\newlabel{eq:cover_number}{{S5.6}{31}{Discretization and oscillation envelope}{equation.supp.5.6}{}}
\newlabel{eq:oscillation_envelope}{{S5.7}{32}{Discretization and oscillation envelope}{equation.supp.5.7}{}}
\newlabel{eq:Y_mean_bound}{{S5.8}{32}{Mean, variance, and moment bounds}{equation.supp.5.8}{}}
\newlabel{eq:Y_variance_bound}{{S5.9}{32}{Mean, variance, and moment bounds}{equation.supp.5.9}{}}
\newlabel{eq:Y_gamma_bound}{{S5.10}{32}{Mean, variance, and moment bounds}{equation.supp.5.10}{}}
\newlabel{eq:X_variance_bound}{{S5.11}{32}{Mean, variance, and moment bounds}{equation.supp.5.11}{}}
\newlabel{eq:X_gamma_bound}{{S5.12}{32}{Mean, variance, and moment bounds}{equation.supp.5.12}{}}
\newlabel{eq:X_variance_sum}{{S5.13}{34}{Mean, variance, and moment bounds}{equation.supp.5.13}{}}
\newlabel{eq:X_moment_sum}{{S5.14}{34}{Mean, variance, and moment bounds}{equation.supp.5.14}{}}
\newlabel{eq:Y_mean_sum}{{S5.15}{34}{Mean, variance, and moment bounds}{equation.supp.5.15}{}}
\newlabel{eq:Y_variance_sum}{{S5.16}{34}{Mean, variance, and moment bounds}{equation.supp.5.16}{}}
\newlabel{eq:Y_moment_sum}{{S5.17}{34}{Mean, variance, and moment bounds}{equation.supp.5.17}{}}
\newlabel{eq:Y_mean_small}{{S5.18}{34}{Mean, variance, and moment bounds}{equation.supp.5.18}{}}
\newlabel{eq:master_probability_bound}{{S5.19}{36}{Fuk--Nagaev bound and summability}{equation.supp.5.19}{}}
\newlabel{Appendix:proof_of_consistency_origin}{{S6}{37}{Proof of Proposition~\ref {prop:strong_consistency_origin}}{section.supp.6}{}}
\newlabel{example:thomas_rates}{{S7.1}{39}{Finite superposition of Thomas processes}{example.supp.7.1}{}}
\newlabel{eq:s7_rates}{{S7.1}{40}{Bandwidth and blocking sequences for Thomas processes}{equation.supp.7.1}{}}
\newlabel{Appendix:amse_derivation}{{S8}{40}{Derivation of the AMSE criterion}{section.supp.8}{}}
\newlabel{sec:higher_degree_consistency}{{S9}{43}{Consistency for higher-degree local polynomial fits}{section.supp.9}{}}
\newlabel{prop:higher_degree_consistency}{{S9.1}{43}{Higher-degree local polynomial consistency}{proposition.supp.9.1}{}}
\newlabel{supp_sec:simulations}{{S10}{44}{Detailed simulation study}{section.supp.10}{}}
\newlabel{tab:supp-common-settings}{{S1}{45}{Computational choices for the point-estimation experiments}{table.supp.1}{}}
\newlabel{tab:supp-experiment-grids}{{S2}{46}{Experiment-specific parameter grids. Unless stated otherwise, the offspring means satisfy $\mu _i=c_\mu \sigma _i^2$}{table.supp.2}{}}
\newlabel{supp_sec:stable_window_experiment}{{S10.2}{46}{Stable window experiment}{subsection.supp.10.2}{}}
\newlabel{fig:supp-core-bias}{{S1}{47}{Relative bias of the practical estimator in the stable-window experiment, shown against six complementary descriptions of the 18 design settings. Points are Monte Carlo summaries, with $K$ encoded by colour and $c_\mu $ by plotting symbol. Lines connect matched design sequences where applicable, and the horizontal zero line denotes the absence of bias}{figure.supp.1}{}}
\newlabel{supp_sec:bias_explaination}{{S10.3}{47}{Bias under incomplete component recovery}{subsection.supp.10.3}{}}
\newlabel{fig:supp-core-rmse}{{S2}{48}{Relative root mean squared error of the practical estimator in the stable-window experiment, shown against six complementary descriptions of the 18 design settings. Points are Monte Carlo summaries, with $K$ encoded by colour and $c_\mu $ by plotting symbol. Lines connect matched design sequences where applicable}{figure.supp.2}{}}
\newlabel{supp_sec:fixed_kappatot_experiment}{{S10.4}{49}{Fixed total parent intensity}{subsection.supp.10.4}{}}
\newlabel{fig:supp-fixed-kappa-total-performance}{{S3}{51}{Relative RMSE and relative bias of $\kappatothat $ under the fully practical selector in the fixed-total-parent-intensity experiment, plotted against the number of components $K$. The total parent intensity is $\kappatot =0.2$ in every cell. Colours and symbols distinguish $c_\mu =300$ and $c_\mu =900$. Each point is based on $500$ replicates, with no estimation failures}{figure.supp.3}{}}
\newlabel{supp_sec:nested_windows}{{S10.5}{51}{Nested windows and polynomial degree}{subsection.supp.10.5}{}}
\newlabel{fig:supp-fixed-kappa-total-min-mu}{{S4}{52}{The fixed-total-parent-intensity results plotted against the minimum component offspring mean $\min _i\mu _i$. The panels show relative RMSE and relative bias under the fully practical selector. Colours and symbols distinguish $c_\mu =300$ and $c_\mu =900$. These are the same six design settings shown in Fig.~\ref {fig:supp-fixed-kappa-total-performance}, with the horizontal axis changed to expose the association between performance and the weakest component offspring mean}{figure.supp.4}{}}
\newlabel{fig:supp-degree-errors}{{S5}{53}{Nested-window absolute relative errors for the degree-two (upper) and degree-four (lower) Taylor estimators. Columns correspond to $K=1,2,3,5$ and rows to $g(0)$, $g''(0)$, and $\kappatot $. Points and curves are medians over $500$ nested trajectories, and vertical intervals are empirical pathwise 10th--90th percentiles. Colours indicate combinations of estimated or oracle choices for bandwidth and fitting radius. Each method has a small fixed horizontal offset about the plotted window side to make overlapping intervals visible}{figure.supp.5}{}}
\newlabel{supp_sec:rmse_ratios_across_experiments}{{S10.6}{54}{RMSE ratio across experiments}{subsection.supp.10.6}{}}
\newlabel{fig:supp-selector-degree}{{S6}{55}{Selector and polynomial-degree sensitivity. The upper display reports median absolute relative errors for the degree-two estimator at $L=40$, crossing the data-selected and oracle-PCF bandwidths with the plug-in AMSE and oracle-$\kappatot $-MSE fitting radii. The lower display reports paired pathwise absolute-error ratios as a function of $L$. Curves are medians and vertical intervals are empirical 10th--90th percentiles. Values below one favour degree four, whereas one indicates equal absolute error. In the lower panel, each method has a small fixed horizontal offset about the plotted window side to make overlapping intervals visible}{figure.supp.6}{}}
\newlabel{fig:supp-degree-rmse-ratio}{{S7}{56}{Degree-four/degree-two RMSE ratios, computed from the same paired nested trajectories within each target, window side, and selector combination. Values below one indicate a lower RMSE for degree four}{figure.supp.7}{}}
\newlabel{supp_sec:assumption_violations}{{S10.7}{56}{Deviations from Scaling Assumption~\ref {ass:scaling}}{subsection.supp.10.7}{}}
\newlabel{fig:simulation-scaled-ratios}{{S8}{57}{Nested-window normalized-error diagnostics for the degree-two estimator. Rows correspond to $\theta =g(0)$, $\theta =g''(0)$, and $\theta =\kappatot $, and columns to $K\in \{1,2,3,5\}$. Curves show the median of $|\theta -\widehat \theta |/r_\theta (L)$ against window side, with empirical 10th--90th pathwise percentiles. Colour distinguishes the four combinations obtained by crossing the data-selected and oracle bandwidths with AMSE $\widehat c_R^\star $ and oracle $c_R^\star $. Each method has a small fixed horizontal offset about the plotted window side to make overlapping intervals visible}{figure.supp.8}{}}
\newlabel{tab:supp-selector-efficiency}{{S3}{58}{Ratio of the RMSE of $\kappatothat $ under the practical combination of the least-squares-CV bandwidth and AMSE $\widehat c_R^\star $ to its RMSE under the oracle-PCF bandwidth and oracle $c_R^\star $, summarized across design settings}{table.supp.3}{}}
\newlabel{supp_sec:estimating_shape_constant_experiment}{{S10.8}{58}{Estimating \texorpdfstring {$C_0^2/C_2$}{C0\string ^2/C2}}{subsection.supp.10.8}{}}
\newlabel{tab:supp-assumption-violations}{{S4}{59}{Assumption-violation experiment for the practical degree-two estimator using the data-selected bandwidth and AMSE $\widehat c_R^\star $. Structural bias is the pseudo-target minus $\kappatot $; the last two columns concern estimation of $\kappatot $}{table.supp.4}{}}
\newlabel{fig:supp-shape-calibration}{{S9}{60}{Calibration of the shape constant $C_0^2/C_2$ by offspring family, component count, selector combination, window side, and $c_\mu $. Points show Monte Carlo bias and RMSE, with point symbols distinguishing $c_\mu =400$ and $c_\mu =1200$. Six absolute bias values and one RMSE value exceeded their respective upper Tukey fences. We omitted these points from the display only}{figure.supp.9}{}}
\newlabel{supp_sec:near_poisson_experiment}{{S10.9}{60}{Near Poisson}{subsection.supp.10.9}{}}
\newlabel{supp_sec:correctly_specified_thomas_experiment}{{S10.10}{61}{Correctly specified Thomas benchmark}{subsection.supp.10.10}{}}
\newlabel{supp_sec:clt_coverage}{{S10.11}{61}{Normal approximation and interval coverage}{subsection.supp.10.11}{}}
\newlabel{tab:supp-clt-coverage}{{S5}{62}{Empirical coverage and median width of nominal $95\%$ normal intervals with deterministic tuning. Each setting uses 500 independent replicates. Coverage is calculated over the finite intervals. Shapiro--Wilk tests use the studentized errors centred at $\kappa _n^\circ $, with Holm adjustment across the six settings}{table.supp.5}{}}
\newlabel{fig:supp-near-poisson-failures}{{S10}{63}{Near-Poisson failure fractions and reasons against true parent intensity. The display excludes regular experiments, in which failures were absent or negligible}{figure.supp.10}{}}
\newlabel{fig:supp-near-poisson-sensitivity}{{S11}{64}{Near-Poisson sensitivity for the one-component Thomas-process experiment. The lower horizontal labels give the total parent intensity $\kappatot $ and the upper labels give the corresponding $g(0)-1$. Failure and nonpositive-estimate fractions use linear vertical scales; conditional relative RMSE uses a logarithmic vertical scale and is calculated only from computable estimates. All finite relative-RMSE summaries are shown; one method and design combination has no relative-RMSE value because no estimate was computable}{figure.supp.11}{}}
\newlabel{fig:supp-thomas-benchmark}{{S12}{65}{Relative RMSE for four selector combinations of $\kappatothat $ and the correctly specified Thomas minimum-contrast estimator in four one-component scenarios. Dashed vertical lines give the Thomas minimum-contrast RMSE in each panel. The horizontal axis is logarithmic. Relative RMSE is calculated from computable estimates}{figure.supp.12}{}}
\newlabel{fig:supp-clt-histograms}{{S13}{66}{Histograms of the studentized errors centred at $\kappa _n^\circ $ for the six settings. Each histogram uses 500 replicates. The dashed curve is the standard normal density}{figure.supp.13}{}}
\newlabel{fig:supp-clt-qq}{{S14}{67}{Normal Q--Q plots of the same studentized errors. The dashed line is the identity line, and the reference quantiles are from the standard normal distribution}{figure.supp.14}{}}
\newlabel{Appendix:origin_clt}{{S11}{68}{Proof of Theorem~\ref {thm:origin_clt}}{section.supp.11}{}}
\newlabel{lem:clt_sobolev}{{S11.1}{68}{}{lemma.supp.11.1}{}}
\newlabel{lem:clt_density_graph}{{S11.2}{68}{}{lemma.supp.11.2}{}}
\newlabel{eq:clt_pair_statistic}{{S11.1}{68}{Expectation and factorial cumulants of the pair sum}{equation.supp.11.1}{}}
\newlabel{eq:clt_translation}{{S11.2}{68}{Expectation and factorial cumulants of the pair sum}{equation.supp.11.2}{}}
\newlabel{eq:clt_pair_expectation}{{S11.3}{69}{Expectation and factorial cumulants of the pair sum}{equation.supp.11.3}{}}
\newlabel{lem:clt_pair_moments}{{S11.3}{69}{}{lemma.supp.11.3}{}}
\newlabel{eq:clt_factorial_cumulants}{{S11.4}{69}{}{equation.supp.11.4}{}}
\newlabel{eq:clt_cumulant_mass}{{S11.5}{69}{}{equation.supp.11.5}{}}
\newlabel{sec:clt_covariance}{{S11.4}{69}{Covariance and normal limit}{subsection.supp.11.4}{}}
\newlabel{lem:clt_connected_cumulants}{{S11.4}{69}{}{lemma.supp.11.4}{}}
\newlabel{eq:clt_ordinary_cumulant}{{S11.6}{69}{}{equation.supp.11.6}{}}
\newlabel{lem:clt_pair_covariance}{{S11.5}{70}{}{lemma.supp.11.5}{}}
\newlabel{eq:clt_pair_covariance}{{S11.7}{70}{}{equation.supp.11.7}{}}
\newlabel{eq:clt_pair_joint_limit}{{S11.8}{70}{Covariance and normal limit}{equation.supp.11.8}{}}
\newlabel{eq:clt_profile_moments}{{S11.9}{70}{Joint limit for the fitted coefficients}{equation.supp.11.9}{}}
\newlabel{eq:clt_deterministic_joint}{{S11.10}{71}{Joint limit for the fitted coefficients}{equation.supp.11.10}{}}
\newlabel{eq:clt_mean_bounds}{{S11.11}{71}{Joint limit for the fitted coefficients}{equation.supp.11.11}{}}
\newlabel{eq:clt_coefficient_orders}{{S11.12}{71}{Joint limit for the fitted coefficients}{equation.supp.11.12}{}}
\newlabel{sec:proof_clt_sobolev}{{S11.7}{72}{Proof of Lemma~\ref {lem:clt_sobolev}}{subsection.supp.11.7}{}}
\newlabel{sec:proof_clt_density_graph}{{S11.8}{72}{Proof of Lemma~\ref {lem:clt_density_graph}}{subsection.supp.11.8}{}}
\newlabel{sec:proof_clt_pair_moments}{{S11.9}{72}{Proof of Lemma~\ref {lem:clt_pair_moments}}{subsection.supp.11.9}{}}
\newlabel{sec:proof_clt_connected_cumulants}{{S11.10}{73}{Proof of Lemma~\ref {lem:clt_connected_cumulants}}{subsection.supp.11.10}{}}
\newlabel{eq:clt_diagram_integral}{{S11.13}{73}{Proof of Lemma~\ref {lem:clt_connected_cumulants}}{equation.supp.11.13}{}}
\newlabel{eq:clt_profile_norms}{{S11.14}{73}{Proof of Lemma~\ref {lem:clt_connected_cumulants}}{equation.supp.11.14}{}}
\bibcite{supp-baddeley2025}{{1}{2025}{{Baddeley et~al.}}{{Baddeley, Davies \& Hazelton}}}
\newlabel{sec:proof_clt_pair_covariance}{{S11.11}{74}{Proof of Lemma~\ref {lem:clt_pair_covariance}}{subsection.supp.11.11}{}}
\bibcite{supp-baddeley2022}{{2}{2022}{{Baddeley et~al.}}{{Baddeley, Davies, Hazelton, Rakshit \& Turner}}}
\bibcite{supp-baddeley2015}{{3}{2015}{{Baddeley et~al.}}{{Baddeley, Rubak \& Turner}}}
\bibcite{supp-chiu2013}{{4}{2013}{{Chiu et~al.}}{{Chiu, Stoyan, Kendall \& Mecke}}}
\bibcite{supp-daley2003}{{5}{2003}{{Daley \& Vere-Jones}}{{}}}
\bibcite{supp-fuk1971}{{6}{1971}{{Fuk \& Nagaev}}{{}}}
\bibcite{supp-guan2007}{{7}{2007}{{Guan}}{{}}}
\bibcite{supp-heinrich1997}{{8}{1997}{{Heinrich \& Liebscher}}{{}}}
\bibcite{supp-illian2008}{{9}{2008}{{Illian et~al.}}{{Illian, Penttinen, Stoyan \& Stoyan}}}
\bibcite{supp-jalilian2016higher}{{10}{2016}{{Jalilian}}{{}}}
\bibcite{supp-moller2003}{{11}{2003}{{M{\o }ller \& Waagepetersen}}{{}}}
\bibcite{supp-ripley1977}{{12}{1977}{{Ripley}}{{}}}
\bibcite{supp-tukey1977}{{13}{1977}{{Tukey}}{{}}}
}{}}
\makeatother
\begin{document}
\maketitle
\begin{abstract}
For a finite superposition of independent Neyman--Scott cluster processes with Poisson offspring, we identify the total parent intensity from the value and curvature of the pair correlation function at the origin. The identification assumes a common offspring-scale family with a known shape factor and a mean cluster size proportional to the squared spatial scale; it does not require separate estimation of the latent components. We estimate the identifying functional using a boundary-corrected area-based pair-correlation estimator and local polynomial extrapolation. As the observation window expands, we derive almost-sure uniform convergence rates for the pair correlation estimator near the origin and establish strong consistency of the estimator of total parent intensity. For deterministic bandwidths and fitting radii, we prove joint asymptotic normality of the fitted value and derivative on the area scale. This gives an explicit standard error and, under suitable bandwidth conditions, asymptotically valid confidence intervals for total parent intensity. With deterministic tuning, empirical coverage of nominal 95\% intervals ranged from 94.4\% to 96.4\% in the heterogeneous Thomas simulations. We also examine the accuracy of point estimates when the bandwidth is chosen via cross-validation and the fitting radius is chosen using an approximate mean squared error criterion.
\end{abstract}

\section{Introduction and motivation}

The pair correlation function (PCF) $g(r)$ is a key second-order summary for spatial point processes.
Kernel estimators of $g(r)$ are widely used, but classical fixed-bandwidth estimators can be unstable for small interpoint distances, especially near $r=0$ \citep{illian2008statistical,baddeley2015spatial}.

Recently, \citet{baddeley2025improved} introduced an \emph{area-transformed} kernel estimator for the PCF, together with a boundary correction on the positive half-line.
Under Poisson approximations, for fixed bandwidth $h$, they demonstrate that the standard ``divide-by-$r$" estimator \citep{fiksel1988edge, stoyan1994fractals} has unbounded bias and variance as $r\to 0$, the ``divide-by-$d_{ij}$" variant \citep{guan2007lscv} has unbounded variance as $r\to 0$, while the new area-based estimator has finite mean and variance in the limit $r\to 0$. Under certain assumptions, the total parent intensity ($\kappatot$), i.e. the sum of all parent intensities, of the superposition of $K$ Neyman--Scott cluster processes can be expressed in terms of $g(0)$ and $g^{\prime\prime}(0)$. Obtaining reliable inference for such quantities requires explicit handling of the boundary $r=0$.

\begin{figure}
    \centering
    \includegraphics[width=0.9\linewidth]{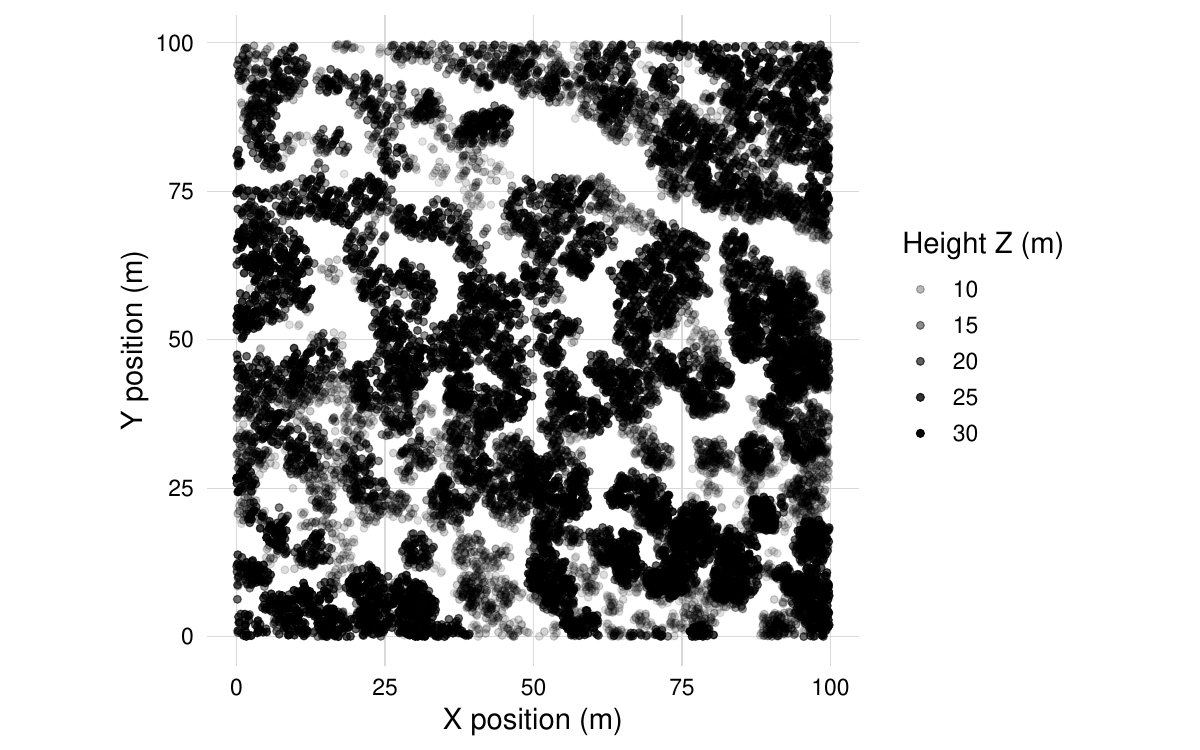}
    \caption{Plan-view projection of LiDAR points over a forest area. The greyscale gradient represents point height, ranging from light grey for lower points to black for higher points.}
    \par\smallskip\noindent\textit{Alt text:} A plan-view point cloud
    shows several rounded groups of LiDAR returns. Greyscale indicates
    return height, with darker points representing higher returns.
    \label{fig:lidar_projection}
\end{figure}

Our motivation for studying this problem arises from Light Detection and Ranging (LiDAR) observations of forested areas. LiDAR acquisitions produce three-dimensional point clouds that, when projected onto a two-dimensional plane, yield images such as that shown in Fig.~\ref{fig:lidar_projection}. This naturally raises the question: ``How many trees are represented in this image?'' By treating the original tree locations as parent points and the corresponding LiDAR returns as offspring points, the problem can be related to a superposition of Neyman--Scott cluster processes. Then, estimating the expected number of trees in a region reduces to estimating $\kappatot$. We use LiDAR as a motivating representation rather than as an empirically validated application of the model.

Let component $i$ represent trees with parent intensity $\kappa_i$, mean number of LiDAR returns $\mu_i$, and characteristic spatial scale $s_i$. Our central identifying hypothesis is
\begin{equation*}
    \mu_i = c_\mu \, s_i ^2, \qquad i = 1,\ldots,K,
\end{equation*}
for some common $c_\mu>0$. Since $s_i^2$ represents a characteristic crown-area scale, this condition assumes a common mean return density per unit crown area, without requiring returns to be uniformly distributed within crowns. Under this restriction and suitable smoothness of the common offspring kernel, the total parent intensity is identified by
\begin{equation*}
    \kappatot \propto \frac{g^{\prime\prime}(0)}{(g(0) - 1)^2},
\end{equation*}
up to a constant determined by the common offspring profile and given in Section~\ref{sec:identification_at_the_origin}. It may also be estimated from calibration regions with known parent intensity, provided that the identifying restriction and shape factor are shared and the calibration uncertainty is accounted for.

Our focus is on clustered processes for which $1<g(0)<\infty$ and the radial curvature at the origin exists. The smoothness needed for identification is distinguished below from the stronger conditions used for convergence rates. The methodology is not designed for repulsive models, for which $g(0)<1$, nor for cases where $g$ has a singularity at $r=0$.

Statistical inference in a parametric setting for the superposition of \textit{two} Thomas processes, a special case of the Neyman–Scott model, has been studied by \citet{tanaka2008parameter} and \citet{tanaka2014identification}. We do not attempt to recover all latent component parameters; instead, we target $\kappatot$ for an arbitrary, fixed number $K$ of superposed Neyman--Scott components that share the common scale-family structure.

The identity reduces the estimation of total parent intensity to estimating a boundary value and a derivative. To the best of our knowledge, we give the first explicit almost-sure uniform convergence rates for the area-based pair correlation estimator of \citet{baddeley2025improved} with boundary correction. Under the conditions of Remark~\ref{rem:fixed_interval_rates}, the bounds extend to any fixed area-scale interval $[0,A]$. Applying them on a shrinking neighbourhood of the origin gives strong consistency of the fitted value and derivative. Their joint normal limit under deterministic tuning yields a standard error for the estimated total parent intensity and specifies when a confidence interval can be centred on the estimator without bias correction. We examine interval coverage under these conditions and propose a fitting-radius criterion based on approximate mean squared error. We evaluate point-estimation error when both tuning parameters are selected from the data. Extensive proofs and complementary simulation studies can be found in the Supplementary Material.

\section{Model and assumptions}
\label{sec:model_and_preliminaries}
\subsection{Preliminaries}

Let $X$ be a simple stationary point process on $\mathbb{R}^2$ with counting measure
$N(\cdot)$ and intensity $\lambda>0$, so that
\begin{equation*}
\mathbb{E}\{N(B)\}=\lambda |B|,
\qquad
B\in\mathcal{B}_b(\mathbb{R}^2),
\end{equation*}
where $\mathcal B_b(\mathbb R^2)$ is the collection of bounded Borel sets of $\mathbb R^2$ and $|\cdot|$ denotes Lebesgue measure.

Assume that the second-order factorial moment measure admits a full product density $\rho_2$. Thus,
\begin{equation*}
\mathbb{E}\!\left[
\sum_{x,y\in X}^{\neq}
\mathbf{1}_A(x)\mathbf{1}_B(y)
\right]
=
\int_A\int_B \rho_2(x,y)\,\mathrm{d}y\,\mathrm{d}x,
\qquad
A,B\in\mathcal{B}_b(\mathbb{R}^2),
\end{equation*}
where $\sum^{\neq}$ denotes the sum over ordered distinct pairs. For stationary $X$, write $\rho_2^{\mathrm{red}}(v)$ for the reduced product density, so that
\begin{equation*}
\rho_2(x,y)=\rho_2^{\mathrm{red}}(y-x)=\lambda^2 g(y-x),
\qquad x\neq y,
\end{equation*}
where $g$ is the pair correlation function (PCF). If $X$ is also isotropic, then $g(z)$ depends only on $r=\|z\|$, and we write $g(z)=g(r)$
\citep{daley2003introduction1,moller2003statistical,illian2008statistical,chiu2013stochastic}.

We consider Neyman--Scott processes with a homogeneous Poisson parent process $\Phi$ of intensity $\kappa>0$. Each parent $z\in\Phi$ generates
$M_z\sim\mathrm{Poisson}(\mu)$ offspring, with independent displacements
$U_{z,1},\ldots,U_{z,M_z}$ having density $f$ on $\mathbb{R}^2$; all clusters are independent. The observed process consists of the points $z+U_{z,j}$ and has intensity $\lambda=\kappa\mu$. Its PCF is
\begin{equation}\label{eq:pcf_neymann-scott}
g(z)
=
1+\frac{1}{\kappa}\,(f*\widetilde f)(z),
\qquad
\widetilde f(z):=f(-z),
\qquad
z\in\mathbb{R}^2,
\end{equation}

where
\begin{equation*}
(f*\widetilde f)(z)
=
\int_{\mathbb{R}^2} f(u)f(u-z)\,\mathrm{d}u.
\end{equation*}
If $f$ is isotropic, then the PCF is radial
\citep{baddeley2022fundamental}.

The Thomas process is the special case with isotropic Gaussian displacement density
\begin{equation*}
f(u)
=
\frac{1}{2\pi\sigma^2}
\exp\!\left(-\frac{\|u\|^2}{2\sigma^2}\right),
\qquad \sigma>0.
\end{equation*}
It is stationary and isotropic, with
\begin{equation*}
g(z)
=
1+\frac{1}{4\pi\kappa\sigma^2}
\exp\!\left(-\frac{\|z\|^2}{4\sigma^2}\right).
\end{equation*}
See \citet{moller2003statistical,baddeley2022fundamental}.

\subsection{Superposition model and second-order structure}

Let $K \in \mathbb{N}_{\ge 1}$. We observe a superposition $X$ of $K$ Neyman--Scott independent components $X_i$, with associated counting measures $N_i$, defined by the counting measure
\begin{equation*}
N=\sum_{i=1}^K N_i.
\end{equation*}
Component $i$ has intensity $\lambda_i=\kappa_i\mu_i$, where $\kappa_i>0$ is the parent intensity and $\mu_i>0$ is the mean offspring
number.
\begin{assumption}\label{ass:same_scale_family}
    The offspring displacement density is given by
    \begin{equation*}
    f_i(x)=s_i^{-2}f_0(x/s_i),
    \qquad
    s_i>0,
    \end{equation*}
    where $f_0$ is an isotropic probability density in $L^2(\mathbb{R}^2)$ and $s_i$ is the spatial
    scale of the $i$th component.
\end{assumption}
\begin{remark}
    The scale family generator density $f_0$ could be known or unknown to the practitioner. Both cases are discussed in the sequel.
\end{remark}

Although the total intensity of the superposition is $\lambda=\sum_{i=1}^K \lambda_i$, our target is the total intensity of the latent parent points
\begin{equation*}
\kappatot:=\sum_{i=1}^K \kappa_i.
\end{equation*}
In our motivational example (Fig.~\ref{fig:lidar_projection}), $\kappatot$ represents the intensity of trees (parents). Since first-order structure yields only the combination $\lambda=\sum_{i=1}^K \kappa_i\mu_i$, recovering $\kappatot$ requires additional structure. This motivates the following structural assumption, which couples mean cluster size and spatial scale.
\begin{assumption}\label{ass:scaling}
There exists an unknown constant $c_\mu>0$ such that
\begin{equation*}
\mu_i=c_\mu\,s_i^2,
\qquad
i=1,\ldots, K.
\end{equation*}
\end{assumption}
In two dimensions, the relation $\mu_i \propto s_i^2$ means that the mean number of offspring points scales with area, with a common proportionality constant across components.  Its role is to make the curvature ratio proportional to $\kappatot$ with a component-invariant shape factor. A related assumption appears in Example 5 of \cite{tanaka2008parameter}, where the proportionality is with respect to $s_i$ instead of $s_i^2$.

Since $f_0$ is isotropic, so is $f_0 * \widetilde{f}_0$. We denote its radial profile by
\begin{equation*}
\phi_0(r):=(f_0 * \widetilde{f}_0)(z),
\qquad
\|z\|=r.
\end{equation*}
Since $f_0\in L^2(\mathbb{R}^2)$, the convolution $f_0 * \widetilde{f}_0$ is continuous, so the representation below extends continuously to $r=0$. The next lemma gives a representation of the PCF of a superposed process $X$. See also \citet{illian2008statistical,baddeley2022fundamental}. The proof is included in Supplementary Section~\ref{sm:proof_of_superposed_scale_family_lemma}.

\begin{lemma}\label{lem:superposed_scale_family}
For the superposed process $X$, the PCF satisfies
\begin{equation}\label{eq:g_general}
g(r)-1
=
\sum_{i=1}^K
\left(\frac{\lambda_i}{\lambda}\right)^2
\frac{1}{\kappa_i s_i^2}\,\phi_0(r/s_i),
\qquad
r\ge 0.
\end{equation}
Under Assumption~\ref{ass:scaling}, this reduces to
\begin{equation}\label{eq:g_simplified}
g(r)-1
=
\frac{c_\mu^2}{\lambda^2}
\sum_{i=1}^K \kappa_i s_i^2\,\phi_0(r/s_i).
\end{equation}
\end{lemma}

Equation~\eqref{eq:g_simplified} is the second-order representation used below to identify
and estimate $\kappatot$.

\section{Identification at the origin}
\label{sec:identification_at_the_origin}

The following assumption concerns the local smoothness of $\phi_0$.
\begin{assumption}\label{ass:phi0_smooth}
The function $\phi_0$ is twice continuously differentiable in a neighbourhood of $0$ in $[0,\infty)$ and satisfies
\[
\phi_0'(0)=0,\qquad C_0:=\phi_0(0)>0,\qquad C_2:=\phi_0''(0)<0.
\]
Thus $\phi_0(r)=C_0+C_2r^2/2+o(r^2)$ as $r\downarrow0$.
\end{assumption}
\begin{remark}\label{rem:sobolev_identification}
A sufficient analytic condition is $f_0\in H^1(\mathbb R^2)$, where $H^1$ consists of square-integrable functions with square-integrable weak first derivatives. Second derivatives of the autocorrelation are convolutions of these first derivatives and are continuous by translation continuity in $L^2$ and the Cauchy-Schwarz inequality. Isotropy then gives
\[
C_0=\int_{\mathbb R^2}f_0^2(x)\,dx,\qquad
C_2=-\frac{1}{2}\int_{\mathbb R^2}\|\nabla f_0(x)\|^2\,dx.
\]
A density on $\mathbb R^2$ cannot be constant almost everywhere, so $C_2<0$. An even $C^4$ extension of $\phi_0$ is sufficient for twice continuous differentiability on the area scale, but is not needed for identification.
\end{remark}
When the shape ratio $C_0^2/C_2$ is known, the following identity determines $\kappatot$ from $g(0)$ and $g^{\prime\prime}(0)$.
\begin{theorem}\label{thm:sumkappa}
Under Assumptions \ref{ass:same_scale_family}--\ref{ass:phi0_smooth}, the total parent intensity satisfies
\begin{equation*}
\kappatot
=
\frac{C_0^2}{C_2}\,
\frac{g^{\prime\prime}(0)}{\{g(0)-1\}^2},
\end{equation*}
where $g(0):=\lim_{r\downarrow 0} g(r)$ and $g^{\prime\prime}(0):=\lim_{r\downarrow 0} g^{\prime\prime}(r)$.
\end{theorem}
\begin{proof}
Evaluating \eqref{eq:g_simplified} at $r=0$ gives
\begin{equation*}
g(0)-1
=
\frac{c_\mu^2}{\lambda^2}\sum_{i=1}^K \kappa_i s_i^2\,C_0
=
\frac{c_\mu\,C_0}{\lambda},
\end{equation*}
since $\lambda=c_\mu\sum_i \kappa_i s_i^2$.
Differentiating \eqref{eq:g_simplified} twice and evaluating at $r=0$ yields
\begin{equation*}
g^{\prime\prime}(0)=\frac{c_\mu^2}{\lambda^2}\sum_{i=1}^K \kappa_i\,C_2,
\end{equation*}
because $\left.\frac{d^2}{dr^2}\phi_0(r/s_i)\right|_{r=0}=\frac{C_2}{s_i^2}$. Eliminating $c_\mu$ gives the stated identity.
\end{proof}
\begin{remark}
    An interpretation follows by writing
    \begin{equation*}
    \bar s^2
    =
    \sum_{i=1}^K
    \frac{\kappa_i}{\kappatot}s_i^2,
    \end{equation*}
    for the characteristic cluster-area scale.
    Since $\kappatot$ is the number of parents per unit area,
    $\kappatot\bar s^2$ represents, up to a shape-dependent constant,
    the expected number of parents in an area of characteristic cluster
    size. Accordingly, $\{g(0)-1\}^{-1} \propto \kappatot\bar s^2$ measures this quantity, whereas $g^{\prime\prime}(0)/\{g(0)-1\} \propto 1 / \bar s^2$ measures the inverse characteristic cluster area. Their product therefore converts ``parents per cluster-sized area" into ``parents per unit area", yielding $\kappatot$ up to the shape constant. Both of these representations are possible because of Assumption~\ref{ass:scaling}.
\end{remark}
\begin{remark}\label{rem:local_autocorrelation}
The proof shows that Assumption~\ref{ass:same_scale_family} is stronger than necessary. Writing $\phi_i(r)=(f_i*\widetilde f_i)(z)$ for $\|z\|=r$, the conclusion of Theorem~\ref{thm:sumkappa} only requires
\begin{equation*}
\phi_i(0)=\frac{C_0}{s_i^2},
\qquad
\phi_i^{\prime\prime}(0)=\frac{C_2}{s_i^4},
\qquad i=1,\ldots,K,
\end{equation*}
for known constants $C_0$ and $C_2$. We nevertheless adopt the common scale-family assumption because it provides a more direct and interpretable description of the relationship among the component-specific offspring densities. The normal limit in Theorem~\ref{thm:origin_clt} also holds under these local autocorrelation conditions when each $f_i\in H^1(\R^2)$ and the mean-scale relation in Assumption~\ref{ass:scaling} is retained. The case in which $C_0^2/C_2$ is estimated from external calibration regions is considered in Remark~\ref{rem:calibration_of_constant} and in Supplementary Section~\ref{supp_sec:estimating_shape_constant_experiment}.
\end{remark}
\begin{remark}
    For the Thomas kernel $f_0(x)=(2\pi)^{-1}\exp(-\|x\|^2/2)$, so $C_0=(4\pi)^{-1}$, $C_2=-(8\pi)^{-1}$, and by Theorem \ref{thm:sumkappa}
\begin{equation*}
\kappatot
=
-\,\frac{1}{2\pi}\,\frac{g^{\prime\prime}(0)}{\{g(0)-1\}^2}.
\end{equation*}
\end{remark}
%

\section{Estimating \texorpdfstring{$g(0)$ and $g^{\prime\prime}(0)$}{g(0) and g''(0)}} 
\label{sec:est_g0}

\subsection{Kernel framework on the half-line}\label{sec:kernel_framework}

Since the PCF is defined on $r\ge 0$, kernel smoothing close to $r=0$ is a boundary problem.
Following \citet{baddeley2025improved}, we adopt the area reparametrization $a=\pi r^2\in[0,\infty)$.
For a given bandwidth $h>0$, let $K_0:\mathbb{R}\to\mathbb{R}$ be a bounded kernel with compact support and
\begin{equation*}
\int_{\mathbb{R}} K_0(t)\,dt = 1,\qquad
\int_{\mathbb{R}} t\,K_0(t)\,dt = 0,
\end{equation*}
Define the rescaled kernel $K_h(t)=h^{-1}K_0(t/h)$.

For boundary correction on the half-line $[0,\infty)$, we use a family of kernels
\begin{equation*}
K_h^+(\,\cdot\mid\cdot):[0,\infty)\times[0,\infty)\to\mathbb{R},
\end{equation*}
where, for each target location $a\ge 0$, the function $t\mapsto K_h^+(a\mid t)$ acts as a kernel centred at $a$ but supported on $t\ge 0$. The vertical bar in $K_h^+(a\mid t)$ is part of the notation (it does not denote conditional probability) and emphasizes that, unlike $K_h(a-t)$, the boundary kernel is generally not translation-invariant and may depend on $(a,t)$ separately. 

We impose the following regularity condition, which will be used repeatedly below.

\begin{assumption}\label{ass:kernel_moments}
The kernel family and its oscillation envelopes below are jointly measurable, and the indexed suprema used in the uniform bounds are measurable. There exist constants $C,\rho>0$ such that, for all sufficiently small $h>0$:
\begin{enumerate}
\item[(i)] For all $a,t\geq 0$,
\begin{equation*}
|K_h^+(a\mid t)|\leq \frac{C}{h},
\qquad
K_h^+(a\mid t)=0
\quad\text{if } |t-a|>Ch.
\end{equation*}
\item[(ii)] Uniformly for $a\in[0,\rho h]$,
\begin{equation*}
\int_0^\infty K_h^+(a\mid t)\,dt=1,
\qquad
\int_0^\infty (t-a)K_h^+(a\mid t)\,dt=0.
\end{equation*}
\item[(iii)] For
\begin{equation*}
\Omega_{h,\delta}(a,t)
:=
\sup_{\substack{a'\geq 0\\ |a'-a|\leq\delta}}
\left|K_h^+(a'\mid t)-K_h^+(a\mid t)\right|,
\end{equation*}
uniformly for $a\geq0$ and $0<\delta\leq h$,
\begin{equation*}
\int_0^\infty \Omega_{h,\delta}(a,t)\,dt
\leq C\frac{\delta}{h},
\qquad
\int_0^\infty \Omega_{h,\delta}^2(a,t)\,dt
\leq C\frac{\delta}{h^2}.
\end{equation*}
\end{enumerate}
\end{assumption}
\begin{remark}
By (i) and the unit-mass condition in (ii), smoothing a continuous function with \(K_h^+\) recovers its value uniformly on the fitting range as \(h\to0\); see \citet{jones1993simple,fan2018local}.
The second identity is a first-moment correction that removes the leading boundary bias for functions that are approximately linear near $0$. The last two inequalities provide an integrated generalization of the Lipschitz condition used in \cite{heinrich1997strong} that also allows discontinuous kernels, such as the rectangular kernel. Assumption~\ref{ass:kernel_moments}(iii) will mainly be used to prove strong consistency.
\end{remark}
\begin{remark}
    For our experiments, we use the linear boundary kernel of \citet{jones1993simple}. At the boundary $a=0$, Assumption~\ref{ass:kernel_moments}(ii) requires unit mass, $\int_0^\infty K_h^+(0\mid t)\,dt=1$, and zero first moment, $\int_0^\infty tK_h^+(0\mid t)\,dt=0$. A nonnegative kernel function of unit mass places positive mass on $t>0$, so its first moment is strictly positive. This rules out the nonnegative modification of \citet{jones1996simple}.
\end{remark}

The following example verifies Assumption~\ref{ass:kernel_moments} for the rectangular linear boundary kernel of \citet[equation~(3.4)]{jones1993simple}.

\begin{example}
For the rectangular kernel
\begin{equation*}
K_0(u)=\frac{1}{2}\1_{\{|u|\leq1\}},
\end{equation*}
the corresponding linear boundary correction is
\begin{equation}
K_h^{+}(a\mid t)
=
\begin{cases}
\displaystyle
\frac{1}{h}
K_0\!\left(\frac{t-a}{h}\right)
\left\{
A^+\!\left(\frac{a}{h}\right)
-
B^+\!\left(\frac{a}{h}\right)
\frac{t-a}{h}
\right\},
& 0\leq a\leq h, \\[1.5em]
\displaystyle
\frac{1}{h}
K_0\!\left(\frac{t-a}{h}\right),
& a>h,
\end{cases}
\label{eq:rectangular_boundary_kernel}
\end{equation}
where
\begin{equation*}
A^+(s)=\frac{8(s^2-s+1)}{(1+s)^3},
\qquad
B^+(s)=\frac{12(1-s)}{(1+s)^3}.
\end{equation*}
Since $A^+$ and $B^+$ are bounded and Lipschitz on $[0,1]$, condition~(i) holds, while direct integration gives the two moment identities in condition~(ii) with $\rho=1$. Finally, changing $a$ by at most $\delta$ changes $A^+(a/h)$ and $B^+(a/h)$ by $O(\delta/h)$ and shifts the rectangular support only over a set of length $O(\delta)$, yielding
\begin{equation*}
\int_0^\infty \Omega_{h,\delta}(a,t)\,dt
=
O(\delta/h),
\qquad
\int_0^\infty \Omega_{h,\delta}^2(a,t)\,dt
=
O(\delta/h^2).
\end{equation*}
Hence Assumption~\ref{ass:kernel_moments} is satisfied.
\end{example}

\subsection{Edge-corrected kernel estimators of the PCF}\label{sec:edge_corrected_pcf}
We observe $X$ in a sequence of increasing observation windows $W_n$ with $|W_n|\to\infty$ and $N_n = N(W_n)$; below we specialize, up to translation, to $W_n=[0,L_n]^2$ with $L_n\asymp n$. Let $x_1,\dots,x_{N_n}$ denote the observed points in $X\cap W_n$, and let $d_{ij}=\|x_i-x_j\|$ for $i\neq j$. Define the normalizer $\widehat\lambda_{2,n}=N_n(N_n-1)/|W_n|^2$ for estimating $\lambda^2$, and let $e_n(\cdot)$ denote an edge correction weight (for example, the translation correction weight $e_n(x_i - x_j) = |W_n\cap\big(W_n - (x_i - x_j)\big)|^{-1}$; see \citet{moller2003statistical, illian2008statistical}).

For $r>0$ and a fixed distance-scale bandwidth $h_r$, the classical estimators considered in \citet{baddeley2025improved} include
\begin{align*}
\widehat g_R(r) &= \frac{1}{2\pi \widehat\lambda_{2,n} r}\sum_{i\neq j}K_{h_r}(r-d_{ij})\,e_n(x_i-x_j),\\
\widehat g_D(r) &= \frac{1}{2\pi \widehat\lambda_{2,n}}\sum_{i\neq j}d_{ij}^{-1}K_{h_r}(r-d_{ij})\,e_n(x_i-x_j).
\end{align*}
For fixed $h_r$, the moment approximations of \citet{baddeley2025improved} indicate that, as $r\to 0$, $\widehat g_R(r)$ has unbounded bias and variance, whereas $\widehat g_D(r)$ has unbounded variance. This motivates an estimator with stable boundary behaviour.

\subsection{Area-transformed estimator and boundary correction at \texorpdfstring{$0$}{0}}

For what follows, $r$ denotes a variable on the distance scale, while $a = \pi r^2$ denotes the corresponding variable on the area scale. Following \citet{baddeley2025improved}, the area-based PCF estimator is
\begin{equation*}
\widehat g_A(r)
=
\widehat\lambda_{2,n}^{-1}\sum_{i\neq j}K_h\!\left(\pi r^2-\pi d_{ij}^2\right)e_n(x_i - x_j).
\end{equation*}
The area transformation removes the radial Jacobian from the second-order pair-density representation. Under complete spatial randomness, the translation-corrected expected pair measure is proportional to Lebesgue measure on the area scale \citep{baddeley2025improved,wand1991transformations}.

Because $a\ge 0$, boundary correction is essential. For area-scale bandwidth $h$, the boundary-corrected estimator is
\begin{equation}\label{eq:gA_corr}
\widehat g^{\mathrm{corr}}_A(r)
=
\widehat\lambda_{2,n}^{-1}\sum_{i\neq j}K_h^+\!\left(\pi r^2 \mid \pi d_{ij}^2\right)e_n(x_i - x_j).
\end{equation}
For fixed $h$, under a Poisson approximation that neglects higher-order dependence among pair contributions, the moment calculations of \citet{baddeley2025improved} indicate finite limiting means and variances for $\widehat g_A(r)$ and $\widehat g_A^{\mathrm{corr}}(r)$ as $r\downarrow0$, provided $0<g(0)<\infty$.

\subsection{Local-linear estimation on the area scale}
\label{sec:local_lnear_estimation_area_scale}
Under Assumption~\ref{ass:phi0_smooth}, $g$ is twice differentiable at $0$, $g'(0)=0$, and
\begin{equation}\label{eq:taylor_g}
g(r) = g(0) + \tfrac12 g^{\prime\prime}(0)\,r^2 + o(r^2)\quad (r\to 0).
\end{equation}
Define
\begin{equation*}
u(a) := g\!\left(\sqrt{a/\pi}\right)\quad (a\ge 0).
\end{equation*}
Then \eqref{eq:taylor_g} becomes a first-order expansion at the boundary:
\begin{equation*}
u(a)=u(0)+u^\prime(0)\,a+o(a)\quad (a\to 0),
\end{equation*}
with $u(0)=g(0)$ and $u^\prime(0)=g^{\prime\prime}(0)/(2\pi)$.

Let $R>0$ be a fitting radius, and choose a grid $0\le r_1<\cdots<r_M\le R$ with corresponding areas $a_m=\pi r_m^2$.
Define pseudo-observations
\begin{equation*}
\widehat u_m := \widehat g^{\mathrm{corr}}_A(r_m)\quad (m=1,\dots,M).
\end{equation*}
We estimate $(u(0),u^\prime(0))$ by local linear regression at the boundary on the $a$-scale:
\begin{equation}\label{eq:ll_fit}
(\widehat u(0),\widehat u^\prime(0))
=
\arg\min_{\alpha,\beta}
\sum_{m=1}^M
w_m\,\{\widehat u_m-\alpha-\beta a_m\}^2,
\end{equation}
where $w_m\ge 0$ are weights that are positive at two or more distinct grid points $a_m$ (for example, $w_m=w(a_m/a_R)$ for a weight function $w$ supported on $[0,1]$, with $a_R=\pi R^2$; see \citealp{fan2018local} for local polynomial regression at boundaries).

Writing $S_k=\sum_m w_m a_m^k$ and $T_k=\sum_m w_m a_m^k\widehat u_m$ for $k=0,1,2$, the weighted least squares solution is
\begin{equation*}
\widehat u(0)=\frac{S_2T_0-S_1T_1}{S_0S_2-S_1^2},
\quad
\widehat u^\prime(0)=\frac{S_0T_1-S_1T_0}{S_0S_2-S_1^2}.
\end{equation*}
Finally, we set
\begin{equation}\label{eq:ghat0_ghatpp0}
\widehat g(0)=\widehat u(0),
\quad
\widehat g^{\prime\prime}(0)=2\pi\,\widehat u^\prime(0).
\end{equation}
Using \eqref{eq:gA_corr} and \eqref{eq:ll_fit} enforces boundary correction at both stages: first in estimating the PCF near $0$, and then in extrapolating to the endpoint.

\subsection{Strong consistency of \texorpdfstring{$\widehat g(0)$}{hat g(0)} and \texorpdfstring{$\widehat g''(0)$}{hat g''(0)}}\label{sec:strong_consistency}

The proof separates three sources of error: kernel bias, stochastic fluctuations in the pair sum, and the estimation of the intensity normalization. On the area scale, the expectation of the deterministically normalized estimator is a one-dimensional boundary-kernel smoother, which yields the uniform bias bound. For the stochastic term, the observation window is partitioned into square blocks and four parity classes; blocks within one class are separated after enlargement and can therefore be compared with independent copies using absolute regularity. A finite mesh reduces the supremum over the fitting range to grid-point fluctuations and within-cell oscillations, to which the Fuk--Nagaev inequality (Supplementary Section~\ref{appendix:fuk_nagaev}) is applied. The same blocking argument controls the random intensity normalizer. Finally, the resulting uniform bound is propagated through the local-linear fit.

The dependence, window, smoothing and blocking conditions are collected in Supplementary Section~\ref{sm:rate_assumptions}; they adapt the product-density arguments of \citet{heinrich1997strong} to the area transformation and signed boundary kernel. In particular, $W_n=[0,L_n]^2$ with $L_n\asymp n$, $h_n\to0$, and $a_{R,n}\leq\rho h_n$. The count moment has order $2\gamma$ for some $\gamma>2$, the reduced product densities through order four satisfy the stated bounds, and absolute regularity decays at the specified polynomial or exponential rate, or vanishes beyond a finite separation. The function $u$ is twice continuously differentiable near zero for these rate results.

Write $\widehat g_{A,n}^{\mathrm{corr}}$ for the estimator in
\eqref{eq:gA_corr} with bandwidth $h_n$. On $\{N_n\geq2\}$, put
\[
\widehat u_n(a)=\widehat g_{A,n}^{\mathrm{corr}}(\sqrt{a/\pi}),\qquad
\widetilde u_n(a)=\frac{\widehat\lambda_{2,n}}{\lambda^2}\widehat u_n(a).
\]
Set both estimators to zero when $N_n<2$. The deterministic sequences $s_n$ and $q_n$ in \eqref{eq:sn_definition} and \eqref{eq:qn_definition} control the pair-sum fluctuations and the intensity-normalization error. The compatibility condition \ref{ass:scale_compatibility} requires $(s_n+h_n^2+q_n)/a_{R,n}\to0$.

\begin{proposition}\label{prop:uniform_area_rates}
Assume the kernel conditions in Assumption~\ref{ass:kernel_moments} and the conditions of Supplementary Section~\ref{sm:rate_assumptions}.
Then
\begin{equation}\label{eq:oracle_stochastic_rate}
\sup_{0\leq a\leq a_{R,n}}
\left|\widetilde u_n(a)-\E\widetilde u_n(a)\right|
=O_{\as}(s_n)
\end{equation}
and
\begin{equation}\label{eq:oracle_bias_rate}
\sup_{0\leq a\leq a_{R,n}}
\left|\E\widetilde u_n(a)-u(a)\right|
=O(h_n^2).
\end{equation}
Moreover,
\begin{equation}\label{eq:normalizer_rate}
\left|\frac{\lambda^2}{\widehat\lambda_{2,n}}-1\right|
=O_{\as}(q_n),
\end{equation}
and therefore
\begin{equation}\label{eq:actual_total_rate}
\sup_{0\leq a\leq a_{R,n}}
\left|\widehat u_n(a)-u(a)\right|
=O_{\as}\!\left(s_n+h_n^2+q_n\right).
\end{equation}
\end{proposition}
\begin{remark}
    Equations~\eqref{eq:oracle_stochastic_rate}--\eqref{eq:oracle_bias_rate} give the stochastic and bias bounds directly for the deterministically normalized estimator. To state the same decomposition for $\widehat u_n$, rather than the total bound~\eqref{eq:actual_total_rate}, one additionally needs an $L^1$ or uniform-integrability rate for the random normalizer. Almost-sure convergence of $\widehat\lambda_{2,n}$ alone is not sufficient to control $\E\widehat u_n$ at a stated rate.
\end{remark}
\begin{remark}
\label{rem:fixed_interval_rates}
    Proposition~\ref{prop:uniform_area_rates} remains valid on any fixed interval $[0,A]$ if the kernel conditions and smoothness of $u$ hold uniformly there and $R_0$ is enlarged accordingly. In particular, under Assumption~\ref{ass:blocking}, $h_n=L_n^{-\ell_h+o(1)}$ and $t_n=L_n^{\omega_t+o(1)}$ ensure convergence when
    \begin{equation*}
        0<\ell_h<(2\gamma-3)/(\gamma+1) \quad \text{and} \quad
    0\leq\omega_t<\{2\gamma-3-(\gamma+1)\,\ell_h\}/\{2(\gamma-1)\}.
    \end{equation*}
    Here, $t_n=L_n^{0+o(1)}$ includes logarithmic choices.
\end{remark}

For a finite superposition of Thomas processes, one may take $\gamma=6$, $t_n\asymp(\log L_n)^{1/2}$ and $h_n=L_n^{-2/5}(\log L_n)^{1/5}$, with a fixed ratio $a_{R,n}/h_n\in(0,\rho]$. Supplementary Example~\ref{example:thomas_rates} verifies all conditions and gives
\begin{equation*}
\frac{s_n+h_n^2+q_n}{a_{R,n}}
=
O\left\{
L_n^{-2/5}(\log L_n)^{1/5}
\right\}
\longrightarrow0.
\end{equation*}
\begin{proposition}
\label{prop:strong_consistency_origin}
Suppose that the kernel conditions in Assumption~\ref{ass:kernel_moments} and the conditions of Supplementary Section~\ref{sm:rate_assumptions} hold. Let $M$ and the weights $w_m$ be fixed, and assume that the smallest eigenvalue of the weighted Gram matrix of the standardized design is bounded away from zero.
Then
\begin{align*}
        \widehat g(0)\xrightarrow{\mathrm{a.s.}}g(0),
        \qquad
        \widehat g^{\prime\prime}(0)\xrightarrow{\mathrm{a.s.}}g^{\prime\prime}(0).
\end{align*}
\end{proposition}
The proof is given in Supplementary Section~\ref{Appendix:proof_of_consistency_origin}.

\begin{remark}
Since $M$ is fixed, nondegeneracy requires only that the standardized fitting grid not collapse. In particular, if
\begin{equation*}
a_{m,n}=z_m a_{R,n},
\qquad
0\leq z_1<\cdots<z_M\leq1,
\end{equation*}
and at least two $z_m$ have positive fixed weights, the standardized design matrix with rows $(1,z_m)$ is fixed and has a positive
definite weighted Gram matrix. Consequently, the local-linear intercept
coefficients remain bounded, while the slope coefficients are of order
$a_{R,n}^{-1}$.
\end{remark}

\section{Consistency and asymptotic normality of \texorpdfstring{$\kappatothat$}{the total parent intensity estimator}}\label{sec:est_kappatot}

Combining Theorem \ref{thm:sumkappa} with \eqref{eq:ghat0_ghatpp0} yields the plug-in estimator
\begin{equation}\label{eq:kappatot_hat}
\kappatothat
=
\frac{C_0^2}{C_2}\,
\frac{\widehat g^{\prime\prime}(0)}{\{\widehat g(0)-1\}^2}.
\end{equation}
For the consistency result, set $\kappatothat=0$ if $\widehat g(0)=1$; this convention is immaterial since $g(0)>1$. Write $D=2\pi C_0^2/C_2$ for the shape factor on the area scale.
\begin{theorem}
\label{thm:kappatot_hat_consistency}
Under Assumptions~\ref{ass:same_scale_family}--\ref{ass:phi0_smooth} and the conditions of Proposition~\ref{prop:strong_consistency_origin}, including its standardized-design condition, the plug-in estimator defined in \eqref{eq:kappatot_hat} satisfies
\begin{align*}
        \kappatothat
        \xrightarrow{\mathrm{a.s.}}
        \kappatot.
\end{align*}
\end{theorem}
\begin{proof}
The denominator converges almost surely to $\{g(0)-1\}^2>0$, by Proposition~\ref{prop:strong_consistency_origin}. The numerator converges almost surely to $g^{\prime\prime}(0)$. Multiplying the limiting ratio by \(C_0^2/C_2\) gives \(\kappa_{\rm tot}\) by Theorem~\ref{thm:sumkappa}.
\end{proof}
\begin{remark}\label{rem:mean_scale_sensitivity}
Suppose Assumptions~\ref{ass:same_scale_family} and~\ref{ass:phi0_smooth}
hold, and let the mean offspring counts $\mu_i$ vary freely across
scales. By \eqref{eq:g_general}, the population target of
\eqref{eq:kappatot_hat} is 
\[
 \kappa^\dagger
 =\lambda^2\,
 \frac{\sum_{i=1}^K \kappa_i\mu_i^2/s_i^4}
      {\left(\sum_{i=1}^K \kappa_i\mu_i^2/s_i^2\right)^2}.
\]
This reduces to $\kappatot$ when $\mu_i=c_\mu s_i^2$ for every
component. Supplementary Section~\ref{supp_sec:assumption_violations}
shows how departures from this relation can shift the target above
or below $\kappatot$.
\end{remark}
\begin{remark}\label{rem:calibration_of_constant}
    For a calibration region $s$ with known $\kappa_{\mathrm{tot},s}$, and under $\widehat g_s^{\prime\prime}(0) < 0$ and $\widehat g_s(0) > 1$, one could estimate the constant by
    \begin{equation*}
        \widehat{\left(\frac{C_0^2}{C_2}\right)}_s = \kappa_{\mathrm{tot},s} \, \frac{\{\widehat g_s(0)-1\}^2}{\widehat g_s^{\prime\prime}(0)}.
    \end{equation*}
    Consider a fixed number of calibration regions that satisfy the mean-scale relation (Assumption~\ref{ass:scaling}) and have the same shape ratio as the target region. If the fitted value and curvature are strongly consistent in each expanding calibration window, any average of the estimated ratios with fixed nonnegative weights summing to one is strongly consistent. Substitution in \eqref{eq:kappatot_hat} then preserves strong consistency under Proposition~\ref{prop:strong_consistency_origin}. If only the target window expands, the calibration error need not vanish.
\end{remark}
\begin{corollary}
\label{cor:thomas_rates}
Suppose that the conditions of
Theorem~\ref{thm:kappatot_hat_consistency} hold and that $X$ is a
finite superposition of independent Thomas processes, as described in
Examples~\ref{example:thomas_superposition_mixing_bound_rate}
and~\ref{example:thomas_rates}. Under the sequence choices specified
there,
\begin{align}
\widehat g(0)-g(0)
&=
O_{\mathrm{a.s.}}\left\{
L_n^{-4/5}(\log L_n)^{2/5}
\right\},
\label{eq:thomas_rate_g0}
\\
\widehat g^{\prime\prime}(0)-g^{\prime\prime}(0)
&=
O_{\mathrm{a.s.}}\left\{
L_n^{-2/5}(\log L_n)^{1/5}
\right\},
\label{eq:thomas_rate_gpp0}
\end{align}
and consequently
\begin{equation}
\kappatothat-\kappatot
=
O_{\mathrm{a.s.}}\left\{
L_n^{-2/5}(\log L_n)^{1/5}
\right\}.
\label{eq:thomas_rate_kappatot}
\end{equation}
Here, $K$ and all component parameters are fixed as $n\to\infty$; the
constants implicit in the $O_{\mathrm{a.s.}}$ terms may depend on these
fixed parameters.
\end{corollary}

The rate statement concerns the deterministic sequences in Supplementary Example~\ref{example:thomas_rates}. The nested-window study in Supplementary Section~\ref{supp_sec:nested_windows} separately describes the finite-window behaviour of the data-selected procedure.

\subsection{Asymptotic normality}
\label{sec:origin_clt}

We now obtain a joint normal limit for the intercept and slope of the
area-scale fit and use it to construct a standard error for
$\kappatothat$. We keep $K$ and all component parameters fixed, use
square windows $W_n=[0,L_n]^2$ with translation correction, and treat
$D$ as known. The limit uses the Poisson offspring model
and the identification assumptions of Section~\ref{sec:identification_at_the_origin}.
In particular, the common scale family and the curvature condition
in Assumptions~\ref{ass:same_scale_family} and~\ref{ass:phi0_smooth}
imply $f_0\in H^1(\R^2)$ and hence $f_0\in L^r(\R^2)$ for every
$1\leq r<\infty$, as shown in Supplementary Lemma~\ref{lem:clt_sobolev}.
This integrability suffices for the cumulant bounds in the proof.
The absolute-regularity and smoothing conditions used for the
almost-sure rates are separate from the conditions below.

As in Section~\ref{sec:strong_consistency}, write
$a_{m,n}=a_{R,n}z_m$, where
$0\leq z_1<\cdots<z_M\leq1$ are fixed. Take
$a_{R,n}=c_Rh_n$ with fixed $0<c_R\leq\rho$, where $\rho$ is the
boundary range in Assumption~\ref{ass:kernel_moments}(ii), and let
$h_n$ be deterministic. For a fixed polynomial degree $p\geq1$, let
$Z$ have rows $(1,z_m,\ldots,z_m^p)$ and put
$\mathcal W=\operatorname{diag}(w_1,\ldots,w_M)$, with fixed
nonnegative weights $w_m$, of which at least $p+1$ are positive. If $d_{\nu m}$ is entry $(\nu+1,m)$ of
$(Z^{\top}\mathcal W Z)^{-1}Z^{\top}\mathcal W$ for
$\nu=0,1$, the fitted intercept and slope are
\[
 \widehat u_{0,n}=\sum_m d_{0m}\widehat u_n(a_{m,n}),\qquad
 \widehat u_{1,n}=a_{R,n}^{-1}\sum_m d_{1m}\widehat u_n(a_{m,n}).
\]
For $p=1$, these are the coefficients in \eqref{eq:ll_fit}.
Write $u_0=u(0)$ and $u_1=u'(0)$ for the corresponding population
values of the area-scale profile $u$ defined in Section~\ref{sec:local_lnear_estimation_area_scale}.

The two fitted coefficients are linear combinations of the same
estimated PCF values. To express their joint covariance, we write
each combination as a single kernel. In addition to
Assumption~\ref{ass:kernel_moments}(i)--(ii), suppose that the rescaled
boundary kernels at the fitting points have fixed, bounded profiles
$k_{c_Rz_m}$ with common support in $[0,S]$ for some $S<\infty$. For
all sufficiently small $h>0$, write
\begin{equation}\label{eq:origin_profiles}
 \begin{aligned}
  K_h^+(c_Rhz_m\mid ht)&=h^{-1}k_{c_Rz_m}(t),\\
  \ell_\nu(t)&=c_R^{-\nu}\sum_m d_{\nu m}k_{c_Rz_m}(t),
  \qquad \nu=0,1.
 \end{aligned}
\end{equation}
The equivalent kernels $\ell_0$ and $\ell_1$ reproduce the intercept
and slope of an affine function on the rescaled grid, respectively,
by the moment identities in \eqref{eq:clt_profile_moments}.
Define the positive-definite matrix $Q$ by
$Q_{\nu\tau}=\int_0^S\ell_\nu(t)\ell_\tau(t)\,dt$ for
$\nu,\tau\in\{0,1\}$. The centring values for the fit and the
plug-in estimator are
\begin{equation}\label{eq:origin_centres}
 \begin{aligned}
  m_{0,n}&=\int_0^S\ell_0(t)u(h_nt)\,dt,\\
  m_{1,n}&=h_n^{-1}\int_0^S\ell_1(t)u(h_nt)\,dt,\\
  \kappa_n^\circ&=\frac{Dm_{1,n}}{(m_{0,n}-1)^2}.
 \end{aligned}
\end{equation}
The first two are the fitted coefficients obtained by smoothing
$u$ in place of estimating it. Since $m_{0,n}\to u_0>1$,
$\kappa_n^\circ$ is defined for all sufficiently large $n$.

Let $\widehat{\boldsymbol\theta}_n=
(\widehat u_{0,n},\widehat u_{1,n})^{\top}$ and
$\boldsymbol m_n=(m_{0,n},m_{1,n})^{\top}$. On
$\{N_n\geq2,\widehat u_{0,n}>1\}$, the estimator in
\eqref{eq:kappatot_hat} is
$\kappatothat=D\widehat u_{1,n}/(\widehat u_{0,n}-1)^2$.
Its estimated variance is
\begin{equation}\label{eq:origin_se}
 \widehat s_{\kappa,n}^{\,2}
 =\frac{2D^2\widehat u_{0,n}Q_{11}}
 {\widehat\lambda_{2,n}L_n^2h_n^3(\widehat u_{0,n}-1)^4},
\end{equation}
where $\widehat\lambda_{2,n}$ is the
intensity normalizer defined in Section~\ref{sec:edge_corrected_pcf}. Define the studentized statistic to be zero on the complement of $\{N_n\geq2,\widehat u_{0,n}>1\}$. Under the hypotheses below, the probability of this complement tends to zero.

\begin{theorem}\label{thm:origin_clt}
Under Assumptions~\ref{ass:same_scale_family}--\ref{ass:phi0_smooth}
and the model, window, fitting and kernel conditions above, suppose
that $h_n\to0$ and $L_nh_n^{3/2}\to\infty$. Then
\begin{equation}\label{eq:origin_joint_clt}
 \begin{aligned}
  \begin{pmatrix}L_n\sqrt{h_n}&0\\0&L_nh_n^{3/2}\end{pmatrix}
  (\widehat{\boldsymbol\theta}_n-\boldsymbol m_n)
  &\ \xrightarrow{\mathcal D}\ N_2\left(0,\frac{2u_0}{\lambda^2}Q\right),\\
  \frac{\kappatothat-\kappa_n^\circ}{\widehat s_{\kappa,n}}
  &\ \xrightarrow{\mathcal D}\ N(0,1).
 \end{aligned}
\end{equation}
Suppose also that $|u(a)-u_0-u_1a|\leq a\omega(a)$ near zero, where
$\omega$ is nondecreasing and $\omega(a)\to0$ as $a\downarrow0$.
If $L_nh_n^{3/2}\omega(Sh_n)\to0$, the centring terms $(\boldsymbol m_n,\kappa_n^\circ)$ in
\eqref{eq:origin_joint_clt} can be replaced by
$(u_0,u_1)^{\top}$ and $\kappatot$, respectively.
When $f_0\in H^2(\R^2)$, as for Gaussian offspring displacements,
one may take $\omega(a)=Ca$, and $L_nh_n^{5/2}\to0$ suffices.
\end{theorem}

The proof is given in Supplementary Section~\ref{Appendix:origin_clt}.
The leading covariance comes from terms in which the two pair sums use the same pair of points. This gives the inner products in $Q$ and accounts for dependence between the fitted coefficients. In contrast to the fixed positive radii considered by \citet{heinrich2014central}, all distances used in the fit here
shrink to zero. To express the joint limit on the distance scale, multiply the second row and column of the covariance matrix in
\eqref{eq:origin_joint_clt} by $2\pi$, since
$\widehat g^{\prime\prime}(0)=2\pi\widehat u_{1,n}$.

\begin{remark}\label{rem:clt_design_scope}
For the rectangular boundary kernel in
\eqref{eq:rectangular_boundary_kernel},
$hK_h^+(h\xi\mid ht)$ depends only on $\xi$ and $t$ and vanishes for
$t>1+\xi$ when $0\leq\xi\leq1$. Thus \eqref{eq:origin_profiles}
holds with $\rho=1$ and $S=2$. We use the same standardized grid as
in the simulations. If the grid varies deterministically with $n$,
the proof carries over with the corresponding equivalent kernels
$\ell_{\nu,n}$, provided they are uniformly bounded, have common
compact support, satisfy the same moment identities, and converge
in $L^2$. The limiting kernels then determine $Q$.
\end{remark}
\begin{remark}\label{rem:clt_window_shape}
Square windows give a simple formula for the overlap
$|W_n\cap(W_n-v)|$ used in translation correction. The normal limit
also holds when $W_n$ is an expanding copy of a fixed bounded
Lipschitz window, with $L_n=|W_n|^{1/2}$. The area lost by shifting
the window by $v$ is confined to a boundary strip of width $\|v\|$
and has area $O(L_n\|v\|)$. Translation correction therefore gives
\[
 |W_n|e_n(v)=\frac{|W_n|}{|W_n\cap(W_n-v)|}
 =1+O\!\left(\frac{\sqrt{h_n}}{L_n}\right)
 \qquad\text{uniformly for }\ \|v\|\leq\sqrt{Sh_n/\pi}.
\]
This is the same bound used in the square-window covariance
calculation. The almost-sure rates in
Proposition~\ref{prop:uniform_area_rates} also extend to these
windows under the other conditions of that proposition. In the
blocking argument, each square block is intersected with $W_n$,
as detailed in Supplementary Remark~\ref{rem:general_windows_rates}.
We use square windows throughout to simplify both arguments.
\end{remark}

The joint limit about the smoothing centres only requires $h_n\to0$
and $L_n^2h_n\to\infty$. The stronger condition $L_nh_n^{3/2}\to\infty$
makes the slope estimate consistent and the standard error for
$\kappatothat$ tend to zero. For $f_0\in H^2(\R^2)$, the choice
$h_n=L_n^{-1/2}$ also makes the smoothing bias negligible. Normal
confidence intervals for $\kappatot$ based on \eqref{eq:origin_se}
use the deterministic tuning and bias condition of the theorem.
The same limit applies with a calibrated shape factor if its error
is $o_{\mathbb P}\{(L_nh_n^{3/2})^{-1}\}$. If the calibration error
contributes at that scale, its joint behaviour with the error from
the target data enters the limit.

\section{AMSE-inspired heuristic choice of the fitting radius}
\label{sec:amse_area_direct}

The fitting radius $R$ balances sampling variability against the approximation error of the local fit. For practical selection, we use a plug-in criterion motivated by a first-order AMSE approximation. Since the usual weighted-least-squares covariance does not fully account for dependence among the estimated PCF values, the criterion is used as a heuristic rather than as a consistent estimate of the true MSE or an asymptotically optimal selector.

Recall $a_R=\pi R^2$, and write
\begin{equation*}
\widehat{\boldsymbol\theta}(a_R)
=
\begin{pmatrix}
\widehat u(0;a_R)\\
\widehat u^\prime(0;a_R)
\end{pmatrix},
\qquad
\boldsymbol\theta
=
\begin{pmatrix}
u(0)\\
u^\prime(0)
\end{pmatrix}.
\end{equation*}
Recall the known shape factor $D$ from Section~\ref{sec:est_kappatot} and define
\begin{equation*}
\tau(x_0,x_1)=D\frac{x_1}{(x_0-1)^2}.
\end{equation*}
Then
\begin{equation}
\kappatothat(a_R)
=
\tau\!\left\{
\widehat u(0;a_R),
\widehat u^\prime(0;a_R)
\right\}
=
\tau\{\widehat{\boldsymbol\theta}(a_R)\}.
\label{eq:kappatot_aR_def}
\end{equation}
Let
\begin{equation*}
B(a_R)
=
\mathbb E\{\widehat{\boldsymbol\theta}(a_R)-\boldsymbol\theta\},
\qquad
\Sigma(a_R)
=
\Cov\{\widehat{\boldsymbol\theta}(a_R)\}.
\end{equation*}
A first-order delta-method decomposition gives
\begin{align*}
\operatorname{AMSE}_{\kappatot}(a_R)
\approx{}&
\left[
\nabla\tau\{\boldsymbol\theta\}^{\top}B(a_R)
\right]^2
\\
&+
\nabla\tau\{\boldsymbol\theta\}^{\top}
\Sigma(a_R)
\nabla\tau\{\boldsymbol\theta\}.
\end{align*}
This expression motivates a squared-bias-and-variance criterion. Its plug-in version below is a numerical ranking rule, rather than a consistent estimate of the MSE about $\kappatot$.

To approximate the contribution from polynomial truncation, use the local expansion
\begin{equation*}
u(a)
=
c_0+c_1a+c_2a^2+o(a^2),
\end{equation*}
where $c_j=u^{(j)}(0)/j!$ for $j=0,1,2$. For the unsmoothed curve, $c_2\Delta(a_R)$ is the leading truncation term, where $\Delta(a_R)$ contains the coefficients of the weighted projection of $a^2$ onto the local-linear design. The auxiliary fit estimates the error from fitting a straight line to the smoothed curve. It does not estimate the bias introduced by smoothing that curve near zero. The explicit form of $\Delta(a_R)$ and the expanded AMSE expression are given in Supplementary Section~\ref{Appendix:amse_derivation}.

Let $\widehat c_2$ be the quadratic coefficient from the auxiliary fit to the smoothed ordinates in Remark~\ref{rem:higher_order_polynomial}. The practical score is
\begin{equation*}
\widehat{\operatorname{AMSE}}_{\kappatot}(a_R)
=
\left[
\nabla\tau\{\widehat{\boldsymbol\theta}(a_R)\}^{\top}
\widehat c_2\Delta(a_R)
\right]^2
+
\nabla\tau\{\widehat{\boldsymbol\theta}(a_R)\}^{\top}
\widehat\Sigma_{\mathrm{WLS}}(a_R)
\nabla\tau\{\widehat{\boldsymbol\theta}(a_R)\}.
\end{equation*}
Here, $\widehat\Sigma_{\mathrm{WLS}}(a_R)$ is the usual residual covariance estimate from the weighted local fit. It does not account for dependence among the PCF ordinates and is not the covariance used for the standard error in Theorem~\ref{thm:origin_clt}.

In practice, after selecting the area-scale bandwidth
$\widehat h$, we parameterize the fitting range as
\begin{equation*}
a_R=c_R\widehat h,
\qquad
c_R\in\mathcal C_R,
\end{equation*}
where $\mathcal C_R\subset(0,\rho]$ is a fixed finite grid, $\rho$ as in Assumption~\ref{ass:kernel_moments}(ii). We then select
\begin{equation*}
\widehat c_R^\star
=
\arg\min_{c_R\in\mathcal C_R}
\widehat{\operatorname{AMSE}}_{\kappatot}
(c_R\widehat h),
\end{equation*}
and set
\begin{equation*}
\widehat a_R^\star
=
\widehat c_R^\star\widehat h,
\qquad
\widehat R^\star
=
\left(
\frac{\widehat a_R^\star}{\pi}
\right)^{1/2}.
\end{equation*}
For each candidate $c_R$, the local fit, bias estimate, and covariance estimate are recomputed on the corresponding fitting range. Section~\ref{sec:simulation} examines how this criterion performs in finite samples.

\begin{remark}\label{rem:higher_order_polynomial}
The same construction extends to higher-degree local polynomials by treating the first omitted term as the leading approximation bias and modifying the corresponding design and projection vector; details are given in Supplementary Section~\ref{Appendix:amse_derivation}. For a degree-$p$ fit on the area scale, the score uses the highest-order coefficient of an auxiliary weighted polynomial fit of degree $p+1$ to the same smoothed ordinates. Thus, the baseline degree-one area fit uses an auxiliary quadratic fit, whereas the degree-two area fit uses an auxiliary cubic fit. In our numerical experiments, higher-degree fits reduced the typical absolute error across several settings, although their RMSE advantage depended on the local fitting-radius selector.

Further, the consistency argument of Proposition~\ref{prop:strong_consistency_origin} extends directly to any fixed polynomial degree $p\geq1$ on the area scale, provided that $u$ has the corresponding additional smoothness and the standardized degree-$p$ design is non-degenerate. In particular, the polynomial form of the degree-four fit in distance corresponds to $p=2$ on the area scale. Consistency concerns deterministic tuning sequences satisfying the theorem's conditions; it is not asserted for the data-selected implementation solely from its polynomial degree. A formal statement and proof are given in Supplementary Section~\ref{sec:higher_degree_consistency}.
\end{remark}

\subsection{Bandwidth choice}
\label{sec:bandwidth}

For the data-selected experiments, the bandwidth in \eqref{eq:gA_corr} is selected by least-squares cross-validation \citep{guan2007lscv}, using the faster approximation of \citet{jalilian2018fast}; see also \citet{baddeley2025improved}. The criterion targets pair-correlation error rather than error in the derivative functional. Its numerical search uses fixed positive bounds, as specified in Supplementary Section~\ref{supp_sec:simulations}. The fixed positive lower bound prevents the selected bandwidth from converging to zero. Even with a shrinking search interval, the normal limit would require control of the effect of estimating both tuning parameters from the same pattern. Theorem~\ref{thm:origin_clt} assumes deterministic tuning. Whether its confidence intervals retain nominal coverage when both tuning parameters are selected from the observed pattern remains open.

\section{Simulation study}\label{sec:simulation}

We assess point-estimation error and computability with data-selected tuning. A separate experiment evaluates confidence-interval coverage with deterministic tuning. This section presents the principal results; the full parameter grids, further analysis, robustness experiments, and a parametric benchmark are reported in the supplementary material. All summaries use 500 replicates per design setting. Unless stated otherwise, the reported estimator $\kappatothat$ uses the estimated fitting radius,  the data-driven pair-correlation bandwidth, and the degree-two local polynomial described in Sections~\ref{sec:amse_area_direct}, \ref{sec:bandwidth}, and Remark~\ref{rem:higher_order_polynomial}, respectively.  For the experiments presented in this section, the component kernels are Gaussian, and the shape constant is treated as known. The labels ‘degree two’ and ‘degree four’ refer to the degrees of the local polynomial fit in r (distance scale); equivalently, the corresponding local polynomial degrees in a (area scale) are one and two.

\begin{figure}[t]
  \centering
  \includegraphics[width=\textwidth]{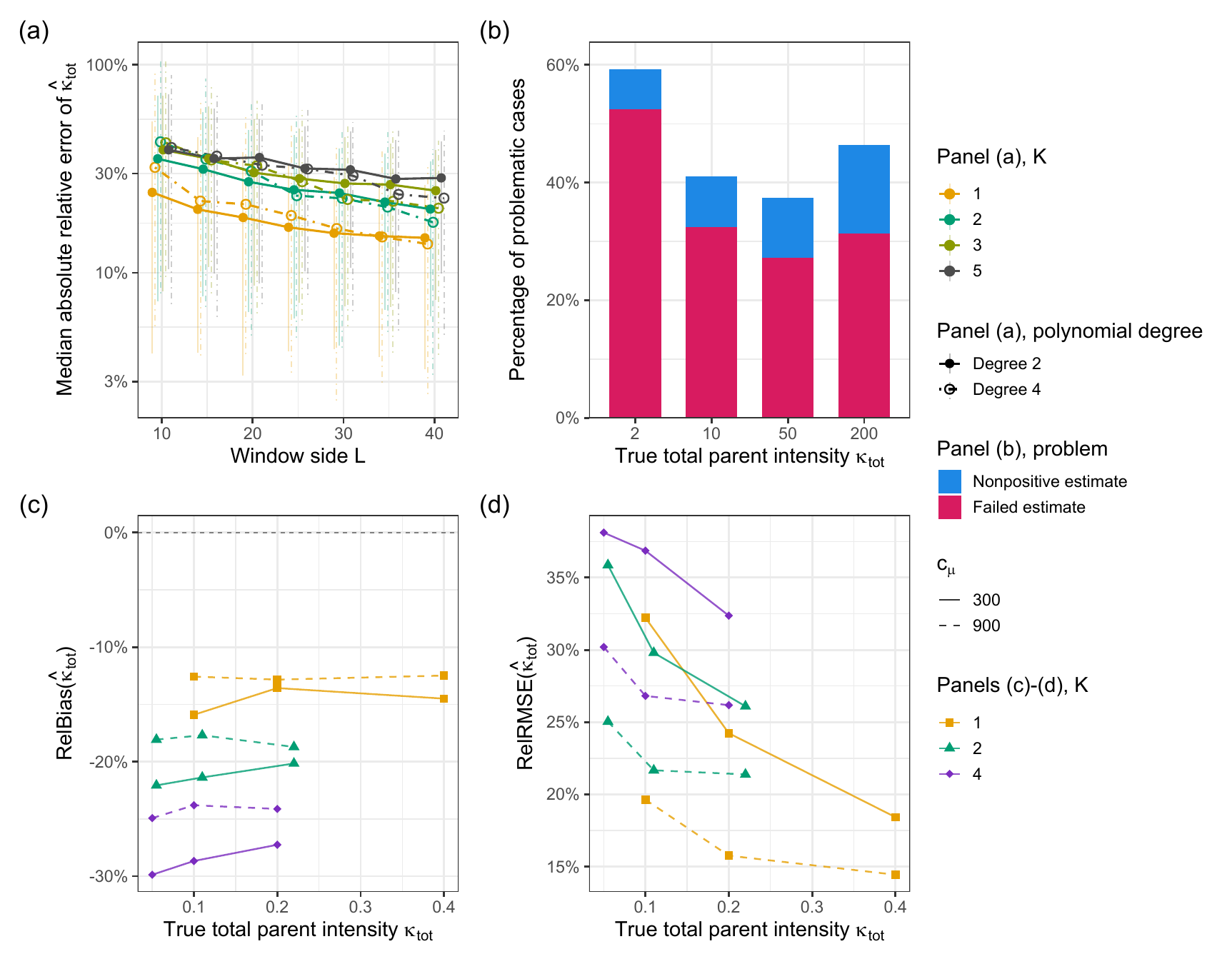}
  \caption{Panel (a), from the nested-window experiment, shows the median absolute relative error of $\kappatothat$ against window side on a logarithmic vertical scale, together with empirical 10th--90th pathwise percentiles. At each window side, the curves and their intervals are offset horizontally for visibility. Colour denotes $K$; degree-two and degree-four local polynomials are represented by solid lines with filled circles and dot-dashed lines with open circles, respectively. Panel (b), from the near-Poisson experiment, shows the percentage of problematic cases for the practical degree-two estimator using the estimated bandwidth and AMSE-selected $c_R$. For each true $\kappatot$, the stacked bar separates failed estimates from computable but non-positive estimates. Panels (c) and (d), from the stable-window experiment, show, respectively, the relative bias and relative root mean squared error of the practical degree-two estimator against the true total parent intensity. In these panels, $K$ is encoded by colour and point symbol (square, triangle, or diamond) and $c_\mu$ by line type (solid for $c_\mu = 300$ and dashed for $c_\mu = 900$).
}
  \par\smallskip\noindent\textit{Alt text:} Four panels compare
  errors over nested windows, failures and non-positive estimates under
  weak clustering, and relative bias and root mean squared error in
  regular component designs. Errors decrease over the observed window
  range; weak clustering gives frequent failures, and the regular fits
  are systematically downward-biased.
  \label{fig:simulation-main}
\end{figure}

We first considered nested observation windows with side lengths $L\in\{10,15,20,25,30,35,40\}$.  Each path was simulated once on the largest window and cropped, so that changes with $L$ are not obscured by independent Monte Carlo variation.  Figure~\ref{fig:simulation-main}~(a) shows the median absolute relative error of $\kappatothat$, with empirical 10th--90th pathwise percentiles. Results from the degree-two and degree-four local polynomials (as in Remark~\ref{rem:higher_order_polynomial}) are shown together, separated by line type and shape: solid lines with filled circles for degree-two and dot-dashed lines with open circles for degree-four. Their errors decrease with window size across all component designs, and the degree-four curves are generally lower as $L$ increases. The degree-two estimator is used as the baseline procedure in the main theoretical development, while the degree-four estimator is included as a higher-order alternative. The consistency theorem and its higher-degree extension in Supplementary Section~\ref{sec:higher_degree_consistency} concern the respective polynomial constructions under the stated tuning conditions. The data-selected versions in this figure are compared empirically.

To examine near-Poisson behaviour, a single Thomas process with fixed cluster scale and increasingly large parent intensity $\kappatot$ was considered. This makes the process progressively less clustered, with $g(0)$ approaching 1, thereby testing the estimator near the boundary where the clustering signal becomes weak. Figure~\ref{fig:simulation-main}~(b) shows how often estimation of $\kappatot$ fails or gives a non-positive value in the near-Poisson experiment. For $\kappatot=2,10,50,$ and $200$, the corresponding values of $g(0)-1$ are $0.995$, $0.199$, $0.040$, and $0.010$, respectively. The percentages of failed estimates are $52.4\%$, $32.4\%$, $27.2\%$, and $31.4\%$, while an additional $6.8\%$, $8.6\%$, $10.2\%$, and $15.0\%$ of the replicates produce computable but non-positive estimates. The failure fraction is non-monotone because increasing $\kappatot$ simultaneously weakens the clustering signal and increases the expected observed point count; conditional estimation error nevertheless becomes extreme when $g(0)-1$ is small (Supplementary Section~\ref{supp_sec:near_poisson_experiment}). Across the four settings, the estimator failed in $717$ out of $2000$ replications. In $699$ of these failures ($97.5\%$), no fitting radius could be selected because both the estimated bias and variance terms of the AMSE criterion were non-finite. The remaining $18$ patterns ($\kappatot=2$) had $4$--$20$ points but no pair within $r_{\max}=0.8$. Both bandwidth selectors therefore failed before AMSE evaluation.

In a separate experiment, we held the window side fixed at $L=30$, and we examined $\kappatothat$ across $K\in\{1,2,4\}$ component processes and $c_\mu\in\{300,900\}$. For $K>1$, the component scales and parent intensities were heterogeneous. Performance was assessed using the relative bias and relative root mean squared error of $\kappatothat$. Across the resulting 18 design settings, relative bias ranged from $-29.9\%$ to $-12.5\%$, while relative RMSE ranged from $14.4\%$ to $38.1\%$. Every replicate returned a finite estimate, although $14$ of the $9000$ estimates ($0.16\%$) were non-positive. Figure~\ref{fig:simulation-main}~(c) shows downward bias in all 18 settings. For each combination of $K$ and $c_\mu$, relative RMSE decreases as $\kappatot$ increases (Fig.~\ref{fig:simulation-main}~(d)). Increasing $c_\mu$ from $300$ to $900$ reduces both the magnitude of the relative bias and the relative RMSE. The largest errors occur in the most heterogeneous four-component settings, particularly when $c_\mu=300$. Supplementary Section~\ref{supp_sec:simulations} gives the full results and additional experiments.

We evaluated the nominal $95\%$ intervals based on Theorem~\ref{thm:origin_clt}
for the two- and three-component Thomas scenarios at $L=20,40,80$. We used
$h=0.5L^{-1/2}$ and $a_R=0.5625h$. All 3000 replicates yielded finite intervals.
Empirical coverage of $\kappatot$ ranged from $94.4\%$ to $96.4\%$. Median interval widths decreased with $L$ in both scenarios
(Supplementary Section~\ref{supp_sec:clt_coverage}).

%

\section{Discussion and extensions}\label{sec:discussion}

When several cluster processes are observed as a single point pattern, a natural question is how many cluster centres there are per unit area. Under the common scale-family and mean-size restrictions, a known shape factor converts the value and curvature of the pair correlation function at the origin into total parent intensity, without requiring recovery of the individual components. The area transformation then permits boundary estimation of the value and derivative needed by that identity. Strong uniform rates establish consistency, while Theorem~\ref{thm:origin_clt} gives a joint normal approximation and the variance of the parent-intensity estimator for deterministic tuning. Negligible bias requires a bandwidth condition stronger than consistency alone. The coverage results concern the deterministic bandwidth and fitting radius used in Supplementary Section~\ref{supp_sec:clt_coverage}.

The regular experiments exhibit a systematic downward bias, particularly in heterogeneous-component designs. Local smoothing and polynomial approximation both contribute, as shown in Supplementary Section~\ref{Appendix:amse_derivation}. Increasing the polynomial degree does not, by itself, remove the boundary smoother's contribution. Supplementary Section~\ref{supp_sec:bias_explaination} illustrates how incomplete recovery of a component can affect the curvature ratio. The unlabelled patterns do not determine which components account for the observed bias. Bias correction or selection specifically targeting the derivative functional would require a separate assessment before replacing the present numerical procedure.

Assumption~\ref{ass:scaling} cannot generally be assessed from a pair-correlation fit alone. Remark~\ref{rem:mean_scale_sensitivity} gives the population target under departures from this assumption. LiDAR therefore supplies a motivation for the model, rather than empirical validation of the restriction. The calibration and target regions must have the same shape factor, and the mean–scale relation must hold in both. If the calibration window stays fixed, uncertainty in the estimated shape factor can persist as the target window grows. Supplementary Section~\ref{supp_sec:estimating_shape_constant_experiment} examines the finite-window difficulty of estimating the shape factor.

All asymptotic results assume that the component parameters are fixed and that $g(0)-1>0$. They are not uniform as the clustering signal tends to zero. The denominator amplifies errors near this boundary, as shown by the extreme errors and failed estimates in Supplementary Section~\ref{supp_sec:near_poisson_experiment}. The correctly specified one-component Thomas benchmark in Supplementary Section~\ref{supp_sec:correctly_specified_thomas_experiment} gave a smaller relative RMSE than the aggregate estimator in each of the four settings examined. The aggregate estimator also applies when the observed pattern contains components with different scales.

Extensions to other dimensions or non-Poisson offspring require new identification statements. With a volume-scaled mean cluster size in dimension $d$, the same curvature ratio is generally a scale-weighted total rather than the unweighted parent intensity. For general offspring counts, second factorial moments enter the PCF and need additional restrictions. Inhomogeneous versions likewise require conditions on intensity reweighting \citep{baddeley2000interaction,baddeley2025improved}.

\section*{Declaration of the use of generative AI and AI-assisted technologies}

During the preparation of this work, the authors used ChatGPT Sol \& Astra versions 6--6.2 to improve language, assist with code editing, and support elaboration and verification of mathematical arguments. After using this service, the authors reviewed and edited the content as necessary and take full responsibility for the publication's content.

\clearpage
\section*{Supplementary material}
\pdfbookmark[0]{Supplementary material}{supplement}
\titlecontents{section}[3.5em]{\bfseries}{\contentslabel{3.5em}}{}{\hfill\contentspage}
\titlecontents{subsection}[7em]{}{\contentslabel{4em}}{}{\titlerule*[0.7em]{.}\contentspage}
\startcontents[supp]
\printcontents[supp]{}{1}{\setcounter{tocdepth}{2}}
\clearpage
\allowdisplaybreaks[1]
\renewcommand{\thesection}{S\arabic{section}}
\renewcommand{\thefigure}{S\arabic{figure}}
\renewcommand{\thetable}{S\arabic{table}}
\renewcommand{\theHsection}{supp.\arabic{section}}
\renewcommand{\theHfigure}{supp.\arabic{figure}}
\renewcommand{\theHtable}{supp.\arabic{table}}
\setcounter{section}{0}
\setcounter{figure}{0}
\setcounter{table}{0}
\setcounter{remark}{0}
\setcounter{assumption}{0}
\setcounter{definition}{0}
\setcounter{proposition}{0}
\setcounter{lemma}{0}
\setcounter{theorem}{0}
\setcounter{example}{0}
\setcounter{corollary}{0}
\numberwithin{equation}{section}
\numberwithin{proposition}{section}
\numberwithin{lemma}{section}
\numberwithin{corollary}{section}
\numberwithin{theorem}{section}
\numberwithin{example}{section}
\numberwithin{definition}{section}
\numberwithin{assumption}{section}
\providecommand{\theHremark}{}\renewcommand{\theHremark}{supp.\arabic{section}.\arabic{remark}}
\providecommand{\theHassumption}{}\renewcommand{\theHassumption}{supp.\arabic{section}.\arabic{assumption}}
\providecommand{\theHdefinition}{}\renewcommand{\theHdefinition}{supp.\arabic{section}.\arabic{definition}}
\providecommand{\theHproposition}{}\renewcommand{\theHproposition}{supp.\arabic{section}.\arabic{proposition}}
\providecommand{\theHlemma}{}\renewcommand{\theHlemma}{supp.\arabic{section}.\arabic{lemma}}
\providecommand{\theHtheorem}{}\renewcommand{\theHtheorem}{supp.\arabic{section}.\arabic{theorem}}
\providecommand{\theHexample}{}\renewcommand{\theHexample}{supp.\arabic{section}.\arabic{example}}
\providecommand{\theHcorollary}{}\renewcommand{\theHcorollary}{supp.\arabic{section}.\arabic{corollary}}
\providecommand{\theHequation}{}\renewcommand{\theHequation}{supp.\arabic{section}.\arabic{equation}}
\section{Point-process preliminaries}
For completeness, this section recalls the standard point-process definitions used in
the main paper \citep{supp-daley2003,supp-moller2003,supp-illian2008,supp-chiu2013}. The norm $\|\cdot\|$ is Euclidean, $B(0,R)$ is the closed
ball with centre zero and radius $R$, and
$A\oplusm B=\{a+b:a\in A,b\in B\}$ denotes Minkowski addition.

Let $X$ be a simple, locally finite point process on $\mathbb{R}^2$ with associated
counting measure $N(\cdot)$. For $y\in\mathbb{R}^2$, let $\theta_y$ denote translation
by $y$:
\begin{equation*}
\theta_yX:=\{x-y:x\in X\},
\qquad
(\theta_yN)(A):=N(A+y),
\qquad
A\in\mathcal{B}(\mathbb{R}^2).
\end{equation*}
Write $\mathcal{B}(\mathbb{R}^2)$ for the Borel $\sigma$-algebra and
$\mathcal{B}_b(\mathbb{R}^2)$ for the bounded Borel sets. The process is stationary if
$\theta_yX\stackrel{d}{=}X$ for every $y\in\mathbb{R}^2$. For stationary $X$ with
intensity $\lambda>0$,
\begin{equation*}
\mathbb{E}\{N(B)\}=\lambda |B|,
\qquad
B\in\mathcal{B}_b(\mathbb{R}^2).
\end{equation*}

Its second-order factorial moment measure is
\begin{equation*}
\alpha^{(2)}(A\times B)
:=
\mathbb{E}\!\left[
\sum_{x,y\in X}^{\neq}
\mathbf{1}_A(x)\mathbf{1}_B(y)
\right],
\qquad
A,B\in\mathcal{B}_b(\mathbb{R}^2),
\end{equation*}
where $\sum^{\neq}$ denotes the sum over ordered distinct pairs. If
$\alpha^{(2)}$ is absolutely continuous with respect to Lebesgue measure on
$\mathbb{R}^2\times\mathbb{R}^2$, its Radon-Nikodym derivative
$\rho_2(x,y)$ satisfies
\begin{equation*}
\alpha^{(2)}(A\times B)
=
\int_A\int_B \rho_2(x,y)\,\mathrm{d}y\,\mathrm{d}x.
\end{equation*}
For stationary $X$,
\begin{equation*}
\rho_2(x,y)=\rho_2^{\mathrm{red}}(y-x)=\lambda^2g(y-x),
\qquad x\neq y,
\end{equation*}
where $g:\mathbb{R}^2\to[0,\infty)$ is the pair correlation function (PCF). If $X$ is
isotropic, $g(z)$ depends only on $r=\|z\|$, and we write $g(z)=g(r)$.

\begin{definition}[Poisson point process]
A point process $X$ on $\mathbb{R}^2$ is homogeneous Poisson with intensity
$\lambda>0$ if
\begin{enumerate}
\item $N(B)\sim\mathrm{Poisson}(\lambda |B|)$ for every
$B\in\mathcal{B}_b(\mathbb{R}^2)$;
\item for every finite collection of disjoint
$B_1,\ldots,B_k\in\mathcal{B}_b(\mathbb{R}^2)$, the random variables
$N(B_1),\ldots,N(B_k)$ are independent.
\end{enumerate}
\end{definition}
\begin{remark}
A homogeneous Poisson point process is stationary and isotropic, and its PCF satisfies
$g(z)\equiv1$.
\end{remark}
\begin{definition}[Cluster process]
Let $\Phi$ be a point process on $\mathbb{R}^2$, called the \emph{centre process}.
Conditionally on $\Phi$, let $\{C_z:z\in\Phi\}$ be independent copies of a finite
point process $C$ on $\mathbb{R}^2$, called the \emph{typical cluster}, independent
of $\Phi$. The process with counting measure
\begin{equation*}
N(A)
:=
\sum_{z\in\Phi}\sum_{u\in C_z}\mathbf{1}_A(z+u),
\qquad
A\in\mathcal{B}_b(\mathbb{R}^2),
\end{equation*}
is a cluster process. If $\Phi$ is stationary and the law of $C_z$ does not depend
on $z$, then $X$ is stationary.
\end{definition}
\begin{definition}[Neyman--Scott process]
A Neyman--Scott process is a cluster process whose centre process $\Phi$ is a
homogeneous Poisson process with intensity $\kappa>0$. In the Poisson offspring case
considered in the main paper, each $z\in\Phi$ generates
\begin{equation*}
C_z:=\{U_{z,1},\ldots,U_{z,M_z}\},
\qquad
M_z\sim\mathrm{Poisson}(\mu),
\end{equation*}
where $\mu>0$ and, conditionally on $M_z$, the displacements
$U_{z,1},\ldots,U_{z,M_z}$ are i.i.d.\ with density $f$ on $\mathbb{R}^2$.
The clusters are mutually independent and independent of $\Phi$. Only the offspring
points $z+U_{z,j}$ are retained. The resulting process has intensity
$\lambda=\kappa\mu$
\citep{supp-moller2003,supp-baddeley2022}.
\end{definition}

For a Neyman--Scott process with offspring density $f$,
\begin{equation*}
g(z)
=
1+\frac{1}{\kappa}\,(f*\widetilde f)(z),
\qquad
\widetilde f(u):=f(-u),
\qquad
z\in\mathbb{R}^2,
\end{equation*}
where
\begin{equation*}
(f*\widetilde f)(z)
:=
\int_{\mathbb{R}^2}f(u)\widetilde f(z-u)\,\mathrm{d}u
=
\int_{\mathbb{R}^2}f(u)f(u-z)\,\mathrm{d}u.
\end{equation*}
If $f$ is isotropic, then $g(z)$ depends only on $r=\|z\|$
\citep{supp-baddeley2022}.

\begin{definition}[Thomas process]
The Thomas process is the Neyman--Scott process with isotropic Gaussian displacement
density
\begin{equation*}
f(u)
=
\frac{1}{2\pi\sigma^2}
\exp\!\left(-\frac{\|u\|^2}{2\sigma^2}\right),
\qquad
u\in\mathbb{R}^2,
\end{equation*}
for some $\sigma>0$. It is stationary and isotropic, has intensity
$\lambda=\kappa\mu$, and its PCF is
\begin{equation*}
g(z)
=
1+\frac{1}{\kappa}(f*f)(z)
=
1+\frac{1}{4\pi\kappa\sigma^2}
\exp\!\left(-\frac{\|z\|^2}{4\sigma^2}\right),
\qquad
z\in\mathbb{R}^2.
\end{equation*}
\citep{supp-moller2003,supp-baddeley2022}
\end{definition}
%

\subsection{Conditions for the strong uniform rates}
\label{sm:rate_assumptions}

We work under two-dimensional analogues of the assumptions used by \cite{supp-heinrich1997}, with their pointwise Lipschitz condition, imposed on the kernel, replaced by Assumption~\ref{ass:kernel_moments}(iii).

\begin{assumption}[Windows and edge correction]\label{ass:windows_edge}
For each $n$, after a translation if necessary,
\begin{equation*}
W_n=[0,L_n]^2,
\qquad L_n \asymp n.
\end{equation*}
For every $v\in\R^2$,
\begin{equation}\label{eq:edge_unbiasedness}
\int_{\R^2}
\1_{W_n}(x)\1_{W_n}(x+v)e_n(v)\,dx=1
\quad\text{whenever }|W_n\cap(W_n-v)| > 0,
\end{equation}
and there is a constant $C_e<\infty$ such that, for every fixed $R<\infty$ and all sufficiently large $n$,
\begin{equation}\label{eq:edge_bounds}
0\leq e_n(v)\leq \frac{C_e}{|W_n|}
\quad\text{for }\|v\|\leq R,
\end{equation}
\end{assumption}
\begin{remark}
    The translation correction
    \begin{equation*}
    e_n(v)=|W_n\cap(W_n-v)|^{-1}
    \end{equation*}
    satisfies \eqref{eq:edge_unbiasedness}, and it satisfies \eqref{eq:edge_bounds} uniformly on bounded displacement sets.
\end{remark}
\begin{remark}\label{rem:general_windows_rates}
Square windows simplify the indexing in the parity-block construction and are retained throughout the stated results. The strong uniform rates do not require this particular shape. For example, let $W_n=L_nW_*$, where $W_*$ is a fixed bounded Lipschitz window of area one, and retain $L_n\asymp n$, the exact edge identity \eqref{eq:edge_unbiasedness}, the uniform edge bound
\eqref{eq:edge_bounds}, and all other dependence, smoothing, blocking and fitting-scale conditions of this section. Translation correction satisfies both edge conditions for these windows.
For the CLT, only the small-displacement overlap condition in Remark~\ref{rem:clt_window_shape} is needed in place of the explicit square-overlap expansion. We keep square windows for simplicity
and to match the simulation design.
\end{remark}

The next assumption imposes the dependence and moment conditions needed to approximate separated blocks by independent copies and to control their pair sums. First, the definition of absolute regularity is recalled \citep{supp-heinrich1997}. Write $E_s=[-s,s]^2$.

\begin{definition}[Absolute regularity]\label{def:absolute_regularity}
For a Borel set $A\subset\R^2$, let
\begin{equation*}
\cF_X(A)
:=
\sigma\{N(B):B\subseteq A,\ B\text{ bounded Borel}\}.
\end{equation*}
For two sub-$\sigma$-fields $\mathcal A$ and $\mathcal B$ of the
underlying probability space, define their absolute-regularity coefficient by
\begin{equation*}
\beta(\mathcal A,\mathcal B)
=
\frac{1}{2}
\sup
\sum_{i=1}^{I}\sum_{j=1}^{J}
\left|
\mathbb P(A_i\cap B_j)
-
\mathbb P(A_i)\mathbb P(B_j)
\right|.
\end{equation*}
Here, the supremum is taken over all pairs of finite measurable
partitions $\{A_1,\ldots,A_I\}$ and $\{B_1,\ldots,B_J\}$ of the
underlying sample space such that $A_i\in\mathcal A$ and
$B_j\in\mathcal B$. Thus,
$\beta\!\left(\cF_X(E_s),\cF_X(E_{s+t}^{\,c})\right)$
measures the dependence between the point configuration inside $E_s$
and that outside $E_{s+t}$.
\end{definition}
\begin{assumption}[Absolute regularity  or $\beta$-mixing, moments, and product densities]
\label{ass:mixing_moments}
Let $E_s=[-s,s]^2$. There is a non-increasing function
$\beta_X:[1,\infty)\to[0,1]$, with $\beta_X(t)\to0$, such that
\begin{equation*}
\beta\!\left(\cF_X(E_s),\cF_X(E_{s+t}^{\,c})\right)
\leq
\left(\frac{s+t}{t}\right)\beta_X(t),
\qquad s,t\geq1.
\end{equation*}
For some $\gamma>2$,
\begin{equation}\label{eq:local_moment}
\E\{N([0,1]^2)^{2\gamma}\}<\infty.
\end{equation}
For $j=2,3,4$, the full order-$j$ product density $\rho_j$ exists;
its reduced version $\rho_j^{\mathrm{red}}$ is defined by
\[
 \rho_j(x_1,\ldots,x_j)=\rho_j^{\mathrm{red}}(x_2-x_1,\ldots,x_j-x_1).
\]
For every fixed $R<\infty$,
\begin{align}
\sup_{\|v\|\leq R}\rho_2^{\mathrm{red}}(v)&<\infty,
\label{eq:rho2_bound}\\
\sup_{\|u\|,\|v\|\leq R}\rho_3^{\mathrm{red}}(u,v)&<\infty, \nonumber\\
\sup_{\substack{\|u\|,\|v\|\leq R\\w\in\R^2}}
\rho_4^{\mathrm{red}}(u,w,v+w)&<\infty. \nonumber
\end{align}
Moreover, one of the following holds:
\begin{enumerate}
\item $\beta_X(t)=O(t^{-q_\beta})$ for some $q_\beta>4\gamma/(\gamma-2)$;
\item $\beta_X(t)=O\{\exp(-c t^b)\}$ for some $b,c>0$;
\item $X$ is $m$-dependent, that is, $\beta_X(t_0)=0$ for some
$t_0<\infty$.
\end{enumerate}
\end{assumption}
\begin{example} \label{example:thomas_superposition_mixing_bound_rate}
    Suppose that $X$ is a finite superposition of $K$ independent Thomas processes $(X_i)$ with fixed parameters. Write $\sigma_i=s_i$ for the Gaussian displacement standard deviation and let
    \begin{equation*}
    \sigma_{\max}=\max_{1\leq i\leq K}\sigma_i.
    \end{equation*}
    Such a process has moments of all orders and bounded product densities of every fixed order. Moreover, its absolute regularity coefficient decays exponentially.
    For a Poisson cluster process in dimension two, \citet{supp-heinrich1997}
    give
    \begin{equation*}
    \beta_{X_i}(t)
    \leq
    C_i
    \E\left[
    R_{C,i}^2
    \mathbf{1}\{R_{C,i}\geq t/4\}
    \right],
    \end{equation*}
    where $R_{C,i}$ is the radius of a typical cluster. For a Thomas
    component, the Gaussian displacement distribution gives
    \begin{equation*}
    \Pp(R_{C,i}\geq r)
    \leq
    \mu_i
    \exp\left(
    -\frac{r^2}{2\sigma_i^2}
    \right),
    \end{equation*}
    and therefore
    \begin{equation*}
    \E\left[
    R_{C,i}^2
    \mathbf{1}\{R_{C,i}\geq r\}
    \right]
    \leq
    \mu_i
    (r^2+2\sigma_i^2)
    \exp\left(
    -\frac{r^2}{2\sigma_i^2}
    \right).
    \end{equation*}
    Since the $K$ components are independent and $K$ is fixed, the
    absolute-regularity coefficient of their superposition is bounded by
    the sum of the component coefficients. Hence,
    \begin{equation*}
    \beta_X(t)
    \leq
    C(1+t^2)
    \exp\left(
    -\frac{t^2}{32\sigma_{\max}^2}
    \right)
    =
    O\{\exp(-c_Tt^2)\},
    \end{equation*}
    for any $0<c_T<1/(32\sigma_{\max}^2)$.
\end{example}

The next assumption controls bandwidth $h_n$, which acts on the area scale, while $a_{R,n}$ determines the range used for extrapolation to zero.

\begin{assumption}[Kernel and smoothing range]\label{ass:kernel_appendix}
Let $h_n$ be a sequence of bandwidths for the boundary kernel estimator, then
\begin{equation*}
h_n\to0,
\qquad
\frac{L_n^2h_n}{\log L_n}\to\infty,
\qquad
h_n^{-1}=O(L_n^{\ell_h})
\quad\text{for some }\ell_h<\infty.
\end{equation*}
The fitting range satisfies
\begin{equation}\label{eq:fitting_inside_boundary}
a_{R,n}=\pi R_n^2\leq \rho h_n
\end{equation}
for all sufficiently large $n$, where $\rho$ is the constant in Assumption~\ref{ass:kernel_moments}(ii). Finally, $u$ is twice continuously differentiable on a fixed interval $[0,a_*]$ containing $[0,a_{R,n}+Ch_n]$ eventually.
\end{assumption}

In the proof, $t_n$ is the side length of the square blocks partitioning
$W_n$. Larger blocks improve separation but increase the block-moment
contribution, while $t_n=o(L_n)$ ensures that the number of blocks
diverges. The constant $R_0$ bounds the displacement range reached by the
kernel.

\begin{assumption}[Blocking sequence]\label{ass:blocking}
Choose $R_0\geq 1$ such that
\begin{equation*}
\sup_n\sqrt{\frac{a_*+Ch_n}{\pi}} < R_0 <\infty.
\end{equation*}
There is a positive sequence $t_n=o(L_n)$, satisfying $t_n-2R_0\geq1$ for all sufficiently large $n$, such that,
\begin{equation*}
\sum_{n=1}^{\infty}
\left(\frac{L_n}{t_n}\right)^2
\beta_X(t_n-2R_0)<\infty.
\end{equation*}
For the three mixing settings in Assumption~\ref{ass:mixing_moments}, the choices used by \cite{supp-heinrich1997}, specialized to dimension two are
\begin{equation*}
t_n = 
\begin{cases}
2R_0 + \{L_n^3\log L_n(\log\log L_n)^2\}^{1/(q_\beta+2)},
&\beta_X(t)=O(t^{-q_\beta}),\\
2R_0 + (4\log L_n/c)^{1/b},
&\beta_X(t)=O\{\exp(-ct^b)\},\\
2R_0+t_0, \quad t_0\geq 1,
&X\text{ is }m\text{-dependent}.
\end{cases}
\end{equation*}
\end{assumption}

Proposition~\ref{prop:uniform_area_rates} of the main paper summarises the required uniform convergence of the boundary-corrected
area estimator in a shrinking neighbourhood of the origin. The proof is cleanest after separating the deterministic intensity normalisation from the random normalisation used in the practical estimator. Recall that
\begin{equation*}
\widehat\lambda_{2,n}
:=\frac{N_n(N_n-1)}{|W_n|^2}
\end{equation*}
and, for $a\geq0$ and $N_n\geq2$, let
\begin{align*}
\widetilde u_n(a)
&:=\lambda^{-2}
\sum_{x_1,x_2\in X\cap W_n}^{\neq}
K_{h_n}^{+}\!\left(a\mid \pi\|x_2-x_1\|^2\right)e_n(x_2 -x_1),\\
\widehat u_n(a)
&:=\widehat g_{A,n}^{\mathrm{corr}}\!\left(\sqrt{a/\pi}\right)
=\frac{\lambda^2}{\widehat\lambda_{2,n}}\widetilde u_n(a).
\end{align*}
Set $\widehat u_n(a)=\widetilde u_n(a)=0$ when $N_n<2$, as in Section~\ref{sec:strong_consistency}.

The blocking and concentration arguments used in the proof of Proposition~\ref{prop:uniform_area_rates} lead to two stochastic rates. The sequence $s_n$ controls the uniform fluctuations of the deterministically normalized kernel estimator, whereas $q_n$ controls the error induced by estimating its intensity normalisation. In each case, the first term represents the variance contribution and the second arises from the block-moment term in the Fuk--Nagaev bound. For completeness, we include the Fuk--Nagaev inequality in Supplementary Section~\ref{appendix:fuk_nagaev}.

Let
\begin{equation}\label{eq:sn_definition}
s_n
=
\frac{(\log L_n)^{1/2}}{(L_n^2h_n)^{1/2}}
+
(\log L_n)^{\eta}h_n^{-1}
 t_n^{\,2(\gamma-1)/(\gamma+1)}
 L_n^{-(2\gamma-3)/(\gamma+1)},
\qquad
\eta>\frac{1}{\gamma+1}.
\end{equation}
Define also
\begin{equation}\label{eq:qn_definition}
q_n = \frac{(\log L_n)^{1/2}}{L_n} +
(\log L_n)^{\zeta}
 t_n^{\,2(\gamma-1)/\gamma}
 L_n^{-(2\gamma-3)/\gamma},
\qquad
\zeta>\frac{1}{\gamma}.
\end{equation}

The final assumption requires the combined stochastic error, represented by $s_n+q_n$, and the kernel bias, of order $h_n^2$, to vanish faster than the area-scale fitting range $a_{R,n}$. This is needed because estimation of the local-linear slope amplifies a uniform estimation error by a factor of order $a_{R,n}^{-1}$.

\begin{assumption}[Compatibility of smoothing and fitting scales]
\label{ass:scale_compatibility}
The bandwidth $h_n$ and fitting radius $R_n$ satisfy
\begin{align*}
        R_n\to0,
        \qquad
        a_{R,n}:=\pi R_n^2\to0,
        \qquad
        \frac{s_n+h_n^2 + q_n}{a_{R,n}}\to0 .
\end{align*}
\end{assumption}
%

\section{Proof of Lemma~\ref{lem:superposed_scale_family}}
\label{sm:proof_of_superposed_scale_family_lemma}

\begin{proof}
Fix $i$ and let $z\in\mathbb{R}^2$ satisfy $\|z\|=r$. By \eqref{eq:pcf_neymann-scott},
Assumption~\ref{ass:same_scale_family}, and a change of variables in the convolution,
\begin{equation}\label{eq:pcf_g_i}
g_i(r)-1
=
\frac{1}{\kappa_i}(f_i * \widetilde{f}_i)(z) 
=
\frac{1}{\kappa_i s_i^2}(f_0 * \widetilde{f}_0)(z/s_i) 
=
\frac{1}{\kappa_i s_i^2}\,\phi_0(r/s_i).
\end{equation}
For $x\neq y$, let $\rho_{2,i}(x,y)$ denote the second-order product density of $X_i$.
Independence of the components gives
\begin{equation*}
\rho_2(x,y)
=
\sum_{i=1}^K \rho_{2,i}(x,y)
+
\sum_{i\neq j}\lambda_i\lambda_j.
\end{equation*}
Using stationarity and isotropy,
\begin{equation*}
\lambda^2 g(r)
=
\sum_{i=1}^K \lambda_i^2 g_i(r)
+
\sum_{i\neq j}\lambda_i\lambda_j 
=
\sum_{i=1}^K \lambda_i^2\{g_i(r)-1\}
+
\lambda^2,
\end{equation*}
and therefore
\begin{equation*}
g(r)-1
=
\sum_{i=1}^K
\left(\frac{\lambda_i}{\lambda}\right)^2
\{g_i(r)-1\}.
\end{equation*}
Substituting \eqref{eq:pcf_g_i} into the above expression yields \eqref{eq:g_general}. Besides, under
Assumption~\ref{ass:scaling},
\begin{equation*}
\lambda_i=\kappa_i\mu_i=c_\mu  \,\kappa_i s_i^2,
\end{equation*}
so \eqref{eq:g_simplified} follows.
\end{proof}
\section{The Fuk--Nagaev inequality}
\label{appendix:fuk_nagaev}

The following standard form of the Fuk--Nagaev inequality is the concentration result used throughout the proof of
Proposition~\ref{prop:uniform_area_rates}.

\begin{lemma}[Fuk--Nagaev inequality]
\label{lem:fuk_nagaev}
Let $\xi_1,\ldots,\xi_m$ be independent random variables satisfying
$\E|\xi_j|^\gamma<\infty$ for some $\gamma\geq2$. Then, for every $x>0$,
\begin{align}
\Pp\left(
\left|
\sum_{j=1}^{m}\{\xi_j-\E\xi_j\}
\right|
\geq x
\right)
\leq
2\exp\left\{
-c_{1,\gamma}
\frac{x^2}{\sum_{j=1}^{m}\Var(\xi_j)}
\right\}+
c_{2,\gamma}x^{-\gamma}
\sum_{j=1}^{m}
\E|\xi_j-\E\xi_j|^\gamma,
\label{eq:fuk_nagaev}
\end{align}
where
\begin{equation*}
c_{1,\gamma}
=
\frac{2e^{-\gamma}}{\gamma+2},
\qquad
c_{2,\gamma}
=
2\left(1+\frac{2}{\gamma}\right)^\gamma.
\end{equation*}
\end{lemma}

This is the form given by \citet[Proposition~4.1]{supp-heinrich1997},
based on the inequality of \citet{supp-fuk1971}. Since
\begin{equation*}
\E|\xi_j-\E\xi_j|^\gamma
\leq
2^\gamma\E|\xi_j|^\gamma,
\end{equation*}
\eqref{eq:fuk_nagaev} may be applied directly using the uncentred
moment bounds derived below.

\section{Independent approximation of separated blocks}
\label{Appendix:independent_block_approximation}

The following result adapts Proposition~4.2 of
\citet{supp-heinrich1997} to the block construction used in this
paper. Its proof is included for completeness. For measures $P$ and $Q$, denote the total variation distance as
\begin{equation*}
\|P-Q\|_{\mathrm{TV}}
:=
\sup_A|P(A)-Q(A)|.
\end{equation*}

Let $t_n^\star$ be a sequence satisfying
Assumption~\ref{ass:blocking}, and set
\begin{equation*}
m_n
=
\left\lfloor\frac{L_n}{2t_n^\star}\right\rfloor,
\qquad
t_n
=
\frac{L_n}{2m_n}.
\end{equation*}
Since $t_n^\star=o(L_n)$, we have $m_n\to\infty$ and
$t_n/t_n^\star\to1$. Moreover, $t_n\geq t_n^\star$ and
$\beta_X$ is non-increasing, so
\begin{equation*}
\left(\frac{L_n}{t_n}\right)^2
\beta_X(t_n-2R_0)
\leq
\left(\frac{L_n}{t_n^\star}\right)^2
\beta_X(t_n^\star-2R_0).
\end{equation*}
Hence, $t_n$ retains the summability property in
Assumption~\ref{ass:blocking}. Since $t_n/t_n^\star\to1$, replacing $t_n^\star$ by $t_n$ leaves the sequences in \eqref{eq:sn_definition}--\eqref{eq:qn_definition} asymptotically equivalent. We henceforth retain the notation $t_n$, $s_n$, and $q_n$.

Let
\begin{equation*}
I_{m_n}:=\{0,\ldots,m_n-1\}^2,
\qquad
I_2:=\{0,1\}^2,
\end{equation*}
and define
\begin{equation}\label{eq:block_definition}
B_{nz}^{y}
:=t_n(2z+y)+[0,t_n)^2,
\qquad z\in I_{m_n},\quad y\in I_2.
\end{equation}
\begin{proposition}[Independent-block approximation]
\label{prop:independent_block_approximation}
Fix $y\in I_2$. For each $z\in I_{m_n}$, let $Z_{nz}^{y}$ be a random
element measurable with respect to
\begin{equation*}
\cF_X\!\left(B_{nz}^{y}\oplusm B(0,R_0)\right).
\end{equation*}
Let $\widetilde Z_{nz}^{y}$, $z\in I_{m_n}$, be independent random
elements such that
\begin{equation*}
\widetilde Z_{nz}^{y}\overset{d}{=}Z_{nz}^{y}.
\end{equation*}
Then, for every measurable set $A$ in the corresponding product
space and all sufficiently large $n$,
\begin{align}
\bigg|
&\Pp\left(
\left(Z_{nz}^{y}\right)_{z\in I_{m_n}}\in A
\right)
-
\Pp\left(
\left(\widetilde Z_{nz}^{y}\right)_{z\in I_{m_n}}\in A
\right)
\bigg|
\nonumber\\
&\qquad\leq
C(m_n^2-1)\beta_X(t_n-2R_0)
\leq
C\left(\frac{L_n}{t_n}\right)^2
\beta_X(t_n-2R_0).
\label{eq:independent_block_approximation}
\end{align}
\end{proposition}
\begin{proof}
Fix $z\in I_{m_n}$ and translate the centre of $B_{nz}^{y}$ to the
origin. The enlarged block
\begin{equation*}
B_{nz}^{y}\oplusm B(0,R_0)
\end{equation*}
is contained in the square
\begin{equation*}
E_{t_n/2+R_0}.
\end{equation*}
Because blocks in the same parity class have centres separated by
at least $2t_n$ in one coordinate, every other enlarged block in that
class lies outside
\begin{equation*}
E_{3t_n/2-R_0}.
\end{equation*}
The separation between these two squares is therefore
$t_n-2R_0$. By stationarity, monotonicity of the absolute-regularity
coefficient, and Assumption~\ref{ass:mixing_moments},
\begin{align}
\beta\bigg(
&\cF_X\!\left(B_{nz}^{y}\oplusm B(0,R_0)\right),
\bigvee_{\substack{z'\in I_{m_n}\\z'\neq z}}
\cF_X\!\left(B_{nz'}^{y}\oplusm B(0,R_0)\right)
\bigg)
\nonumber\\
&\leq
\frac{3t_n/2-R_0}{t_n-2R_0}
\beta_X(t_n-2R_0)
\leq
\left(\frac{3}{2}+2R_0\right)\beta_X(t_n-2R_0),
\label{eq:block_beta_bound}
\end{align}
where the final inequality follows because
$t_n-2R_0\geq1$ for all sufficiently large $n$ (Assumption~\ref{ass:blocking}).

Enumerate $I_{m_n}$ as $z_1,\ldots,z_{m_n^2}$ and denote the joint
distribution of
\begin{equation*}
\left(Z_{nz_1}^{y},\ldots,Z_{nz_j}^{y}\right)
\end{equation*}
by $P_{1:j}$ and the marginal distribution of $Z_{nz_j}^{y}$ by
$P_j$. By the definition of absolute regularity and
\eqref{eq:block_beta_bound},
\begin{equation*}
\left\|
P_{1:j}-P_{1:j-1}\otimes P_j
\right\|_{\mathrm{TV}}
\leq
C\beta_X(t_n-2R_0),
\qquad j=2,\ldots,m_n^2.
\end{equation*}
The triangle inequality for total variation gives
\begin{align*}
\left\|
P_{1:j}-\bigotimes_{\ell=1}^{j}P_\ell
\right\|_{\mathrm{TV}}
\leq
\left\|
P_{1:j}-P_{1:j-1}\otimes P_j
\right\|_{\mathrm{TV}}+
\left\|
P_{1:j-1}-\bigotimes_{\ell=1}^{j-1}P_\ell
\right\|_{\mathrm{TV}}.
\end{align*}
Iterating this inequality yields
\begin{equation*}
\left\|
P_{1:m_n^2}-\bigotimes_{\ell=1}^{m_n^2}P_\ell
\right\|_{\mathrm{TV}}
\leq
C(m_n^2-1)\beta_X(t_n-2R_0).
\end{equation*}
Since $m_n=L_n/(2t_n)$, this proves
\eqref{eq:independent_block_approximation}.
\end{proof}
%

\section{Proof of Proposition~\ref{prop:uniform_area_rates}}
\label{Appendix:proof_proposition_uniform_area_rates}

\begin{proof}
We proceed in five steps.
\subsection*{Expectation and uniform bias}
For $a\geq0$, let
\begin{equation*}
S_n(a)
:=
\sum_{x_1,x_2\in X\cap W_n}^{\neq}
K_{h_n}^{+}\!\left(a\mid \pi\|x_2-x_1\|^2\right)e_n(x_2-x_1),
\end{equation*}
so that $\widetilde u_n(a)=\lambda^{-2}S_n(a)$. By the second-order Campbell formula, stationarity, and \eqref{eq:edge_unbiasedness},
\begin{align*}
\E S_n(a)
&=
\lambda^2
\int_{\R^2}
K_{h_n}^{+}\!\left(a\mid \pi\|v\|^2\right)
 g(\|v\|)\,dv.
\end{align*}
For every measurable $F:[0,\infty)\to\R$ for which either side is finite,
\begin{equation}\label{eq:area_identity}
\int_{\R^2}F(\pi\|v\|^2)\,dv
=
2\pi\int_0^\infty F(\pi r^2)r\,dr
=
\int_0^\infty F(t)\,dt.
\end{equation}
Therefore,
\begin{equation}\label{eq:oracle_expectation}
\E\widetilde u_n(a)
=
\int_0^\infty K_{h_n}^{+}(a\mid t)u(t)\,dt.
\end{equation}
For $0\leq a\leq a_{R,n}$, Taylor's theorem gives
\begin{equation*}
u(t)=u(a)+u^\prime(a)(t-a)+\frac{1}{2}u^{\prime\prime}(\xi_{a,t})(t-a)^2,
\end{equation*}
where $\xi_{a,t}$ is a point between $a$ and $t$.
By \eqref{eq:fitting_inside_boundary}, Assumption~\ref{ass:kernel_moments}~(ii) applies throughout the fitting range. Moreover, Assumption~\ref{ass:kernel_moments}~(i) implies
\begin{equation*}
\int_0^\infty (t-a)^2
\left|K_{h_n}^{+}(a\mid t)\right|\,dt
\leq C h_n^2.
\end{equation*}
Substitution into \eqref{eq:oracle_expectation} yields
\begin{equation*}
\sup_{0\leq a\leq a_{R,n}}
\left|\E\widetilde u_n(a)-u(a)\right|
\leq C h_n^2,
\end{equation*}
which proves \eqref{eq:oracle_bias_rate}.
\subsection*{Block decomposition}

In the sequel, we use the same $m_n, t_n$ as in Section~\ref{Appendix:independent_block_approximation}. Since $L_n = 2\, m_n t_n$, the $4m_n^2$ blocks in \eqref{eq:block_definition} form a partition of $W_n$. Define
\begin{align*}
X_{nz}^{y}(a)
:=\lambda^{-2}
\sum_{x_1,x_2\in X}^{\neq}
&\1_{B_{nz}^{y}}(x_1)\1_{W_n}(x_2)
 e_n(x_2-x_1)\\
&\times K_{h_n}^{+}\!\left(a\mid\pi\|x_2-x_1\|^2\right).
\end{align*}
Then
\begin{equation}\label{eq:block_sum}
\widetilde u_n(a)
=
\sum_{y\in I_2}\sum_{z\in I_{m_n}}X_{nz}^{y}(a).
\end{equation}
Let $R_0$ be the constant from Assumption~\ref{ass:blocking}. By Assumption~\ref{ass:kernel_moments}~(i), $X_{nz}^{y}(a)$ is measurable with respect to
\begin{equation*}
\cF_X\!\left(B_{nz}^{y}\oplusm B(0,R_0)\right).
\end{equation*}
For fixed $y$, distinct enlarged blocks are separated by at least $t_n-2R_0$. Proposition~\ref{prop:independent_block_approximation} permits replacement by independent copies at the cost
\begin{equation}\label{eq:coupling_cost}
C\left(\frac{L_n}{t_n}\right)^2\beta_X(t_n-2R_0).
\end{equation}
\subsection*{Discretization and oscillation envelope}

Let $\tau>0$ be fixed. Put
\begin{equation}\label{eq:mesh_definition}
\delta_n:=\varepsilon\tau s_n h_n,
\end{equation}
where $\varepsilon>0$ will be chosen sufficiently small. Assumption~\ref{ass:scale_compatibility} implies $s_n\to0$.
Hence $\delta_n\leq h_n$ for all sufficiently large $n$. Cover $[0,a_{R,n}]$ by intervals $C_{n1},\ldots,C_{nM_n}$ of diameter at most $\delta_n$, with centres $a_{n1},\ldots,a_{nM_n}$. Since $a_{R,n}\leq a_*$,
\begin{equation}\label{eq:cover_number}
M_n\leq 1+\frac{a_*}{\delta_n}
\leq \frac{C}{s_nh_n}.
\end{equation}
For $a\geq0$ and $0<\delta\leq h$, recall
\begin{equation*}
\Omega_{h,\delta}(a,t)
:=
\sup_{\substack{a'\geq0\\|a'-a|\leq\delta}}
\left|K_h^+(a'\mid t)-K_h^+(a\mid t)\right|.
\end{equation*}
For each $i$, define
\begin{align*}
Y_{nz}^{y,i}
:=\lambda^{-2}
\sum_{x_1,x_2\in X}^{\neq}
&\1_{B_{nz}^{y}}(x_1)\1_{W_n}(x_2)\,e_n(x_2-x_1)
\,
\Omega_{h_n,\delta_n}\!\left(a_{ni},\pi\|x_2-x_1\|^2\right).
\end{align*}
Then
\begin{equation}\label{eq:oscillation_envelope}
\sup_{a\in C_{ni}}
\left|X_{nz}^{y}(a)-X_{nz}^{y}(a_{ni})\right|
\leq Y_{nz}^{y,i}.
\end{equation}
\subsection*{Mean, variance, and moment bounds}

The following estimates hold uniformly in $i$, $y$, and $z$:
\begin{align}
\E Y_{nz}^{y,i}
&\leq
C\frac{t_n^2}{L_n^2}\frac{\delta_n}{h_n},
\label{eq:Y_mean_bound}\\
\Var\!\left(Y_{nz}^{y,i}\right)
&\leq
C\frac{t_n^2}{L_n^4}\frac{\delta_n}{h_n^2},
\label{eq:Y_variance_bound}\\
\E\left(Y_{nz}^{y,i}\right)^\gamma
&\leq
C\left(\frac{t_n^2}{L_n^2h_n}\right)^\gamma,
\label{eq:Y_gamma_bound}\\
\Var\!\left(X_{nz}^{y}(a_{ni})\right)
&\leq
C\frac{t_n^2}{L_n^4h_n},
\label{eq:X_variance_bound}\\
\E\left|X_{nz}^{y}(a_{ni})\right|^\gamma
&\leq
C\left(\frac{t_n^2}{L_n^2h_n}\right)^\gamma.
\label{eq:X_gamma_bound}
\end{align}
We give the details for \eqref{eq:Y_mean_bound}--\eqref{eq:Y_variance_bound}. From \eqref{eq:edge_bounds}, the second-order Campbell formula, \eqref{eq:rho2_bound}, and \eqref{eq:area_identity},
\begin{align*}
\E Y_{nz}^{y,i}
&\leq
\frac{C}{L_n^2}
\int_{B_{nz}^{y}}
\int_{\R^2}
\Omega_{h_n,\delta_n}
\!\left(a_{ni},\pi\|v\|^2\right)
\rho_2^{\mathrm{red}}(v)\,dv\,dx\\
&\leq
C\frac{|B_{nz}^{y}|}{L_n^2}
\int_0^\infty
\Omega_{h_n,\delta_n}(a_{ni},t)\,dt\\
&\leq
C\frac{t_n^2}{L_n^2}\frac{\delta_n}{h_n},
\end{align*}
which proves \eqref{eq:Y_mean_bound}.

For the variance bounds, we use the argument in the proof of
Proposition~5.1 of \citet{supp-heinrich1997}. Define the effective
kernels
\begin{equation*}
f_{n,i}^{Y}(v)
=
L_n^{2}e_n(v)
\Omega_{h_n,\delta_n}
\left(a_{ni},\pi\lVert v\rVert^{2}\right)
\end{equation*}
and
\begin{equation*}
f_{n,i}^{X}(v)
=
L_n^{2}e_n(v)
K_{h_n}^{+}
\left(a_{ni}\mid\pi\lVert v\rVert^{2}\right).
\end{equation*}
The block variables $Y_{nz}^{y,i}$ and $X_{nz}^{y}(a_{ni})$ are,
up to the constant factor $\lambda^{-2}/L_n^{2}$ and the restriction
to $W_n$, block pair sums with kernels $f_{n,i}^{Y}$ and
$f_{n,i}^{X}$, respectively.

By~\eqref{eq:edge_bounds} and Assumption~\ref{ass:kernel_moments}~(iii),
\begin{align*}
\int_{\mathbb{R}^{2}}
\left|f_{n,i}^{Y}(v)\right|^{2}\,dv
&\leq
C
\int_{\mathbb{R}^{2}}
\Omega_{h_n,\delta_n}
\left(a_{ni},\pi\lVert v\rVert^{2}\right)^{2}\,dv \\
&=
C
\int_{0}^{\infty}
\Omega_{h_n,\delta_n}(a_{ni},t)^{2}\,dt \\
&\leq
C\frac{\delta_n}{h_n^{2}}.
\end{align*}
Similarly, Assumption~\ref{ass:kernel_moments}~(i) gives
\begin{align*}
\int_{\mathbb{R}^{2}}
\left|f_{n,i}^{X}(v)\right|^{2}\,dv
&\leq
C
\int_{0}^{\infty}
\left|K_{h_n}^{+}(a_{ni}\mid t)\right|^{2}\,dt \\
&\leq
\frac{C}{h_n}.
\end{align*}

The variance expansion in the proof of Proposition~5.1 of
\citet{supp-heinrich1997} applies to these effective kernels. We make explicit
the dependence on $\delta_n$. Put $h=h_n$, $\delta=\delta_n$,
$\alpha=(\gamma-2)/\gamma$, and abbreviate $f_{n,i}^X,f_{n,i}^Y$ by
$F_X,F_Y$. The kernel assumptions also give
\begin{align*}
 \|F_X\|_\infty&\leq C/h,&\|F_X\|_1&\leq C,\\
 \|F_Y\|_\infty&\leq C/h,&\|F_Y\|_1&\leq C\delta/h.
\end{align*}
Here the norms are Lebesgue norms on $\mathbb R^2$.
For either kernel $F$, the two-point and three-point terms in that
expansion are bounded by $Ct_n^2\|F\|_2^2$ and
$Ct_n^2\|F\|_1^2$, before the common factor $\lambda^{-4}L_n^{-4}$.
For the four-point term, partition the first endpoints into unit squares
and separate square pairs at maximum-norm distance $A$.
The bounded fourth-order product density bounds the near part by
$Ct_n^2(1+A^2)\|F\|_1^2$.
Each unit-square pair score has $L^\gamma$ norm at most
$C\|F\|_\infty$, by the $2\gamma$ count moment.
The absolute-regularity covariance inequality therefore bounds the far
part by
\[
 Ct_n^2\|F\|_\infty^2
 \sum_{j\geq\lfloor A\rfloor} j\beta_X(j-C_*)^\alpha,
\]
where $C_*$ is a fixed enlargement constant and $A$ is sufficiently
large that $j-C_*\geq1$ throughout the sum. The factor $j$ counts the
unit squares in a maximum-norm shell. Window restrictions and the
bounded factor $L_n^2e_n$ preserve these absolute bounds.
In the polynomial case of Assumption~\ref{ass:mixing_moments},
$q_\beta\alpha>4$, and the sum is at most $CA^{2-q_\beta\alpha}$.
Choose $A$ proportional to $h^{-1/2}$ for $F_X$ and to
$\delta^{-1/2}$ for $F_Y$. The preceding $L^2$ estimates show that all
three contributions are respectively $O(t_n^2/h)$ and
$O(t_n^2\delta/h^2)$. Exponential decay gives the same bounds, while
finite dependence makes the far sum vanish for large $A$.
Restoring the factor $\lambda^{-4}L_n^{-4}$ proves
\eqref{eq:Y_variance_bound} and \eqref{eq:X_variance_bound}.

To prove \eqref{eq:Y_gamma_bound} and
\eqref{eq:X_gamma_bound}, cover $B_{nz}^{y}$ by
$H_n=O(t_n^2)$ unit squares $Q_1,\ldots,Q_{H_n}$. By
Assumption~\ref{ass:kernel_moments}~(i),
\begin{equation*}
\left|K_{h_n}^{+}(a\mid t)\right|
+
\Omega_{h_n,\delta_n}(a,t)
\leq \frac{C}{h_n}.
\end{equation*}
Moreover, since $\delta_n\leq h_n$, both functions vanish unless the corresponding displacement is bounded by the fixed constant $R_0$. Let $Q_j^{(R_0)}$ denote the $R_0$-enlargement of $Q_j$. Using \eqref{eq:edge_bounds}, both block variables are therefore bounded in absolute value by
\begin{equation*}
\frac{C}{L_n^2h_n}
\sum_{j=1}^{H_n}N(Q_j)N\!\left(Q_j^{(R_0)}\right).
\end{equation*}
Each $Q_j^{(R_0)}$ can be covered by a fixed number of unit squares.
Hence, by stationarity, \eqref{eq:local_moment}, and Hölder's
inequality,
\begin{equation*}
\sup_j
\E\!\left[\{N(Q_j)N\!\left(Q_j^{(R_0)}\right)\}^{\gamma}\right]
<\infty.
\end{equation*}
Applying
\begin{equation*}
\left(\sum_{j=1}^{H_n}Z_j\right)^\gamma
\leq H_n^{\gamma-1}\sum_{j=1}^{H_n}Z_j^\gamma,
\qquad Z_j\geq0,
\end{equation*}
and using $H_n=O(t_n^2)$ gives
\eqref{eq:Y_gamma_bound} and \eqref{eq:X_gamma_bound}.

Since $|I_{m_n}|=m_n^2\asymp L_n^2/t_n^2$, the preceding bounds imply
\begin{align}
\sum_{z\in I_{m_n}}\Var\!\left(X_{nz}^{y}(a_{ni})\right)
&\leq \frac{C}{L_n^2h_n},
\label{eq:X_variance_sum}\\
\sum_{z\in I_{m_n}}\E\left|X_{nz}^{y}(a_{ni})\right|^\gamma
&\leq
C t_n^{2\gamma-2}L_n^{2-2\gamma}h_n^{-\gamma},
\label{eq:X_moment_sum}\\
\sum_{z\in I_{m_n}}\E Y_{nz}^{y,i}
&\leq C\frac{\delta_n}{h_n},
\label{eq:Y_mean_sum}\\
\sum_{z\in I_{m_n}}\Var\!\left(Y_{nz}^{y,i}\right)
&\leq C\frac{\delta_n}{L_n^2h_n^2},
\label{eq:Y_variance_sum}\\
\sum_{z\in I_{m_n}}\E\left(Y_{nz}^{y,i}\right)^\gamma
&\leq
C t_n^{2\gamma-2}L_n^{2-2\gamma}h_n^{-\gamma}.
\label{eq:Y_moment_sum}
\end{align}
By \eqref{eq:mesh_definition} and \eqref{eq:Y_mean_sum}, $\varepsilon$ may be chosen sufficiently small that
\begin{equation}\label{eq:Y_mean_small}
\sum_{z\in I_{m_n}}\E Y_{nz}^{y,i}
\leq \frac{\tau s_n}{48}
\end{equation}
uniformly in $i$ and $y$.
\subsection*{Fuk--Nagaev bound and summability}
Using \eqref{eq:block_sum}, the triangle inequality, and the four parity classes,
\begin{align*}
&\Pp\left(
\sup_{0\leq a\leq a_{R,n}}
\left|\widetilde u_n(a)-\E\widetilde u_n(a)\right|
\geq \tau s_n
\right)\\
&\quad\leq
\sum_{y\in I_2}
\Pp\left(
\sup_{0\leq a\leq a_{R,n}}
\left|
\sum_{z\in I_{m_n}}
\{X_{nz}^{y}(a)-\E X_{nz}^{y}(a)\}
\right|
\geq \frac{\tau s_n}{4}
\right).
\end{align*}
Apply Proposition~\ref{prop:independent_block_approximation}
separately for each $y$ to the enlarged block point configurations.
Compute the block functions from their independent copies. Let $\widetilde X_{nz}^{y}(\cdot)$ and $\widetilde Y_{nz}^{y,i}(\cdot)$ denote the resulting independent copies of the block random functions. By \eqref{eq:coupling_cost},
\begin{align*}
&\Pp\left(
\sup_{0\leq a\leq a_{R,n}}
\left|\widetilde u_n(a)-\E\widetilde u_n(a)\right|
\geq \tau s_n
\right)\\
&\quad\leq
\sum_{y\in I_2}
\Pp\left(
\sup_{0\leq a\leq a_{R,n}}
\left|
\sum_{z\in I_{m_n}}
\{\widetilde X_{nz}^{y}(a)-\E\widetilde X_{nz}^{y}(a)\}
\right|
\geq \frac{\tau s_n}{4}
\right)\\
&\qquad+
C\left(\frac{L_n}{t_n}\right)^2
\beta_X(t_n-2R_0).
\end{align*}
For $a\in C_{ni}$, add and subtract the value at the grid point $a_{ni}$. Taking the union over the covering intervals gives
\begin{align*}
&\Pp\left(
\sup_{0\leq a\leq a_{R,n}}
\left|\widetilde u_n(a)-\E\widetilde u_n(a)\right|
\geq \tau s_n
\right)\\
&\quad\leq
\sum_{y\in I_2}\sum_{i=1}^{M_n}
\Pp\left(
\left|
\sum_{z\in I_{m_n}}
\{\widetilde X_{nz}^{y}(a_{ni})
-\E\widetilde X_{nz}^{y}(a_{ni})\}
\right|
\geq\frac{\tau s_n}{8}
\right)\\
&\qquad+
\sum_{y\in I_2}\sum_{i=1}^{M_n}
\Pp\left(
\sup_{a\in C_{ni}}
\left|
\sum_{z\in I_{m_n}}
\left[
\widetilde X_{nz}^{y}(a)-\widetilde X_{nz}^{y}(a_{ni})
-\E\{\widetilde X_{nz}^{y}(a)-\widetilde X_{nz}^{y}(a_{ni})\}
\right]
\right|
\geq\frac{\tau s_n}{8}
\right)\\
&\qquad+
C\left(\frac{L_n}{t_n}\right)^2
\beta_X(t_n-2R_0).
\end{align*}
For the within-cell term, \eqref{eq:oscillation_envelope} and the triangle inequality give
\begin{align*}
&\sup_{a\in C_{ni}}
\left|
\sum_{z\in I_{m_n}}
\left[
\widetilde X_{nz}^{y}(a)-\widetilde X_{nz}^{y}(a_{ni})
-\E\{\widetilde X_{nz}^{y}(a)-\widetilde X_{nz}^{y}(a_{ni})\}
\right]
\right|\\
&\quad\leq
\sum_{z\in I_{m_n}}
\{\widetilde Y_{nz}^{y,i}-\E\widetilde Y_{nz}^{y,i}\}
+
2\sum_{z\in I_{m_n}}\E\widetilde Y_{nz}^{y,i}.
\end{align*}
Moreover, \eqref{eq:Y_mean_small} gives
\begin{equation*}
2\sum_{z\in I_{m_n}}\E Y_{nz}^{y,i}
\leq\frac{\tau s_n}{24}.
\end{equation*}
Thus, the within-cell event requires the centred $\widetilde Y_{nz}^{y,i}$ to exceed $\tau s_n / 8~-~\tau s_n / 24 = \tau s_n / 12$. Consequently,
\begin{align*}
&\Pp\left(
\sup_{0\leq a\leq a_{R,n}}
\left|\widetilde u_n(a)-\E\widetilde u_n(a)\right|
\geq \tau s_n
\right)\\
&\quad\leq
\sum_{y\in I_2}\sum_{i=1}^{M_n}
\Pp\left(
\left|
\sum_{z\in I_{m_n}}
\{\widetilde X_{nz}^{y}(a_{ni})
-\E\widetilde X_{nz}^{y}(a_{ni})\}
\right|
\geq\frac{\tau s_n}{8}
\right)\\
&\qquad+
\sum_{y\in I_2}\sum_{i=1}^{M_n}
\Pp\left(
\left|
\sum_{z\in I_{m_n}}
\{\widetilde Y_{nz}^{y,i}
-\E\widetilde Y_{nz}^{y,i}\}
\right|
\geq\frac{\tau s_n}{12}
\right)\\
&\qquad+
C\left(\frac{L_n}{t_n}\right)^2
\beta_X(t_n-2R_0).
\end{align*}

Applying the Fuk--Nagaev inequality (Lemma~\ref{lem:fuk_nagaev}),
\eqref{eq:X_variance_sum}--\eqref{eq:Y_moment_sum}, and finally using
\eqref{eq:cover_number}, gives
\begin{align}
&\Pp\left(
\sup_{0\leq a\leq a_{R,n}}
\left|\widetilde u_n(a)-\E\widetilde u_n(a)\right|
\geq \tau s_n
\right)\nonumber\\
&\quad\leq
\frac{C}{s_nh_n}
\exp\{-c\tau^2s_n^2L_n^2h_n\}
+
\frac{C}{s_nh_n}
\exp\{-c\tau s_nL_n^2h_n\}\nonumber\\
&\qquad+
C s_n^{-(\gamma+1)}h_n^{-(\gamma+1)}
 t_n^{2\gamma-2}L_n^{2-2\gamma}
+
C\left(\frac{L_n}{t_n}\right)^2
\beta_X(t_n-2R_0).
\label{eq:master_probability_bound}
\end{align}
By the first term in \eqref{eq:sn_definition},
\begin{equation*}
s_n^2L_n^2h_n\geq \log L_n.
\end{equation*}
Since $h_n^{-1}$ grows at most polynomially, the first two terms on the right-hand side of \eqref{eq:master_probability_bound} are summable for sufficiently large $\tau$. By the second term in \eqref{eq:sn_definition},
\begin{align*}
&s_n^{-(\gamma+1)}h_n^{-(\gamma+1)}
 t_n^{2\gamma-2}L_n^{2-2\gamma}\\
&\qquad\leq
L_n^{-1}(\log L_n)^{-\eta(\gamma+1)},
\end{align*}
which is summable because $\eta>1/(\gamma+1)$, and $L_n\asymp n$ by Assumption~\ref{ass:windows_edge}. The final term is summable by Assumption~\ref{ass:blocking}. Hence
\begin{equation*}
\sum_{n=1}^{\infty}
\Pp\left(
\sup_{0\leq a\leq a_{R,n}}
\left|\widetilde u_n(a)-\E\widetilde u_n(a)\right|
\geq \tau s_n
\right)<\infty
\end{equation*}
for sufficiently large $\tau$. The first Borel--Cantelli lemma proves \eqref{eq:oracle_stochastic_rate}.
\subsection*{Transfer to the practical normalisation}

The rate of the random normaliser follows from the same blocking argument applied to the first-order count. Specifically, apply Proposition~\ref{prop:independent_block_approximation} to the block counts $N(B_{nz}^{y})$ and then apply the Fuk--Nagaev inequality (Lemma~\ref{lem:fuk_nagaev}) to their independent copies. For the count variance, partition a block into unit squares.
The count covariance of two squares at separation $j$ is bounded by
$C\beta_X(j-C_*)^\alpha$ for large $j$, with $\alpha=(\gamma-2)/\gamma$.
The shell sum $\sum_j j\beta_X(j-C_*)^\alpha$ is finite under the
mixing assumptions; the finitely many near covariances are bounded by
the local count moment. Summing over the $O(t_n^2)$ anchor squares
gives the variance bound below. Minkowski's inequality and the same
local moment give the displayed centred moment bound.
The block variance and moment bounds are
\begin{equation*}
\Var\{N(B_{nz}^{y})\}\leq Ct_n^2,
\qquad
\E\left|N(B_{nz}^{y})-\E N(B_{nz}^{y})\right|^\gamma\leq Ct_n^{2\gamma}.
\end{equation*}
Consequently, for sufficiently large $\tau$,
\begin{align*}
&\Pp\left(\left|\frac{N(W_n)}{L_n^2}-\lambda\right|\geq\tau q_n\right)\\
&\quad\leq
C\exp\{-c\tau^2q_n^2L_n^2\}
+C\tau^{-\gamma}q_n^{-\gamma}t_n^{2\gamma-2}L_n^{2-2\gamma}
+C\left(\frac{L_n}{t_n}\right)^2\beta_X(t_n-2R_0).
\end{align*}
The definition \eqref{eq:qn_definition}, the condition $\zeta>1/\gamma$, and Assumption~\ref{ass:blocking} make the resulting probability series summable. Hence
\begin{equation*}
\frac{N(W_n)}{L_n^2}-\lambda=O_{\as}(q_n).
\end{equation*}
Since
\begin{equation*}
\widehat\lambda_{2,n}
=\left\{\frac{N(W_n)}{L_n^2}\right\}^2
-\frac{N(W_n)}{L_n^4},
\end{equation*}
we obtain $\widehat\lambda_{2,n}-\lambda^2=O_{\as}(q_n)$ and, because $\lambda>0$,
\begin{equation*}
\left|\frac{\lambda^2}{\widehat\lambda_{2,n}}-1\right|=O_{\as}(q_n),
\end{equation*}
which proves \eqref{eq:normalizer_rate}.

On $\{N_n\geq2\}$, the definition gives
\begin{equation*}
\widehat u_n(a)
=
\frac{\lambda^2}{\widehat\lambda_{2,n}}\widetilde u_n(a).
\end{equation*}
Equations~\eqref{eq:oracle_stochastic_rate} and \eqref{eq:oracle_bias_rate} imply
\begin{equation*}
\sup_{0\leq a\leq a_{R,n}}|\widetilde u_n(a)|=O_{\as}(1).
\end{equation*}
Since $u$ is bounded on $[0,a_*]$, \eqref{eq:normalizer_rate} gives
\begin{align*}
\sup_{0\leq a\leq a_{R,n}}|\widehat u_n(a)-u(a)|
&\leq
\left|\frac{\lambda^2}{\widehat\lambda_{2,n}}\right|
\sup_{0\leq a\leq a_{R,n}}|\widetilde u_n(a)-u(a)|\\
&\quad+
\left|\frac{\lambda^2}{\widehat\lambda_{2,n}}-1\right|
\sup_{0\leq a\leq a_{R,n}}|u(a)|\\
&=O_{\as}(s_n+h_n^2+q_n).
\end{align*}
This proves \eqref{eq:actual_total_rate} and completes the proof.
\end{proof}
%

\section{Proof of Proposition~\ref{prop:strong_consistency_origin}}
\label{Appendix:proof_of_consistency_origin}

\begin{proof}
At the fitting points $a_{m,n}=\pi r_{m,n}^2$, Proposition~\ref{prop:uniform_area_rates} gives
\begin{align*}
    \widehat u_n(a_{m,n})
    =
    u(a_{m,n})+\varepsilon_{m,n},
    \qquad
    \max_{1\leq m\leq M}|\varepsilon_{m,n}|
    =
    o_{\mathrm{a.s.}}(a_{R,n}).
\end{align*}
Since $u$ is twice continuously differentiable at zero,
\begin{align*}
    u(a)
    =
    u(0)+u^\prime(0)a+\frac{1}{2}u^{\prime\prime}(0)a^2+o(a^2),
    \qquad a\downarrow0.
\end{align*}
Uniformly for $0\leq a\leq a_{R,n}$, this gives
\begin{align*}
    u(a)
    =
    u(0)+u^\prime(0)a+O(a_{R,n}^2).
\end{align*}
Therefore,
\begin{align*}
    \widehat u_n(a_{m,n})
    =
    u(0)+u^\prime(0)a_{m,n}+\eta_{m,n},
\end{align*}
where
\begin{align*}
    \max_{1\leq m\leq M}|\eta_{m,n}|
    =
    O(a_{R,n}^2)+o_{\mathrm{a.s.}}(a_{R,n}).
\end{align*}
Let $X_n$ be the $M\times2$ design matrix with rows $(1,a_{m,n})$, and let
$\mathcal W=\mathrm{diag}(w_1,\ldots,w_M)$.
Let $Z_n$ have rows $(1,a_{m,n}/a_{R,n})$ and put
$D_n=\operatorname{diag}(1,a_{R,n})$. Then $X_n=Z_nD_n$ and
\[
 (X_n^\top \mathcal W X_n)^{-1}X_n^\top \mathcal W
 =D_n^{-1}(Z_n^\top \mathcal W Z_n)^{-1}Z_n^\top \mathcal W.
\]
The entries of $Z_n$ are bounded, and its weighted Gram matrix has smallest eigenvalue bounded away from zero. The factor after $D_n^{-1}$ is therefore uniformly bounded. The local-linear estimator can be written as
\begin{align*}
    \binom{\widehat u(0)}{\widehat u^\prime(0)}
    =
    (X_n^\top \mathcal W X_n)^{-1}X_n^\top \mathcal W\widehat{\mathbf u}_n ,
\end{align*}
where $\widehat{\mathbf u}_n=(\widehat u_n(a_{1,n}),\ldots,\widehat u_n(a_{M,n}))^\top$. As a result
\begin{align*}
    \binom{\widehat u(0)-u(0)}
       {\widehat u^\prime(0)-u^\prime(0)}
    =
    (X_n^\top \mathcal W X_n)^{-1}X_n^\top \mathcal W\boldsymbol{\eta}_n ,
\end{align*}
where $\boldsymbol{\eta}_n=(\eta_{1,n},\ldots,\eta_{M,n})^\top$.

The intercept is a bounded linear combination of the errors $\eta_{m,n}$, while the slope is a
linear combination with coefficients of order $a_{R,n}^{-1}$. Hence,
\begin{align*}
    \widehat u(0)-u(0)
    =
    O(a_{R,n}^2)+o_{\mathrm{a.s.}}(a_{R,n}),
\end{align*}
and
\begin{align*}
    \widehat u^\prime(0)-u^\prime(0)
    =
    O(a_{R,n})
    +
    o_{\mathrm{a.s.}}(1).
\end{align*}
Since $a_{R,n}\to0$, it follows that
\begin{align*}
    \widehat u(0)\xrightarrow{\mathrm{a.s.}}u(0),
    \qquad
    \widehat u^\prime(0)\xrightarrow{\mathrm{a.s.}}u^\prime(0).
\end{align*}
Finally, by the definition of $u$,
\begin{align*}
    u(0)=g(0),
    \qquad
    u^\prime(0)=\frac{g^{\prime\prime}(0)}{2\pi}.
\end{align*}
Using \eqref{eq:ghat0_ghatpp0},
\begin{align*}
    \widehat g(0)=\widehat u(0),
    \qquad
    \widehat g^{\prime\prime}(0)=2\pi\widehat u^\prime(0),
\end{align*}
and therefore
\begin{align*}
    \widehat g(0)\xrightarrow{\mathrm{a.s.}}g(0),
    \qquad
    \widehat g^{\prime\prime}(0)\xrightarrow{\mathrm{a.s.}}g^{\prime\prime}(0).
\end{align*}

\end{proof}
%

\section{Proof of Corollary~\ref{cor:thomas_rates}}

\subsection*{Bandwidth and blocking sequences for Thomas processes}

\begin{example}[Finite superposition of Thomas processes]
\label{example:thomas_rates}
We return to the superposition of Thomas processes
(Example~\ref{example:thomas_superposition_mixing_bound_rate}). Recall
\begin{equation*}
\beta_X(t)=O\{\exp(-c_Tt^2)\}
\end{equation*}
for $0<c_T<1/(32\sigma_{\max}^2)$. Choose
\begin{equation*}
t_n
=
2R_0+
\left(\frac{4\log L_n}{c_T}\right)^{1/2}.
\end{equation*}
Then $t_n\asymp(\log L_n)^{1/2}$ and
\begin{equation*}
\left(\frac{L_n}{t_n}\right)^2
\beta_X(t_n-2R_0)
=
O\left(\frac{1}{L_n^2\log L_n}\right),
\end{equation*}
which is summable because $L_n\asymp n$.

Since moments of all orders exist, take $\gamma=6$, $\eta=1/6$, and
$\zeta=1/5$. The leading stochastic term in
\eqref{eq:sn_definition} is
\begin{equation*}
L_n^{-1}h_n^{-1/2}(\log L_n)^{1/2},
\end{equation*}
whereas the kernel bias is of order $h_n^2$. Balancing these terms gives
\begin{equation*}
h_n
=
L_n^{-2/5}(\log L_n)^{1/5}.
\end{equation*}
Substitution into \eqref{eq:sn_definition} and
\eqref{eq:qn_definition} gives
\begin{align*}
s_n
&=
L_n^{-4/5}(\log L_n)^{2/5}
+
O\left\{
L_n^{-31/35}(\log L_n)^{143/210}
\right\}
\\
&=
O\left\{
L_n^{-4/5}(\log L_n)^{2/5}
\right\},
\\
q_n
&=
L_n^{-1}(\log L_n)^{1/2}
+
O\left\{
L_n^{-3/2}(\log L_n)^{31/30}
\right\}
\\
&=
O\left\{
L_n^{-1}(\log L_n)^{1/2}
\right\}.
\end{align*}
Finally, let
\begin{equation*}
a_{R,n}
=
c_R h_n
=
c_RL_n^{-2/5}(\log L_n)^{1/5},
\qquad
0<c_R\leq\rho,
\end{equation*}
so that
\begin{equation*}
R_n
=
\left(\frac{c_R}{\pi}\right)^{1/2}
L_n^{-1/5}(\log L_n)^{1/10}.
\end{equation*}
Then $a_{R,n}\leq\rho h_n$ and
\begin{equation*}
\frac{s_n+h_n^2+q_n}{a_{R,n}}
=
O\left\{
L_n^{-2/5}(\log L_n)^{1/5}
\right\}
\longrightarrow0.
\end{equation*}
Thus, all the smoothing, blocking, and fitting-scale conditions are
satisfied.
\end{example}
\begin{proof}

The sequence choices in Example~\ref{example:thomas_rates} give
\begin{equation}\label{eq:s7_rates}
s_n+h_n^2+q_n
=
O\left\{
L_n^{-4/5}(\log L_n)^{2/5}
\right\},
\qquad
a_{R,n}=c_RL_n^{-2/5} (\log L_n) ^ {1/5}.
\end{equation}
By Proposition~\ref{prop:uniform_area_rates} and the local-linear representation used in the proof of Proposition~\ref{prop:strong_consistency_origin},
\begin{align*}
\widehat u(0)-u(0)
&=
O(a_{R,n}^2)+O_{\mathrm{a.s.}}(s_n+h_n^2+q_n),
\\
\widehat u^{\prime}(0)-u^{\prime}(0)
&=
O(a_{R,n})
+
O_{\mathrm{a.s.}}\left(\frac{s_n+h_n^2+q_n}{a_{R,n}}\right).
\end{align*}
Using \eqref{eq:s7_rates} gives
\begin{align*}
\widehat u(0)-u(0)
&=
O_{\mathrm{a.s.}}\left\{
L_n^{-4/5}(\log L_n)^{2/5}
\right\},
\\
\widehat u^{\prime}(0)-u^{\prime}(0)
&=
O_{\mathrm{a.s.}}\left\{
L_n^{-2/5}(\log L_n)^{1/5}
\right\}.
\end{align*}
Equations~\eqref{eq:thomas_rate_g0}--\eqref{eq:thomas_rate_gpp0} follow from
\begin{equation*}
g(0)=u(0),
\qquad
g^{\prime\prime}(0)=2\pi u^{\prime}(0).
\end{equation*}
Finally, since $g(0)>1$, the mapping
\begin{equation*}
(x,y)\longmapsto
\frac{y}{(x-1)^2}
\end{equation*}
is continuously differentiable in a neighbourhood of
$\{g(0),g^{\prime\prime}(0)\}$. Equation~\eqref{eq:thomas_rate_kappatot} therefore follows from the preceding rates and the mean-value theorem.
\end{proof}
\section{Derivation of the AMSE criterion}
\label{Appendix:amse_derivation}

This section distinguishes polynomial approximation of the true area curve from approximation of its boundary-smoothed mean. The practical score retains the latter as a numerical fitting criterion. Its residual covariance is a working regression quantity, whereas the point-process covariance for the normal limit is derived in Section~\ref{Appendix:origin_clt}.

This section gives the algebra underlying the AMSE-inspired fitting-radius criterion in Section~\ref{sec:amse_area_direct}. Recall
\begin{equation*}
D=2\pi\frac{C_0^2}{C_2},
\qquad
\tau(x_0,x_1)=D\frac{x_1}{(x_0-1)^2}.
\end{equation*}
Let
\begin{equation*}
B(a_R)
=
\begin{pmatrix}
B_0(a_R)\\
B_1(a_R)
\end{pmatrix},
\qquad
\Sigma(a_R)
=
\begin{pmatrix}
\sigma_{00}(a_R) & \sigma_{01}(a_R)\\
\sigma_{01}(a_R) & \sigma_{11}(a_R)
\end{pmatrix}.
\end{equation*}

The gradient of the target map is
\begin{equation*}
\nabla\tau(x_0,x_1)
=
D
\begin{pmatrix}
-\dfrac{2x_1}{(x_0-1)^3}\\[2mm]
\dfrac{1}{(x_0-1)^2}
\end{pmatrix}.
\end{equation*}
Applying the multivariate delta method to \eqref{eq:kappatot_aR_def} gives
\begin{align*}
\operatorname{AMSE}_{\kappatot}(a_R)
\approx{}&
D^2
\left\{
-\frac{2u^\prime(0)}{(u(0)-1)^3}B_0(a_R)
+
\frac{1}{(u(0)-1)^2}B_1(a_R)
\right\}^2\\
&+
D^2
\left\{
\frac{4u^\prime(0)^2}{(u(0)-1)^6}\sigma_{00}(a_R)
-
\frac{4u^\prime(0)}{(u(0)-1)^5}\sigma_{01}(a_R)
+
\frac{1}{(u(0)-1)^4}\sigma_{11}(a_R)
\right\}.
\end{align*}

We next derive the leading bias of the local-linear approximation. On the simulation grid $0=a_1<\cdots<a_M=a_R$, let $X(a_R)$ be the design matrix with rows $(1,a_m)$, and let $\mathcal W(a_R)$ be the diagonal matrix of fitting weights. Define
\begin{equation*}
A(a_R)
=
X(a_R)^\top \mathcal W(a_R)X(a_R),
\end{equation*}
and
\begin{equation*}
v^{(2)}(a_R)
=
\begin{pmatrix}
a_1^2\\
\vdots\\
a_M^2
\end{pmatrix}.
\end{equation*}
Let
\begin{equation*}
\boldsymbol\theta
=
\begin{pmatrix}
c_0\\
c_1
\end{pmatrix}
=
\begin{pmatrix}
u(0)\\
u'(0)
\end{pmatrix},
\end{equation*}
and define the population local-linear coefficients over the fitting range
$[0,a_R]$ by
\begin{equation*}
\boldsymbol\theta_R
=
A(a_R)^{-1}
X(a_R)^\top
\mathcal W(a_R)
u_R,
\qquad
u_R
=
\begin{pmatrix}
u(a_1)\\
\vdots\\
u(a_M)
\end{pmatrix}.
\end{equation*}
Under the local expansion of $u$ described in Section~\ref{sec:amse_area_direct},
\begin{equation*}
u_R
=
X(a_R)\boldsymbol\theta
+
c_2 v^{(2)}(a_R)
+
o(a_R^2).
\end{equation*}
Hence,
\begin{align*}
\boldsymbol\theta_R
&=
A(a_R)^{-1}
X(a_R)^\top
\mathcal W(a_R)
\left\{
X(a_R)\boldsymbol\theta
+
c_2 v^{(2)}(a_R)
+
o(a_R^2)
\right\} \\
&=
\boldsymbol\theta
+
c_2
A(a_R)^{-1}
X(a_R)^\top
\mathcal W(a_R)
v^{(2)}(a_R)
+
A(a_R)^{-1}
X(a_R)^\top
\mathcal W(a_R)o(a_R^2).
\end{align*}
Thus, the leading discrepancy between the population local-linear
coefficients and the target $\boldsymbol\theta$ is
\begin{equation*}
\boldsymbol\theta_R-\boldsymbol\theta
\approx
c_2\Delta(a_R),
\qquad
\Delta(a_R)
=
A(a_R)^{-1}
X(a_R)^\top
\mathcal W(a_R)
v^{(2)}(a_R).
\end{equation*}
Writing
\begin{equation*}
\Delta(a_R)
=
\begin{pmatrix}
\Delta_0(a_R)\\
\Delta_1(a_R)
\end{pmatrix},
\end{equation*}
we use $c_2\Delta(a_R)$ as a proxy for $B(a_R)$ in the delta-method expression, which gives
\begin{align*}
\operatorname{AMSE}_{\kappatot}(a_R)
\approx{}&
D^2c_2^2
\left\{
-\frac{2u^\prime(0)}{(u(0)-1)^3}\Delta_0(a_R)
+
\frac{1}{(u(0)-1)^2}\Delta_1(a_R)
\right\}^2
\\
&+
D^2
\left\{
\frac{4u^\prime(0)^2}{(u(0)-1)^6}\sigma_{00}(a_R)
-
\frac{4u^\prime(0)}{(u(0)-1)^5}\sigma_{01}(a_R)
+
\frac{1}{(u(0)-1)^4}\sigma_{11}(a_R)
\right\}.
\end{align*}

The practical score uses the fitted coefficients, the auxiliary estimate $\widehat c_2$, and the working covariance $\widehat\Sigma_{\mathrm{WLS}}(a_R)$.
\begin{equation*}
\widehat{\operatorname{AMSE}}_{\kappatot}(a_R)
=
\left[
\nabla\tau\{\widehat{\boldsymbol\theta}(a_R)\}^{\top}
\widehat c_2\Delta(a_R)
\right]^2
+
\nabla\tau\{\widehat{\boldsymbol\theta}(a_R)\}^{\top}
\widehat\Sigma_{\mathrm{WLS}}(a_R)
\nabla\tau\{\widehat{\boldsymbol\theta}(a_R)\}.
\end{equation*}
Here, $\widehat\Sigma_{\mathrm{WLS}}(a_R)$ is the usual covariance estimate from the weighted local fit. It is a working covariance approximation and does not fully account for dependence among the estimated PCF values. Accordingly, the criterion is used as an AMSE-inspired heuristic, not as a consistent estimate of the true MSE or as an asymptotically optimal selector.

To quantify the separate smoothing contribution, suppose
$u(a)=u_0+u_1a+u_2a^2/2+o(a^2)$, where $u_j=u^{(j)}(0)$ for
$j=0,1,2$. For the rectangular linear boundary kernel used here,
direct integration gives
\[
 \int_0^\infty K_h^+(a\mid t)u(t)\,dt
 =u_0-\frac{h^2u_2}{12}
  +\left(u_1+\frac{hu_2}{3}\right)a
  +\frac{5u_2}{12}a^2+o(h^2),\qquad 0\leq a\leq h.
\]
The remainder is uniform because the kernel support is contained in
$[0,2h]$ and its absolute mass is bounded uniformly in $a/h$.
A quadratic fit to this mean curve has slope
$u_1+hu_2/3+o(h)$. Thus raising the polynomial degree alone does not
remove the boundary-smoothing bias. The omitted-term approximation
above and its higher-degree extension below describe polynomial
truncation; they do not include this additional shift. The practical
score is retained as the numerical ranking rule used in the reported
experiments. The truth-centred limit in Theorem~\ref{thm:origin_clt}
instead makes the full smoothing and fitting bias negligible through
its     bandwidth condition.

\subsection{Higher-degree local polynomials}

More generally, suppose the fitted local polynomial in the area variable has degree $p\geq2$ and that $u$ is $(p+1)$ times continuously differentiable near zero. Write
\begin{equation*}
u(a)
=
c_0+c_1a+\cdots+c_pa^p+c_{p+1}a^{p+1}
+o(a^{p+1}).
\end{equation*}
The leading approximation bias is then obtained by treating
$c_{p+1}a^{p+1}$ as the first omitted term. If $X_p(a_R)$ denotes the corresponding degree-$p$ design matrix and
\begin{equation*}
v^{(p+1)}(a_R)
=
\begin{pmatrix}
a_1^{p+1}\\
\vdots\\
a_M^{p+1}
\end{pmatrix},
\end{equation*}
the projection coefficients of the monomial $a^{p+1}$ are
\begin{equation*}
\Delta^{(p+1)}(a_R)
=
\{X_p(a_R)^\top \mathcal W(a_R)X_p(a_R)\}^{-1}
X_p(a_R)^\top \mathcal W(a_R)v^{(p+1)}(a_R).
\end{equation*}
Only the first two components of $c_{p+1}\Delta^{(p+1)}(a_R)$, corresponding to the fitted intercept and slope, enter the AMSE criterion for $\kappatothat$. Thus, the same delta-method construction applies after replacing the local-linear bias vector by the corresponding higher-order one. This is the extension used for the higher-degree fits examined in the simulation study.

\section{Consistency for higher-degree local polynomial fits}
\label{sec:higher_degree_consistency}

The argument used for Proposition~\ref{prop:strong_consistency_origin} extends to any fixed local
polynomial degree on the area scale.

\begin{proposition}[Higher-degree local polynomial consistency]
\label{prop:higher_degree_consistency}

Suppose that Assumption~\ref{ass:kernel_moments} of the main paper and the conditions of Supplementary Section~\ref{sm:rate_assumptions} hold. Let the local polynomial fit on
the area scale have fixed degree $p\geq1$, and suppose that $u$ is
$(p+1)$ times continuously differentiable in a neighbourhood of zero.

Assume that the fitting grid satisfies
\begin{equation*}
a_{m,n}=z_m a_{R,n},
\qquad
0\leq z_1<\cdots<z_M\leq1,
\end{equation*}
with fixed nonnegative weights $w_1,\ldots,w_M$, and that the
standardized degree-$p$ weighted design is non-degenerate. In
particular, at least $p+1$ distinct grid points have positive weight.

The estimated intercept and slope satisfy
\begin{align*}
\widehat u(0)-u(0)
&=
O(a_{R,n}^{p+1})
+
O_{\mathrm{a.s.}}(s_n+h_n^2+q_n),
\\
\widehat u^\prime(0)-u^\prime(0)
&=
O(a_{R,n}^{p})
+
O_{\mathrm{a.s.}}
\left(
\frac{s_n+h_n^2+q_n}{a_{R,n}}
\right).
\end{align*}
Consequently,
\begin{equation*}
\widehat g(0)
\xrightarrow{\mathrm{a.s.}}
g(0),
\qquad
\widehat g^{\prime\prime}(0)
\xrightarrow{\mathrm{a.s.}}
g^{\prime\prime}(0).
\end{equation*}
\end{proposition}
\begin{proof}

Let $X_{p,n}$ be the $M\times(p+1)$ design matrix with rows
\begin{equation*}
(1,a_{m,n},\ldots,a_{m,n}^{p}),
\end{equation*}
and define the standardized design matrix $Z_p$ to have rows
\begin{equation*}
(1,z_m,\ldots,z_m^p).
\end{equation*}
Let $\mathcal W=\operatorname{diag}(w_1,\ldots,w_M)$. Writing
\begin{equation*}
D_{p,n}
=
\operatorname{diag}
(1,a_{R,n},\ldots,a_{R,n}^p),
\end{equation*}
we have
\begin{equation*}
X_{p,n}=Z_pD_{p,n}.
\end{equation*}
Hence
\begin{equation*}
(X_{p,n}^{\top}\mathcal W X_{p,n})^{-1}X_{p,n}^{\top}\mathcal W
=
D_{p,n}^{-1}
(Z_p^{\top}\mathcal W Z_p)^{-1}Z_p^{\top}\mathcal W.
\end{equation*}
By the assumed non-degeneracy, $Z_p^{\top}\mathcal W Z_p$ is fixed and
nonsingular. Therefore, the coefficients defining the fitted
intercept are uniformly bounded, whereas those defining the fitted
slope are of order $a_{R,n}^{-1}$.

Let
\begin{equation*}
\boldsymbol\theta_p
=
\left(
u(0),
u^\prime(0),
\ldots,
\frac{u^{(p)}(0)}{p!}
\right)^\top.
\end{equation*}
Since $u$ is $(p+1)$ times continuously differentiable near zero,
Taylor's theorem gives, uniformly over the fitting grid,
\begin{equation*}
u(a_{m,n})
=
\sum_{j=0}^{p}
\frac{u^{(j)}(0)}{j!}a_{m,n}^j
+
O(a_{R,n}^{p+1}).
\end{equation*}
By Proposition~\ref{prop:uniform_area_rates},
\begin{equation*}
\max_{1\leq m\leq M}
\left|
\widehat u_n(a_{m,n})-u(a_{m,n})
\right|
=
O_{\mathrm{a.s.}}(s_n+h_n^2+q_n).
\end{equation*}
Thus, if
\begin{equation*}
\eta_{m,n}
=
\widehat u_n(a_{m,n})-(X_{p,n}\boldsymbol\theta_p)_m,
\end{equation*}
then
\begin{equation*}
\max_{1\leq m\leq M}|\eta_{m,n}|
=
O(a_{R,n}^{p+1})
+
O_{\mathrm{a.s.}}(s_n+h_n^2+q_n).
\end{equation*}
The preceding representation of the weighted least-squares matrix
therefore gives
\begin{align*}
\widehat u(0)-u(0)
&=
O(a_{R,n}^{p+1})
+
O_{\mathrm{a.s.}}(s_n+h_n^2+q_n),
\\
\widehat u^\prime(0)-u^\prime(0)
&=
O(a_{R,n}^{p})
+
O_{\mathrm{a.s.}}
\left(
\frac{s_n+h_n^2+q_n}{a_{R,n}}
\right).
\end{align*}
By Assumption~\ref{ass:scale_compatibility},
\begin{equation*}
a_{R,n}\to0,
\qquad
\frac{s_n+h_n^2+q_n}{a_{R,n}}\to0,
\end{equation*}
so both errors converge almost surely to zero. Since
\begin{equation*}
u(0)=g(0),
\qquad
u^\prime(0)=\frac{g^{\prime\prime}(0)}{2\pi},
\end{equation*}
the result follows from the definition of
$\widehat g(0)$ and $\widehat g^{\prime\prime}(0)$.
\end{proof}
\section{Detailed simulation study}\label{supp_sec:simulations}

This section records the complete simulation design and the secondary results omitted from the main paper.
\subsection{Experimental design}

The point-estimation experiments assess data-selected tuning on finite windows. The interval-coverage experiment uses the deterministic tuning described in Section~\ref{supp_sec:clt_coverage}. 

We simulated independent superpositions of $K$ stationary cluster processes on square windows of side $L$. For the regular experiments, component $i$ had parent intensity $\kappa_i$, offspring scale $s_i$, and mean offspring count $\mu_i=c_\mu s_i^2$. We write $\sigma_i=s_i$ in the simulation settings and tables. The target was $\kappatot=\sum_{i=1}^K\kappa_i$. Each design setting contained 500 Monte Carlo replicates. Table~\ref{tab:supp-common-settings} gives the computational choices for the point-estimation experiments, and Table~\ref{tab:supp-experiment-grids} gives the parameter grids. For all point pattern process simulations and PCF estimation procedures, the \texttt{spatstat} package was used \citep{supp-baddeley2015}.

\begin{table}[t]
\centering
\small
\caption{Computational choices for the point-estimation experiments}
\label{tab:supp-common-settings}
\begin{tabular}{p{0.25\textwidth}p{0.67\textwidth}}
\toprule
Item & Choice \\
\midrule
Monte Carlo size
& 500 replicates per design setting. \\

Observation window
& Square $[0,L]^2$. \\

PCF estimation
& Baddeley area-divisor estimator \citep{supp-baddeley2025}, rectangular kernel, translation edge correction, and linear boundary-kernel correction. The maximum PCF radius is $r_{\max}=1$ (distance scale), except for the near-Poisson study, where $r_{\max}=0.8$. \\

Bandwidth selection
& 256 numerical-integration subintervals (257 lag values including the endpoints). The practical bandwidth is estimated using Guan's least-squares cross-validation criterion \citep{supp-guan2007}. A simulation-only oracle bandwidth minimizes the PCF error relative to the known true PCF. \\

Local-fit candidates
& Let $h$ denote the rectangular area-kernel support half-width. For $q_R=0.500,0.525,\ldots,1.000$, set $c_R=q_R^2$, $a_R=c_Rh$, and $R=\sqrt{a_R/\pi}$. Thus, the common candidate grid contains 21 values with $0.25\leq c_R\leq1$; the physical fitting radii vary with the
selected bandwidth. \\

Local-fit design
& Uniformly weighted Taylor fit at exactly $M=32$ standardized area locations:
$z_m=(m-1)/(M-1)$, $a_m=z_m a_R$, and $r_m=R\sqrt{z_m}$,
$m=1,\ldots,M$. \\

Polynomial degree
& The baseline is degree one in $a=\pi r^2$, equivalently degree two in distance. The higher-degree nested comparison is degree two in area, equivalently degree four in distance. \\

Selector combinations
& Estimated or oracle bandwidth crossed with the replicate-specific AMSE selector or the empirical-MSE oracle for $c_R=a_R/h$. \\

Oracle eligibility
& A candidate $c_R$ is eligible for the primary empirical-MSE oracle when it produces a computable estimate in at least $50\%$ of the 500 replicates. Sensitivity calculations also use thresholds $0.25$, $0.50$, $0.75$, and $0.90$. \\

Software
& R 4.6.1; \texttt{spatstat.explore} 3.8-1;
\texttt{spatstat.geom} 3.8-2;
\texttt{spatstat.random} 3.5-0;
\texttt{spatstat.model} 3.7-1;
\texttt{SumParInt} 0.1.0. \\
\bottomrule
\end{tabular}
\end{table}
\begin{table}[!ht]
\centering
\small
\caption{Experiment-specific parameter grids. Unless stated otherwise, the
offspring means satisfy $\mu_i=c_\mu\sigma_i^2$}
\label{tab:supp-experiment-grids}
\begin{tabular}{p{0.19\textwidth}p{0.73\textwidth}}
\toprule
Experiment & Design \\
\midrule
Stable window (Section~\ref{supp_sec:stable_window_experiment})
& Gaussian offspring and $L=30$. The base component profiles are:
$K=1$, $\boldsymbol{\kappa}=(0.20)$,
$\boldsymbol{\sigma}=(0.20)$;
$K=2$, $\boldsymbol{\kappa}=(0.08,0.03)$,
$\boldsymbol{\sigma}=(0.15,0.35)$; and
$K=4$, $\boldsymbol{\kappa}=(0.04,0.03,0.02,0.01)$,
$\boldsymbol{\sigma}=(0.10,0.18,0.28,0.40)$.
The parent intensities are
$m_\kappa\boldsymbol{\kappa}$ with
$m_\kappa\in\{0.5,1,2\}$, and $c_\mu\in\{300,900\}$. \\

Fixed total parent intensity (Section~\ref{supp_sec:fixed_kappatot_experiment})
& Gaussian offspring, $L=30$, and $c_\mu\in\{300,900\}$.
The configurations, all satisfying $\kappatot=0.20$, are:
$K=1$, $\boldsymbol{\kappa}=(0.20)$,
$\boldsymbol{\sigma}=(0.20)$;
$K=2$, $\boldsymbol{\kappa}=(0.15,0.05)$,
$\boldsymbol{\sigma}=(0.15,0.35)$; and
$K=4$, $\boldsymbol{\kappa}=(0.08,0.06,0.04,0.02)$,
$\boldsymbol{\sigma}=(0.10,0.18,0.28,0.40)$. \\

Nested windows (Section~\ref{supp_sec:nested_windows})
& Gaussian offspring, $c_\mu=400$, and
$L\in\{10,15,20,25,30,35,40\}$.
Each trajectory consists of centred restrictions of one pattern generated at
$L=40$. The $K=1$ and $K=3$ profiles are those in the increasing-window
study, the $K=2$ profile is
$\boldsymbol{\kappa}=(0.08,0.03)$,
$\boldsymbol{\sigma}=(0.15,0.35)$, and the $K=5$ profile is
$\boldsymbol{\kappa}=(0.04,0.03,0.02,0.01,0.005)$,
$\boldsymbol{\sigma}=(0.10,0.18,0.28,0.40,0.55)$. \\

Nested degree comparison (Section~\ref{supp_sec:nested_windows})
& The same nested-window scenarios and replicate seeds are used for degrees
two and four in distance, equivalently degrees one and two in area. This
permits paired trajectory-level comparisons without repeating the baseline
simulations. \\

Assumption violations (Section~\ref{supp_sec:assumption_violations})
& $K=2$, $\boldsymbol{\kappa}=(0.08,0.03)$,
$\boldsymbol{\sigma}=(0.15,0.35)$, $L=30$, and $c_\mu=400$.
Gaussian and bivariate isotropic Laplace offspring are considered. The offspring means are $\mu_i=c_\mu\sigma_i^{q_\mu}$ for $q_\mu\in\{1.5,2,2.5\}$ with equal component multipliers, together with an additional $q_\mu=2$ configuration having multipliers $(0.5,1.5)$. \\

Shape calibration (Section~\ref{supp_sec:estimating_shape_constant_experiment})
& Gaussian or bivariate isotropic Laplace offspring,
$L\in\{20,40\}$, and $c_\mu \in \{400, 1200\}$.
For $K=1$, $\boldsymbol{\kappa}=(0.20)$ and
$\boldsymbol{\sigma}=(0.20)$; for $K=2$,
$\boldsymbol{\kappa}=(0.08,0.03)$ and
$\boldsymbol{\sigma}=(0.15,0.35)$. \\

Near Poisson (Section~\ref{supp_sec:near_poisson_experiment})
& Gaussian offspring, $K=1$,
$\kappa\in\{2,10,50,200\}$, $\sigma=0.20$, $c_\mu=2.5$, and $L=10$. The maximum PCF lag is $r_{\max}=0.8$; the common standardized $c=a_R/h$ grid is used rather than a separate fixed-radius grid. \\

Thomas benchmark (Section~\ref{supp_sec:correctly_specified_thomas_experiment})
& Gaussian offspring, $K=1$, $L=20$, $c_\mu=100$, $\kappa\in\{0.1,0.5\}$, and $\sigma\in\{0.15,0.30\}$. The Taylor estimator is compared with the correctly specified $K$-function minimum-contrast Thomas fit, with a maximum contrast distance of $0.8$. \\

CLT coverage (Section~\ref{supp_sec:clt_coverage})
& Two- and three-component Thomas scenarios, $L\in\{20,40,80\}$, $c_\mu=400$,
with $h=0.5L^{-1/2}$ and $a_R=0.5625h$. \\
\bottomrule
\end{tabular}
\end{table}

We compare four tuning combinations obtained by crossing two bandwidth selectors with two fitting-radius selectors (estimated or oracle). For each simulated point pattern, the \emph{data-selected area-scale bandwidth} $\widehat h=\widehat h_{\mathrm{LSCV}}$ is obtained using the least-squares cross-validation method of \citet{supp-guan2007}, as implemented in \texttt{spatstat.explore::bw.pcf} with \texttt{cv.method = "leastSQ"} and \texttt{divisor = "a"}. The method evaluates an edge-corrected, leave-one-pair-out estimate of the integrated squared error of the PCF estimate at the candidate bandwidth and numerically minimizes this criterion over the prescribed search interval. With $n_r=256$ numerical subintervals, the distance-scale
standard-deviation bandwidth is searched over
$[r_{\max}/(10n_r),r_{\max}/4]$. For the rectangular kernel, a returned
distance-scale bandwidth $\sigma_{\mathrm{bw}}$ corresponds to area support half-width
$h=9\sqrt3\pi\sigma_{\mathrm{bw}}^2$. These numerical endpoints are fixed within each
experiment; they are not an increasing-window bandwidth sequence.
The \emph{oracle bandwidth} minimizes the discretized distance-scale
pair-correlation loss on the evaluation grid. It does not minimize error in $\kappatothat$. The \emph{AMSE radius} ($\widehat R^\star$) minimizes the estimated AMSE criterion over the searched grid (Section~\ref{sec:amse_area_direct}). The \emph{oracle radius} ($R^\star$) minimizes the empirical mean squared error of $\kappatothat$ over all saved replicates in the design setting, separately for each bandwidth selector. It therefore uses the target truth; it is not an implementable procedure. Finally, the parametric Thomas comparator is a correctly specified Thomas model, estimated with minimum contrast based on Ripley's $K$-function \citep{supp-ripley1977}.

For visual clarity, extreme values were omitted from the relevant panels using an upper Tukey display fence \citep{supp-tukey1977}.  For positive error values $x_i$, the fence was calculated on the logarithmic scale:
\begin{align*}
    z_i=\log_{10}(x_i), \qquad
    F_z=Q_3(z)+1.5\{Q_3(z)-Q_1(z)\},
\end{align*}
where $Q_1(z)$ and $Q_3(z)$ are the 25th and 75th percentiles of $z$, respectively.
A value was displayed when $z_i\leq F_z$, equivalently when
$x_i\leq 10^{F_z}$.  For bias, the same rule was applied to the absolute values $|x_i|$ on the original scale.  This filtering affected only the graphical display: all estimates remained in the numerical results.
\subsection{Stable window experiment}\label{supp_sec:stable_window_experiment}

Across the 18 settings of the stable-window experiment, $\kappatothat$ was computable in every replication. Nevertheless, it exhibited a consistently negative relative bias, ranging from $-29.9\%$ to $-12.5\%$, while relative RMSE ranged from $14.4\%$ to $38.1\%$. Only $14$ of the $9000$ estimates ($0.16\%$) were nonpositive. All occurred when $c_\mu=300$: eight for $m_\kappa = 0.5$ and six for $m_\kappa = 1$. No nonpositive estimates occurred when $c_\mu=900$ or when $m_\kappa = 2$. Performance deteriorated as the number of components increased: the mean relative biases were $-13.6\%$, $-19.7\%$, and $-26.4\%$ for $K=1,2,4$, respectively, with corresponding mean relative RMSE values of $20.8\%$, $26.6\%$, and $31.8\%$. This comparison also reflects increasing heterogeneity in component composition, since the share of $\kappatot$ carried by the smallest-$\mu$ component decreases from $100\%$ for $K=1$ to $73\%$ for $K=2$ and $40\%$ for $K=4$.

\begin{figure}[t]
\centering
\includegraphics[width=\textwidth]{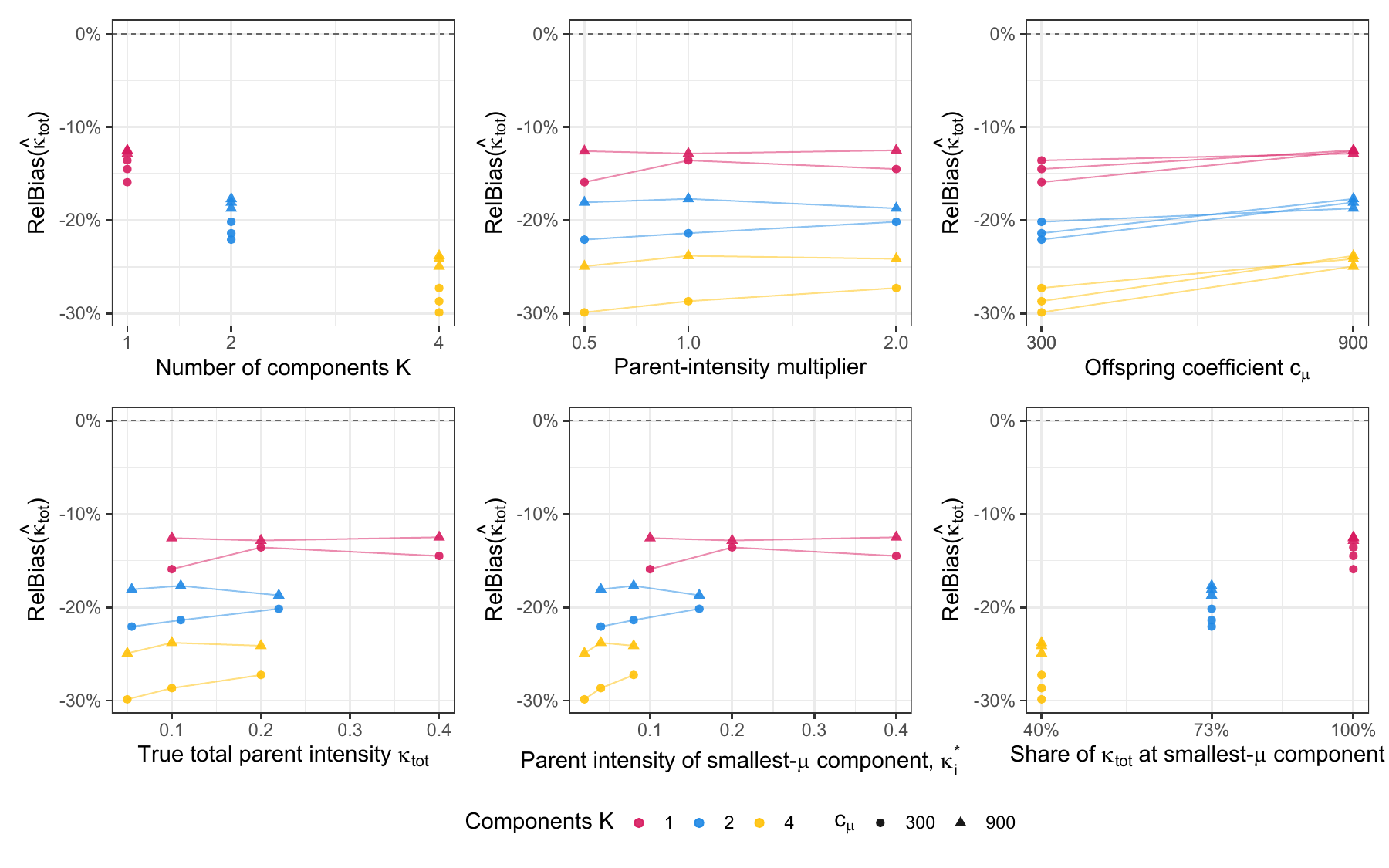}
\caption{Relative bias of the practical estimator in the stable-window experiment, shown against six complementary descriptions of the 18 design settings. Points are Monte Carlo summaries, with $K$ encoded by colour and $c_\mu$ by plotting symbol. Lines connect matched design sequences where applicable, and the horizontal zero line denotes the absence of bias.}
\par\smallskip\noindent\textit{Alt text:} Six panels show negative relative
bias throughout. Bias is most negative in the four-component settings and
moves towards zero as the offspring coefficient increases within each matched
setting.
\label{fig:supp-core-bias}
\end{figure}

\begin{figure}[t]
\centering
\includegraphics[width=\textwidth]{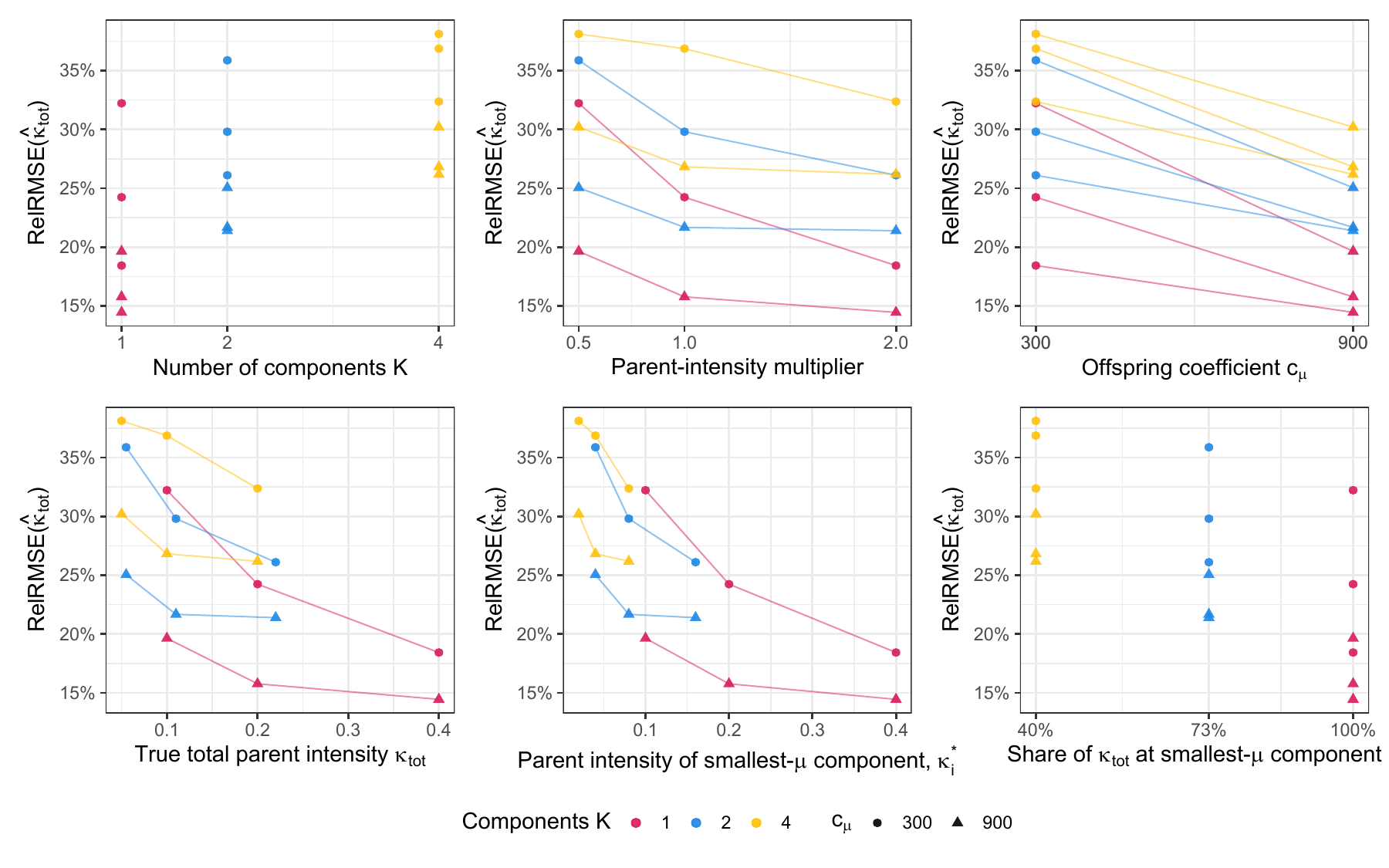}
\caption{Relative root mean squared error of the practical estimator in the stable-window experiment, shown against six complementary descriptions of the 18 design settings. Points are Monte Carlo summaries, with $K$ encoded by colour and $c_\mu$ by plotting symbol. Lines connect matched design sequences where applicable.}
\par\smallskip\noindent\textit{Alt text:} Six panels show that relative RMSE
falls as either the parent-intensity multiplier or the offspring coefficient
increases within matched settings. The four-component settings generally have
the largest errors.
\label{fig:supp-core-rmse}
\end{figure}

Within every matched combination of $K$ and parent-intensity multiplier, increasing $c_\mu$ from $300$ to $900$, and hence tripling all the $\mu_i$, reduced the magnitude of the relative bias by $0.7$--$4.9$ percentage points (Figure~\ref{fig:supp-core-bias}) and the relative RMSE by $4.0$--$12.6$ percentage points (Figure~\ref{fig:supp-core-rmse}). Increasing the parent-intensity multiplier from $0.5$ to $2$ multiplies every component parent intensity, and hence $\kappatot$, by four. This reduced relative RMSE in every $(K,c_\mu)$ series by $3.7$--$13.8$ percentage points. Its effect on relative bias was weaker and not consistently monotone. The most favourable setting, $K=1$, $c_\mu=900$, and parent-intensity multiplier $2$, had relative bias $-12.5\%$ and relative RMSE $14.4\%$. In contrast, the least favourable setting, $K=4$, $c_\mu=300$, and parent-intensity multiplier $0.5$, had relative bias $-29.9\%$ and relative RMSE $38.1\%$. Figures~\ref{fig:supp-core-bias} and~\ref{fig:supp-core-rmse} therefore indicate that greater offspring and parent intensities improve precision and generally reduce the magnitude of the bias, but do not eliminate the systematic downward bias, particularly in the heterogeneous multicomponent designs. The origin of this finite-sample bias is examined in the next section.

%

\subsection{Bias under incomplete component recovery.}
\label{supp_sec:bias_explaination}

The calculations in this section provide a mechanism consistent with the observed negative bias: components contributing strongly to $\kappatot$ can contribute weakly to the observed point intensity and therefore be underrepresented in the local second-order signal.

Let $G_0=g(0)-1=\sum_{i=1}^K G_0^{(i)}$ and $G_2=g''(0)=\sum_{i=1}^K G_2^{(i)}$, so that
\begin{equation*}
\kappatot\propto \frac{G_2}{G_0^2},
\end{equation*}
up to the constant of Theorem~\ref{thm:sumkappa}. Define the component shares $w_0^{(i)}=G_0^{(i)}/G_0$ and
$w_2^{(i)}=G_2^{(i)}/G_2$, which both sum to one. Under
Assumption~\ref{ass:scaling}, $\mu_i=c_\mu s_i^2$, these satisfy $w_0^{(i)}=\lambda_i/\lambda$ and
$w_2^{(i)}=\kappa_i/\kappatot$. Suppose that the local fit recovers fractions $\alpha_i$ and $\beta_i$ of the height and curvature contributions, respectively. Then
\begin{equation*}
\widetilde G_0
=
G_0\sum_{i=1}^K\alpha_iw_0^{(i)},
\qquad
\widetilde G_2
=
G_2\sum_{i=1}^K\beta_iw_2^{(i)}.
\end{equation*}
Here, $\widetilde{\kappa}_{\mathrm{tot}}$ denotes the deterministic value returned by the identifying formula under this incomplete recovery, rather than the random estimator $\kappatothat$. Dividing by the true value gives
\begin{equation*}
\frac{\widetilde{\kappa}_{\mathrm{tot}}}{\kappatot}
=
\frac{\displaystyle\sum_{i=1}^K\beta_iw_2^{(i)}}{\displaystyle\left(
\sum_{i=1}^K\alpha_iw_0^{(i)}
\right)^2}.
\end{equation*}
In particular, if component $j$ is completely omitted ($\alpha_j = \beta_j = 0$) while all other
components are recovered, then
\begin{equation*}
\frac{\widetilde{\kappa}_{\mathrm{tot}}}{\kappatot}
=
\frac{1-w_2^{(j)}}{\left(1-w_0^{(j)}\right)^2}.
\end{equation*}

This relation formalizes a finite-sample detectability issue. Under $\mu_i=c_\mu s_i^2$, a component may have a substantial parent-intensity share, $w_2^{(j)}=\kappa_j/\kappatot$, but a small point-intensity share,
$w_0^{(j)}=\kappa_j\mu_j/\lambda$, when its offspring mean is small relative to those of the other components. If
$w_2^{(j)}>2w_0^{(j)}-\{w_0^{(j)}\}^2$, or equivalently
\begin{equation*}
\mu_j
<
\frac{\lambda}{\kappa_j}
\left\{
1-
\left(
1-\frac{\kappa_j}{\kappatot}
\right)^{1/2}
\right\},
\end{equation*}
then $(1-w_2^{(j)})/(1-w_0^{(j)})^2<1$, so complete omission of the component induces deterministic downward bias. For example, if $\kappa_j=10$ and $\mu_j=0.01$ in the chosen spatial units, the component has point intensity $\kappa_j\mu_j=0.1$ but excess ordered-pair intensity $\kappa_j\mu_j^2=0.001$. Most parents, therefore, generate no offspring, while
nonempty clusters typically contain only one point. Consequently, an observation window may contain points from this component but almost no same-parent pairs through which its short-range second-order contribution can
be identified. Since component labels are unobserved in the superposed point pattern, these isolated points are difficult to distinguish from points generated by the other components.
\subsection{Fixed total parent intensity}
\label{supp_sec:fixed_kappatot_experiment}

The fixed-total-parent-intensity experiment examines how estimation changes as the number and composition of the latent cluster components vary while the target parameter remains fixed. All components have Gaussian offspring, the observation window has side $L=30$, and
\begin{equation*}
  \kappatot=\sum_{i=1}^K\kappa_i=0.2
\end{equation*}
in every design setting. The component configurations are
\begin{equation*}
\begin{array}{c|c|c}
K & \boldsymbol{\kappa} & \boldsymbol{\sigma} \\ \hline
1 & (0.20)                  & (0.20) \\
2 & (0.15,0.05)             & (0.15,0.35) \\
4 & (0.08,0.06,0.04,0.02)   & (0.10,0.18,0.28,0.40).
\end{array}
\end{equation*}
The resulting minimum offspring means are $12$, $6.75$, and $3$ for $c_\mu=300$, and $36$, $20.25$, and $9$ for $c_\mu=900$, for $K=1$, $2$, and $4$, respectively.

Although $\kappatot$ is fixed, the observed point intensity is not: increasing $c_\mu$ triples every offspring mean. The expected point counts for $K=1$, $2$, and $4$ are approximately $2160$, $2565$, and $2452$ when $c_\mu=300$, and $6480$, $7695$, and $7355$ when $c_\mu=900$. Thus, the experiment compares different component compositions
at fixed total parent intensity, together with the additional
information supplied by larger offspring populations.

\begin{figure}[t]
    \centering
    \includegraphics[width=0.94\textwidth]{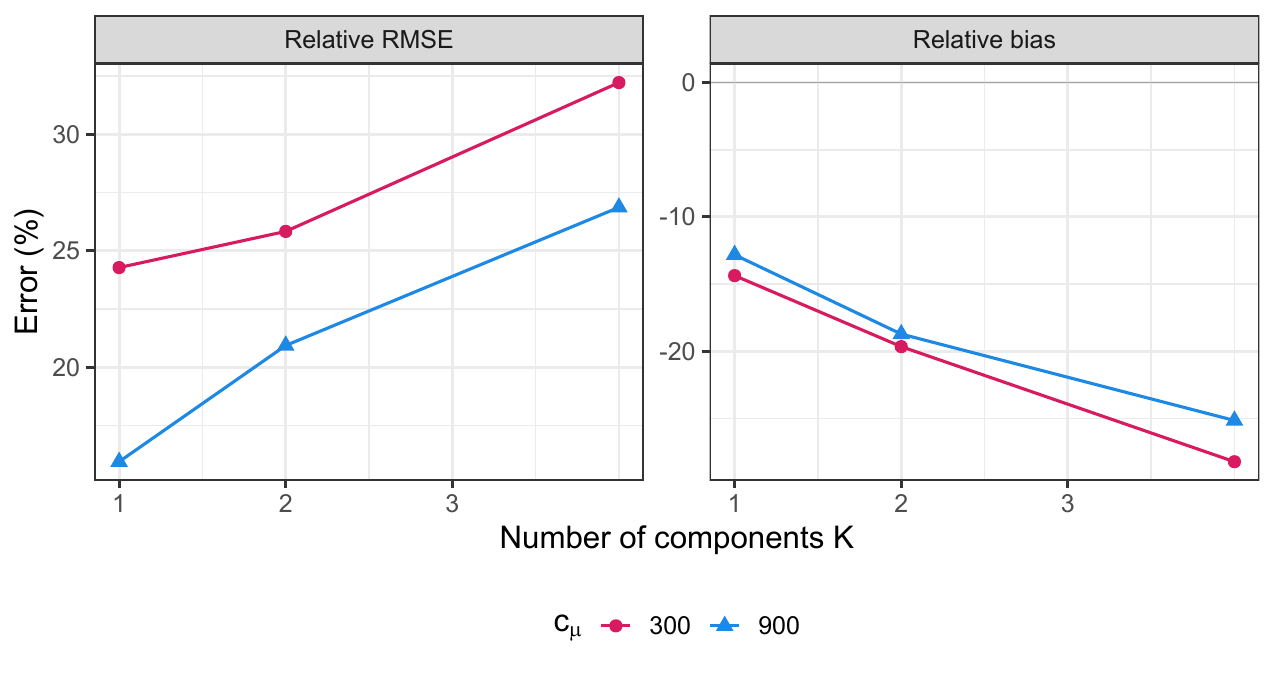}
    \caption{Relative RMSE and relative bias of $\kappatothat$ under the
    fully practical selector in the fixed-total-parent-intensity experiment,
    plotted against the number of components $K$. The total parent intensity
    is $\kappatot=0.2$ in every cell. Colours and symbols distinguish
    $c_\mu=300$ and $c_\mu=900$. Each point is based on $500$ replicates,
    with no estimation failures.}
    \par\smallskip\noindent\textit{Alt text:} Both series show rising relative
    RMSE and increasingly negative bias as the number of components increases.
    At each component count, the larger offspring coefficient gives lower RMSE
    and bias closer to zero.
    \label{fig:supp-fixed-kappa-total-performance}
\end{figure}

Figure~\ref{fig:supp-fixed-kappa-total-performance} reports the results for $\kappatothat$, under the data-selected bandwidth and AMSE $\widehat c_R^\star$. For $c_\mu=300$, the $(\text{relative bias},\text{relative RMSE})$ pairs are $(-14.4\%,24.3\%)$, $(-19.6\%,25.8\%)$, and $(-28.2\%,32.2\%)$ for $K=1$, $2$, and $4$, respectively. For $c_\mu=900$, the corresponding pairs are $(-12.8\%,15.9\%)$, $(-18.7\%,20.9\%)$, and $(-25.1\%,26.9\%)$. All $500$ estimates were computable in every design setting.

At fixed $c_\mu$, the magnitude of the negative bias and the
relative RMSE increase across these component designs, despite the
unchanged value of $\kappatot$. Component scales and parent-intensity
allocations also change, so the comparison does not isolate the effect
of the number of components. Increasing $c_\mu$ from $300$ to $900$ improves both criteria at every $K$: relative RMSE decreases by $8.3$, $4.9$, and $5.4$ percentage points for $K=1$, $2$, and $4$, respectively, while the magnitude of the negative
bias also decreases. Nevertheless, the negative bias persists even at the larger offspring intensity.

The negative-bias pattern is consistent with the incomplete-recovery mechanism described in Section~\ref{supp_sec:bias_explaination}. Under
Assumption~\ref{ass:scaling},
\begin{equation*}
  w_0^{(i)}
  =
  \frac{\kappa_i s_i^2}{\sum_{\ell=1}^K\kappa_\ell s_\ell^2},
  \qquad
  w_2^{(i)}
  =
  \frac{\kappa_i}{\kappatot},
\end{equation*}
so both shares, and hence the deterministic omission bias, are
independent of $c_\mu$. In the $K=2$ configuration, the component with
$(\kappa_i,s_i)=(0.15,0.15)$ contributes $75.0\%$ of
$\kappatot$ but only $35.5\%$ of the observed point intensity. Complete
omission of this component would give
\begin{equation*}
  \frac{\widetilde{\kappa}_{\mathrm{tot}}}{\kappatot}
  =
  \frac{1-0.75}{(1-0.355)^2}
  \approx 0.601,
\end{equation*}
corresponding to a deterministic relative bias of approximately
$-39.9\%$. The observed biases of $-19.6\%$ and $-18.7\%$ are therefore
consistent with partial, rather than complete, under-recovery.

The imbalance is more pronounced for the smallest-offspring component
in the $K=4$ configuration. The component
$(\kappa_i,s_i)=(0.08,0.10)$ has offspring mean $\mu_i=3$ when
$c_\mu=300$ and $\mu_i=9$ when $c_\mu=900$. It contributes $40.0\%$ of
$\kappatot$ but only $8.8\%$ of the point intensity. Its complete
omission would yield
\begin{equation*}
  \frac{\widetilde{\kappa}_{\mathrm{tot}}}{\kappatot}
  =
  \frac{1-0.40}{(1-0.088)^2}
  \approx 0.722,
\end{equation*}
or a relative bias of approximately $-27.8\%$. This is close to the observed biases of $-28.2\%$ and $-25.1\%$, although the numerical agreement should not be interpreted as proof that the component is completely omitted. The calculation illustrates how omitting a component that accounts for few observed points but a large share of the curvature can produce a bias of this magnitude. Increasing $c_\mu$ supplies more observed points and reduces RMSE and bias. The
negative bias for $K=1$, where no separate component can be omitted, also shows that finite-sample smoothing and local-fitting effects contribute to the remaining bias.

\begin{figure}[t]
\centering
    \includegraphics[width=0.94\textwidth]{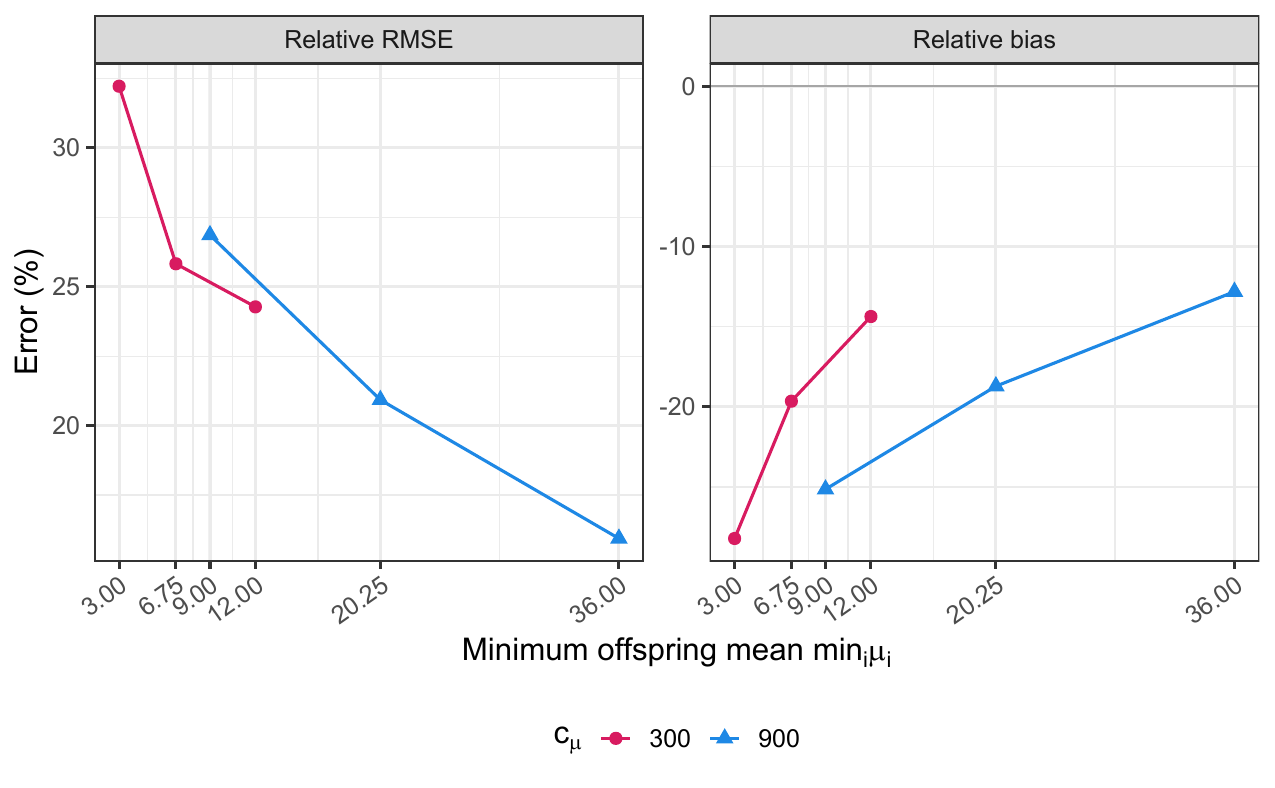}
    \caption{The fixed-total-parent-intensity results plotted against the
    minimum component offspring mean $\min_i\mu_i$. The panels show relative
    RMSE and relative bias under the fully practical selector. Colours and
    symbols distinguish $c_\mu=300$ and $c_\mu=900$. These are the same six
    design settings shown in Fig.~\ref{fig:supp-fixed-kappa-total-performance},
    with the horizontal axis changed to expose the association between
    performance and the weakest component offspring mean.}
    \par\smallskip\noindent\textit{Alt text:} Within each
    offspring-coefficient series, relative RMSE falls and the negative
    relative bias moves towards zero as the smallest component offspring mean
    increases.
    \label{fig:supp-fixed-kappa-total-min-mu}
\end{figure}

Figure~\ref{fig:supp-fixed-kappa-total-min-mu} replots the same six summaries against the minimum component offspring mean $\min_i\mu_i$. Within each value of $c_\mu$, a larger minimum offspring mean is associated with lower relative RMSE and a bias closer to zero. This representation shows that the deterioration with increasing $K$
coincides with the introduction of components having progressively smaller offspring populations. Because $K$ and $\min_i\mu_i$ vary together in this design, however, their effects cannot be separated causally from this experiment alone.

\subsection{Nested windows and polynomial degree}\label{supp_sec:nested_windows}

The degree-two estimator fits a polynomial that is linear in the area-transformed distance $a=\pi r^2$, whereas the degree-four estimator is quadratic in $a$. For the degree-four estimator, the plug-in AMSE approximates the truncation bias by fitting one additional polynomial term: an auxiliary degree-six fit is used solely to estimate the leading omitted coefficient, as described in Remark~\ref{rem:higher_order_polynomial}. Within each scenario, the two estimators are evaluated on the same $500$ nested trajectories and at the same window sides $L\in\{10,15,20,25,30,35,40\}$, allowing paired pathwise comparisons.

For each trajectory $b$ and target $\theta$, the empirical slope
$\widehat\beta_b(\theta)$ is obtained from
\begin{equation*}
  \log\left|\widehat\theta_b(L)-\theta\right|
  =
  \alpha_b(\theta)
  +
  \widehat\beta_b(\theta)\log L
  +
  \varepsilon_{b,L}.
\end{equation*}
The reported slope is the median of $\widehat\beta_b(\theta)$ over the $500$ trajectories; it is not the slope of the median-error curve. For the practical estimator of $\kappatot$, the degree-four median slopes were $-0.599$, $-0.598$, $-0.508$, and $-0.379$ for $K=1,2,3,5$, respectively, compared with $-0.352$, $-0.408$, $-0.341$, and $-0.268$ for degree two. Thus, the degree-four slopes were more negative by $0.112$--$0.247$ in all four scenarios, indicating a faster typical decrease of the pathwise error over the observed window range.

\begin{figure}[p]
\centering
\includegraphics[width=0.70\textwidth]{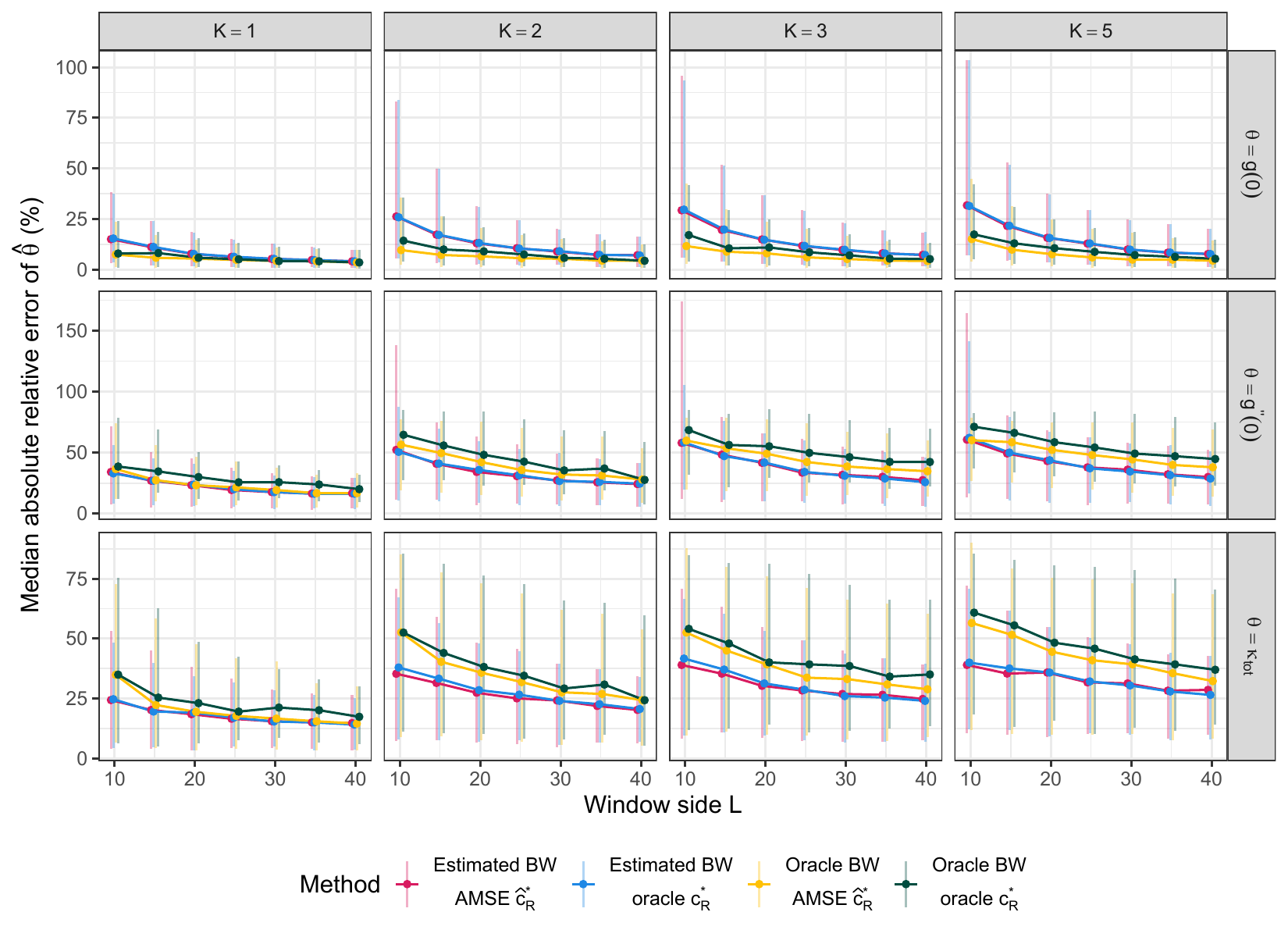}\par\medskip
\includegraphics[width=0.70\textwidth]{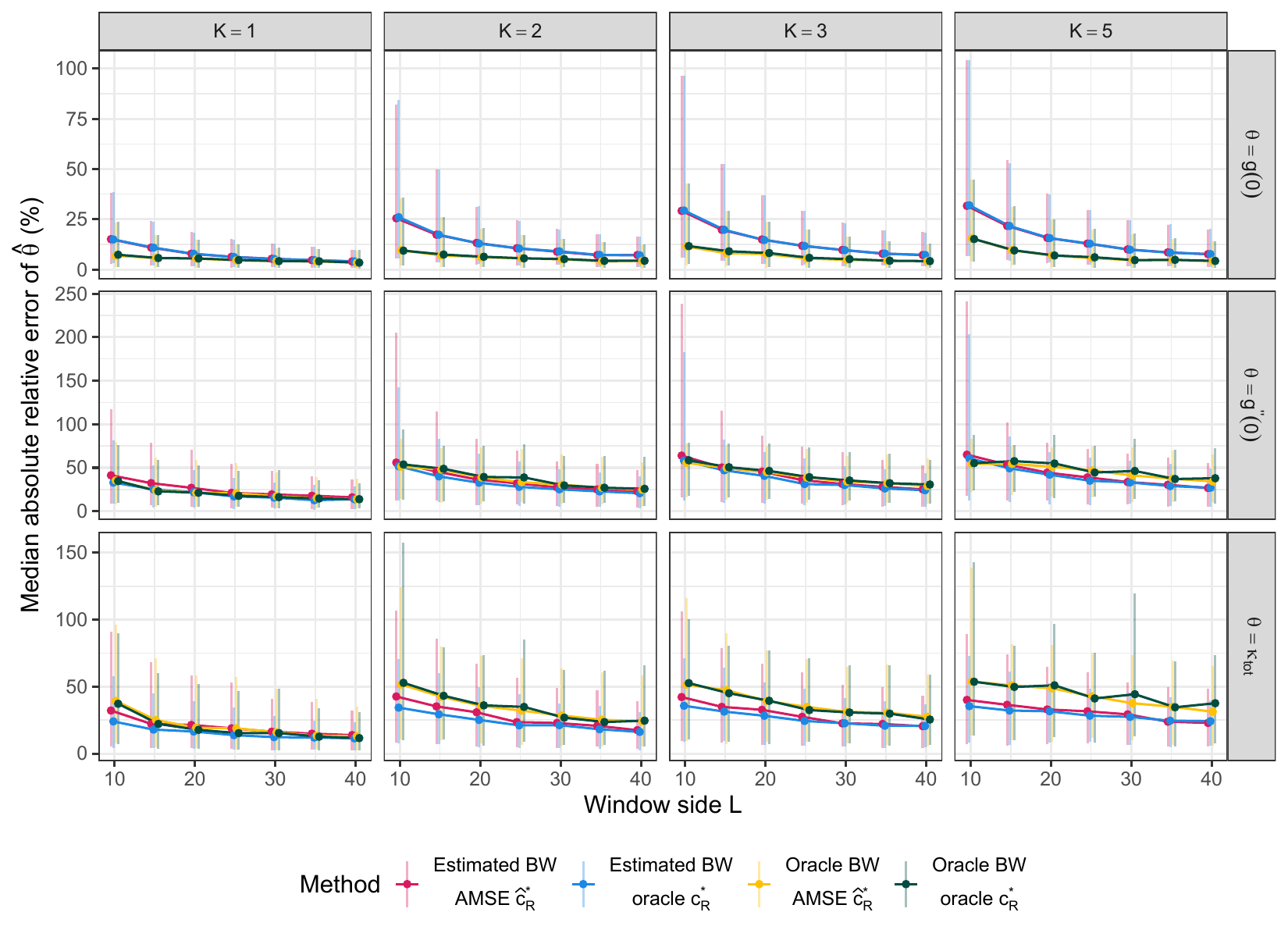}
\caption{Nested-window absolute relative errors for the degree-two (upper) and degree-four (lower) Taylor estimators. Columns correspond to $K=1,2,3,5$ and rows to $g(0)$, $g''(0)$, and $\kappatot$. Points and curves are medians over $500$ nested trajectories, and vertical intervals are empirical pathwise 10th--90th percentiles. Colours indicate combinations of estimated or oracle choices for bandwidth and fitting radius. Each method has a small fixed horizontal offset about the plotted window side to make overlapping intervals visible.}
\par\smallskip\noindent\textit{Alt text:} For both polynomial degrees, median
absolute relative errors generally fall as the window grows. The curves for
$g(0)$ are similar between degrees, while the errors for $g''(0)$ and
$\kappatot$ are more variable.
\label{fig:supp-degree-errors}
\end{figure}

\begin{figure}[p]
\centering
\includegraphics[width=0.70\textwidth]{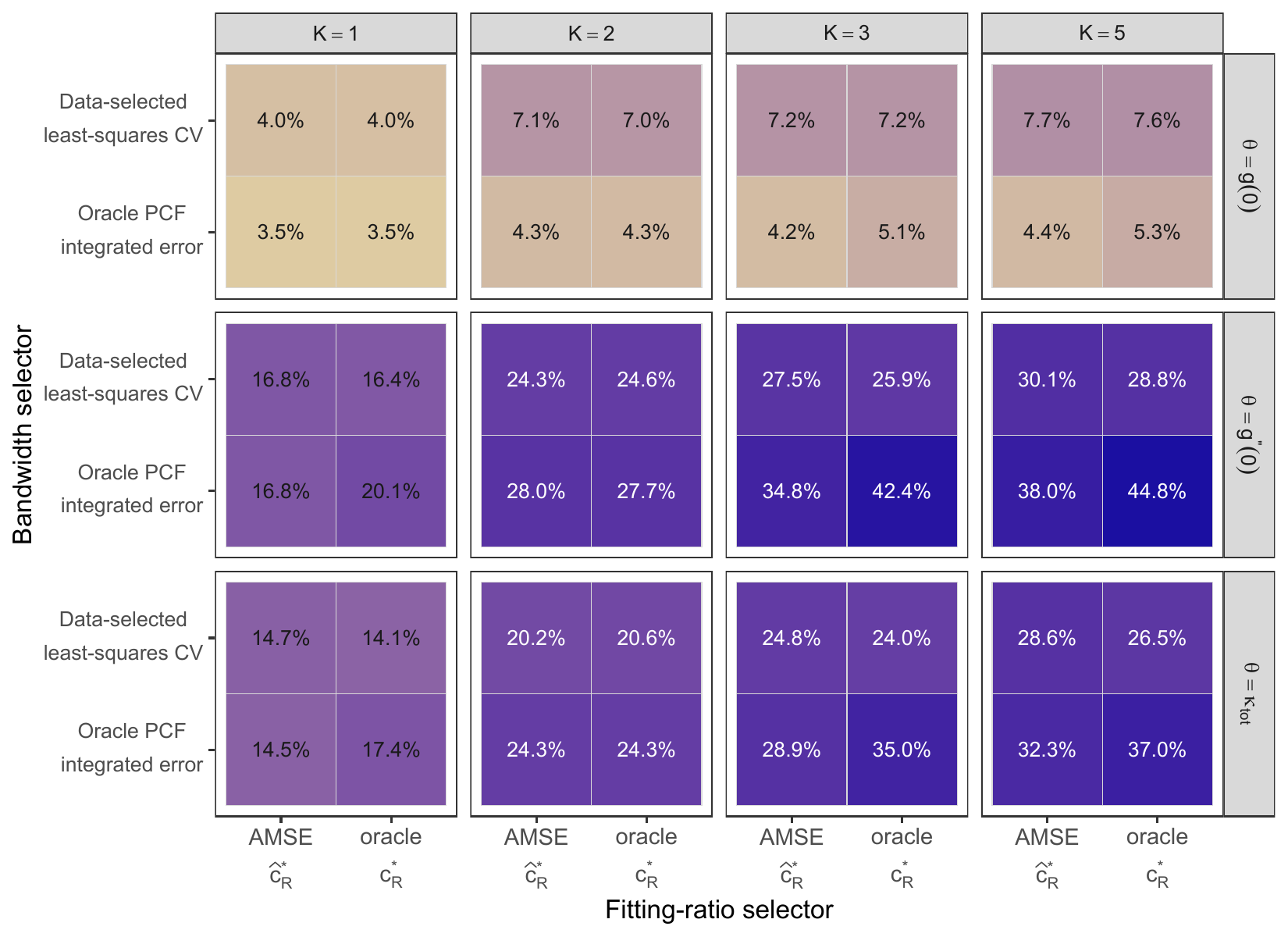}\par\medskip
\includegraphics[width=0.70\textwidth]{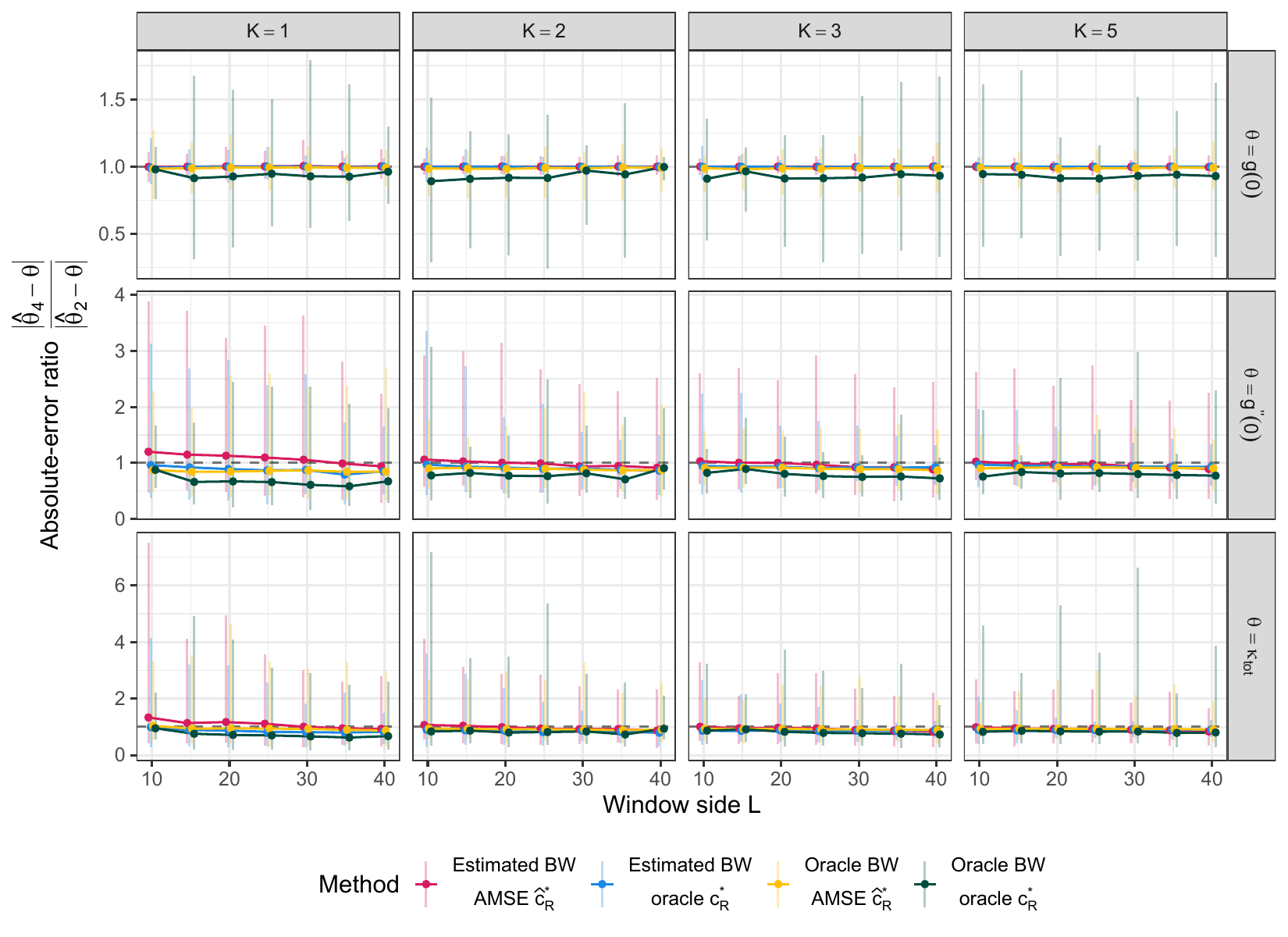}
\caption{Selector and polynomial-degree sensitivity. The upper display reports median absolute relative errors for the degree-two estimator at $L=40$, crossing the data-selected and oracle-PCF bandwidths with the plug-in AMSE and oracle-$\kappatot$-MSE fitting radii. The lower display reports paired pathwise absolute-error ratios as a function of $L$. Curves are medians and vertical intervals are empirical 10th--90th percentiles. Values below one favour degree four, whereas one indicates equal absolute error. In the lower panel, each method has a small fixed horizontal offset about the plotted window side to make overlapping intervals visible.}
\par\smallskip\noindent\textit{Alt text:} The upper heatmaps show modest
changes when only the fitting radius selector changes under the data-selected
bandwidth. In the lower panels, median error ratios for $g(0)$ stay near one,
while those for $g''(0)$ and $\kappatot$ vary more.
\label{fig:supp-selector-degree}
\end{figure}

Figure~\ref{fig:supp-degree-errors} shows that the median absolute relative errors generally decrease with $L$ for both polynomial degrees. The choice of degree has almost no effect on the estimate of $g(0)$: across practical settings, the median degree-four/degree-two paired error ratios range only from $0.997$ to $1.005$. For $g''(0)$ and $\kappatot$, the median paired ratios are generally below one, indicating that degree four improves the typical path in most settings (Figure~\ref{fig:supp-selector-degree}). At $L=40$, for example, the practical median absolute relative error of $\kappatothat$ decreases from $14.7\%$, $20.2\%$, $24.8\%$, and $28.6\%$ under degree two to $13.8\%$, $17.5\%$, $20.4\%$, and $22.9\%$ under degree four for $K=1,2,3,5$, respectively.

\begin{figure}[t]
\centering
\includegraphics[width=0.95\textwidth]{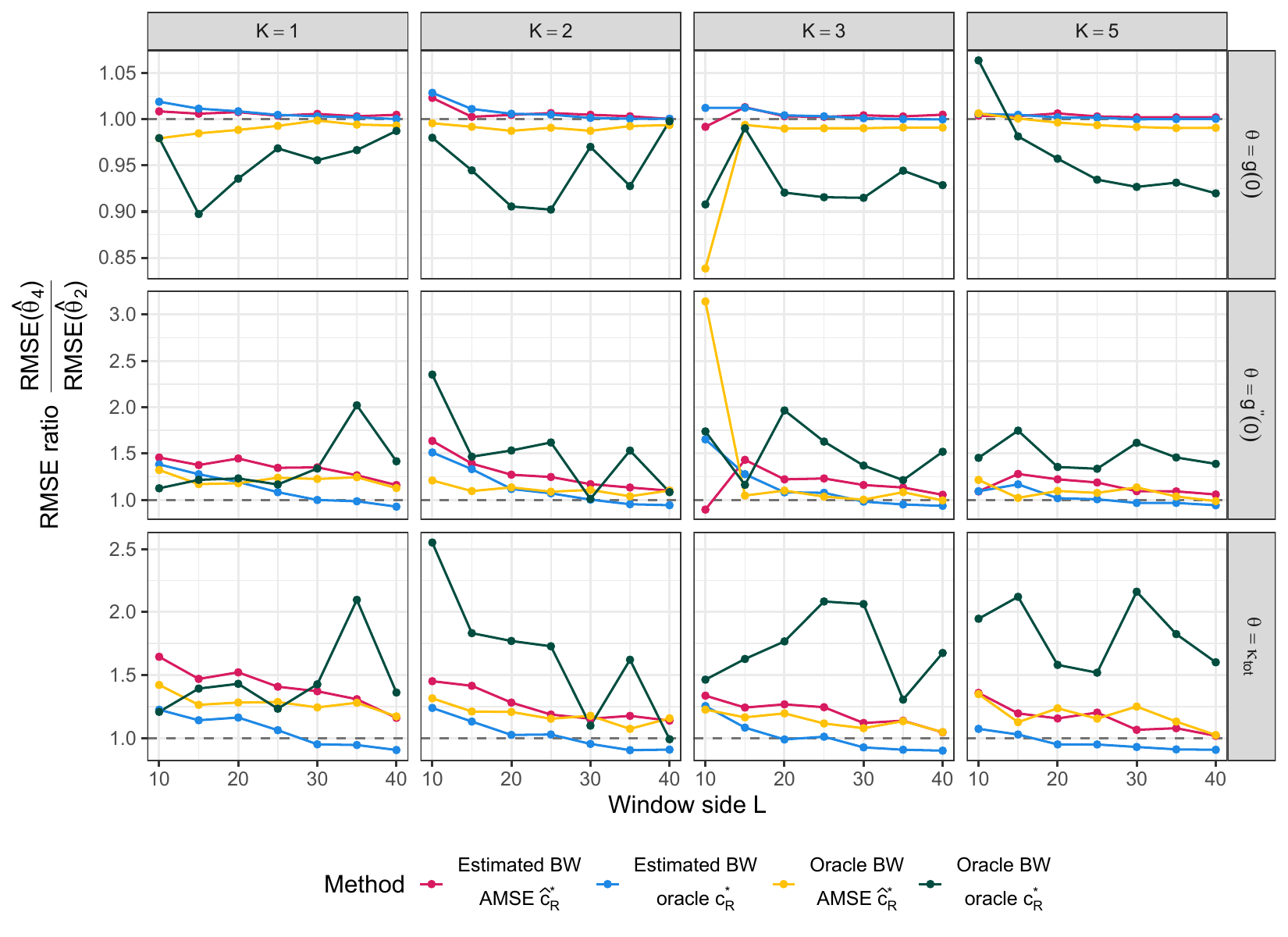}
\caption{Degree-four/degree-two RMSE ratios, computed from the same paired nested trajectories within each target, window side, and selector combination. Values below one indicate a lower RMSE for degree four.}
\par\smallskip\noindent\textit{Alt text:} The RMSE ratios for $g(0)$ cluster
near one. Ratios for $g''(0)$ and $\kappatot$ vary more by selector and are
generally above one for the practical combination.
\label{fig:supp-degree-rmse-ratio}
\end{figure}

The pathwise distributions nevertheless remain broad: the empirical 10th--90th percentile intervals of the degree-four/degree-two absolute-error ratio cross one in every practical panel. Degree four is therefore not uniformly better for individual trajectories. Figure~\ref{fig:supp-degree-rmse-ratio} shows that the RMSE comparison also depends strongly on the target and the fitting radius selector. For $g(0)$, the ratios remain close to one, confirming that the polynomial degree has little effect on its estimation. For the practical combination of the estimated bandwidth and AMSE $\widehat c_R^\star$, degree four generally increases the RMSE of both $\widehat g''(0)$ and $\kappatothat$, although the difference decreases as $L$ increases. At $L=40$, the ratios range from $1.06$ to $1.16$ for $\widehat g''(0)$ and from $1.02$ to $1.16$ for $\kappatothat$. In contrast, when the estimated bandwidth is combined with oracle $c_R^\star$, the corresponding ratios at $L=40$ are $0.93$--$0.94$ for $\widehat g''(0)$ and $0.90$--$0.91$ for $\kappatothat$, favouring degree four. The reference combination does not show the same improvement and can produce substantially larger ratios. Thus, degree four improves the typical absolute error in many settings, but its effect on RMSE is sensitive to the choice of fitting radius.

At $L=40$, the upper display in Fig.~\ref{fig:supp-selector-degree} shows that the choice of fitting radius has a relatively modest effect when the data-selected bandwidth is used. For $g(0)$, changing the radius selector alters the median absolute relative error by at most $0.1$ percentage points, while the errors across all selector combinations range from $3.5\%$ to $7.7\%$. The practical degree-two errors for $\kappatothat$ are $14.7\%$, $20.2\%$, $24.8\%$, and $28.6\%$ for $K=1,2,3,5$, respectively. The corresponding values under the oracle-PCF bandwidth and oracle-$\kappatot$-MSE radius are $17.4\%$, $24.3\%$, $35.0\%$, and $37.0\%$. Thus, the practical combination has a lower median absolute relative error than the reference combination in all four scenarios. This is possible because the oracle bandwidth minimizes integrated error in the pair-correlation estimate, rather than error in $\kappatothat$, while the oracle fitting radius minimizes mean squared error rather than median absolute error.


\begin{figure}[t]
  \centering
  \includegraphics[width=0.9\textwidth]{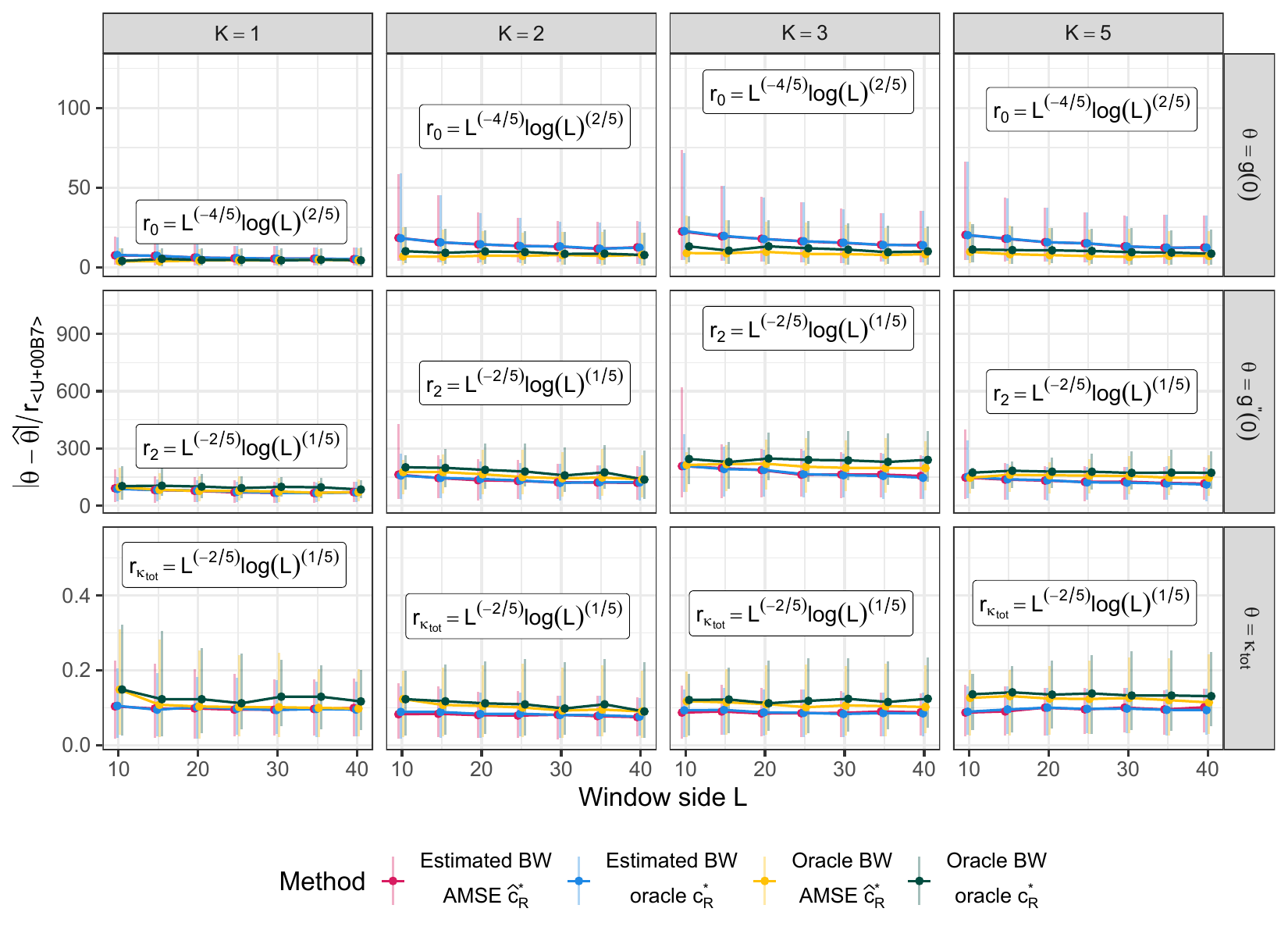}
  \caption{Nested-window normalized-error diagnostics for the degree-two estimator. Rows correspond to $\theta=g(0)$, $\theta=g''(0)$, and $\theta=\kappatot$, and columns to $K\in\{1,2,3,5\}$. Curves show the median of $|\theta-\widehat\theta|/r_\theta(L)$ against window side, with empirical 10th--90th pathwise percentiles. Colour distinguishes the four combinations obtained by crossing the data-selected and oracle bandwidths with AMSE $\widehat c_R^\star$ and oracle $c_R^\star$. Each method has a small fixed horizontal offset about the plotted window side to make overlapping intervals visible.}
  \par\smallskip\noindent\textit{Alt text:} Across the observed window sizes,
  most median errors divided by their theoretical rates change little. The
  upper percentiles generally fall with window size, especially for $g(0)$ in
  the multicomponent settings.
  \label{fig:simulation-scaled-ratios}
\end{figure}

For a descriptive comparison with the reference orders in
Corollary~\ref{cor:thomas_rates}, define
\begin{align*}
  r_0(L)&=L^{-4/5}(\log L)^{2/5},\\
  r_2(L)&=L^{-2/5}(\log L)^{1/5},\\
  r_{\kappatot}(L)&=L^{-2/5}(\log L)^{1/5}.
\end{align*}
Let $r_\theta(L)$ denote $r_0(L)$, $r_2(L)$, or $r_{\kappatot}(L)$ for $\theta=g(0)$, $g''(0)$, or $\kappatot$, respectively. Figure~\ref{fig:simulation-scaled-ratios} shows the median normalized absolute error
$|\theta-\widehat\theta|/r_\theta(L)$ for the degree-two estimator, together with empirical 10th--90th pathwise percentiles.After division by the proposed rate, the median errors show no clear upward or downward trend over \(L=10,\ldots,40\). This behaviour is clearest for $\kappatot$, while the curves for $g(0)$ and $g''(0)$ show only modest decrease relative to their broad 10th--90th percentile intervals. There is no systematic increase with $L$ across the scenarios. This stability describes the observed window range. The
reference orders concern the prescribed deterministic sequences of
Corollary~\ref{cor:thomas_rates}; the curves use numerical bandwidth
and radius selection. They therefore do not verify those asymptotic
orders for the selected procedure. The broad pathwise variability
also limits their interpretation.

\subsection{RMSE ratio across experiments}\label{supp_sec:rmse_ratios_across_experiments}

For each design setting, define the selector-efficiency ratio as
\begin{equation*}
  \frac{
    \operatorname{RMSE}\!\left(
      \kappatothat;
      \widehat h_{\rm LSCV},
      \underbrace{\widehat c_R^\star}_{\text{AMSE}}
    \right)
  }{
    \operatorname{RMSE}\!\left(
      \kappatothat;
      h_{\rm oracle\text{-}PCF},
      \underbrace{c_R^\star}_{\text{oracle}}
    \right)
  }.
\end{equation*}
The numerator is the Monte Carlo RMSE obtained using the practical combination of the least-squares-CV bandwidth and the replicate-specific AMSE $\widehat c_R^\star$. The denominator is the Monte Carlo RMSE obtained using the oracle-PCF bandwidth and oracle $c_R^\star$, which minimizes the empirical MSE of $\kappatothat$ over the candidate fitting ratios in that design setting. The same true value of $\kappatot$ is used in the numerator and denominator.

Table~\ref{tab:supp-selector-efficiency} reports the median and range of this ratio across the design settings within each experiment. A value close to one indicates similar RMSE under the practical and full-oracle combinations, whereas a value below one indicates a lower RMSE for the practical combination. Such values are possible because the oracle bandwidth minimizes integrated error in the pair-correlation estimate, rather than the final RMSE of $\kappatothat$. The practical combination has a lower RMSE in $17$ of the $18$ stable-window settings, in all six fixed-$\kappatot$ settings, and in every setting of the shape-calibration and assumption-violation experiments. In contrast, the ratios in the Thomas benchmark are highly variable and exceed one in three of the four settings. The near-Poisson ratios are not directly comparable with those from the regular experiments because the practical and full-oracle combinations are evaluated on different subsets of computable estimates: across its four settings, the practical combination has $717$ failures, compared with $389$ for the full-oracle combination.

\begin{table}[t]
\centering
\caption{Ratio of the RMSE of $\kappatothat$ under the practical combination of the least-squares-CV bandwidth and AMSE $\widehat c_R^\star$ to its RMSE under the oracle-PCF bandwidth and oracle $c_R^\star$, summarized across design settings}
\label{tab:supp-selector-efficiency}
\begin{tabular}{lcc}
\toprule
Study & Median & Range \\
\midrule
Stable window & 0.637 & 0.238--1.032 \\
Fixed $\kappatot$ & 0.650 & 0.536--0.840 \\
Shape calibration & 0.738 & 0.387--0.903 \\
Assumption violations & 0.791 & 0.490--0.956 \\
Thomas benchmark & 1.727 & 0.722--18.240 \\
Near Poisson & 5.326 & 0.568--6.769 \\
\bottomrule
\end{tabular}
\end{table}
\subsection{Deviations from Scaling Assumption~\ref{ass:scaling}}\label{supp_sec:assumption_violations}

Table~\ref{tab:supp-assumption-violations} examines departures from
Assumption~\ref{ass:scaling} between the mean offspring count $\mu_i$
and the offspring scale $\sigma_i$. All settings use $K=2$,
$(\kappa_1,\kappa_2)=(0.08,0.03)$,
$(\sigma_1,\sigma_2)=(0.15,0.35)$, $L=30$, and $c_\mu=400$.
The results concern the practical degree-two estimator using the
data-selected bandwidth and AMSE $\widehat c_R^\star$. More generally,
the simulations set
\begin{equation*}
    \mu_i=c_\mu m_i\sigma_i^{q_\mu},
\end{equation*}
where $q_\mu$ controls the power-law dependence on scale and $m_i$ is a component-specific multiplier. Write $\boldsymbol m=(m_1,\ldots,m_K)$. The identifying assumption corresponds
to $q_\mu=2$ and common multipliers $m_i=1$, so that
$\mu_i=c_\mu\sigma_i^2$ for every component.

Recall that $\lambda_i=\kappa_i\mu_i$ and
$\lambda=\sum_i\lambda_i$. The identity of Theorem~\ref{thm:sumkappa} targets
\begin{equation*}
    \kappa^\dagger
  =
  \frac{C_0^2}{C_2}
  \frac{g''(0)}{\{g(0)-1\}^2},
\end{equation*}
where
\begin{equation*}
  g(0)-1
  =
  C_0\sum_i
  \frac{(\lambda_i/\lambda)^2}{\kappa_i\sigma_i^2},
  \qquad
  g''(0)
  =
  C_2\sum_i
  \frac{(\lambda_i/\lambda)^2}{\kappa_i\sigma_i^4}.
\end{equation*}
Substitution of $\mu_i=c_\mu m_i\sigma_i^{q_\mu}$ gives the pseudo-target
\begin{equation*}
  \kappa^\dagger(q_\mu,\boldsymbol m)
  =
  \frac{
    \left(\sum_i\kappa_i m_i^2\sigma_i^{2q_\mu-4}\right)
    \left(\sum_i\kappa_i m_i\sigma_i^{q_\mu}\right)^2
  }{
    \left(\sum_i\kappa_i m_i^2\sigma_i^{2q_\mu-2}\right)^2
  }.
\end{equation*}
The common coefficient $c_\mu$ cancels from this expression. When $q_\mu=2$ and $m_i=1$ for every component, it simplifies exactly to
$\kappa^\dagger=\sum_i\kappa_i=\kappatot=0.11$. Hence, these rows have no structural bias. Nevertheless, the observed relative
biases are $-20.2\%$ for Gaussian offspring and $-40.6\%$ for Laplace offspring, showing that the absence of structural bias does not eliminate finite-window estimation bias.

For the two alternative exponents examined here, the curvature identity targets $\kappa^\dagger$ rather than $\kappatot$. For $q_\mu=1.5$, the pseudo-target is $0.1442$, corresponding to an upward structural bias of $0.0342$. The practical estimator has a relative bias of $6.3\%$ for Gaussian offspring, substantially below the structural relative bias of $31.1\%$, and a relative bias of $-18.0\%$ for Laplace offspring. Thus, in the Laplace case, the downward finite-window effect is sufficiently large to reverse the direction of the structural bias.

For $q_\mu=2.5$, the pseudo-target is $0.0766$, giving structural bias $-0.0334$. The observed relative biases are more negative, at $-46.8\%$ for Gaussian offspring and $-58.7\%$ for Laplace
offspring. The unequal-multiplier experiment retains $q_\mu=2$ but sets $(m_1,m_2)=(0.5,1.5)$. With $c_\mu=400$, this gives
\begin{equation*}
  (\mu_1,\mu_2)=(4.5,73.5),
\end{equation*}
instead of $(9,49)$ under common multipliers. This component-specific departure reduces the pseudo-target to $0.0473$, producing a structural bias $0.0473-0.11=-0.0627$. The corresponding relative biases are $-63.2\%$ for Gaussian offspring and $-69.6\%$ for Laplace offspring.

Laplace offspring yield a more negative relative bias and a larger relative RMSE than the Gaussian offspring under every matched relation. All $4000$ replications yielded finite estimates, although $13$ estimates ($0.325\%$) were nonpositive. The common quadratic relation guarantees that \(\kappa^\dagger=\kappa_{\rm tot}\). In the designs examined here, departures from that relation shifted the target in either direction.

\begin{table}[t]
\centering
\caption{Assumption-violation experiment for the practical degree-two estimator using the data-selected bandwidth and AMSE $\widehat c_R^\star$. Structural bias is the pseudo-target minus
$\kappatot$; the last two columns concern estimation of $\kappatot$}
\label{tab:supp-assumption-violations}
\small
\begin{tabular}{llrrrr}
\toprule
Relation & Offspring & Pseudo-target & Structural bias &
Relative bias & Relative RMSE \\
\midrule
$q_\mu=1.5$ & Gaussian & 0.1442 & 0.0342 & 0.063 & 0.166 \\
$q_\mu=1.5$ & Laplace  & 0.1442 & 0.0342 & $-0.180$ & 0.239 \\
$q_\mu=2$   & Gaussian & 0.1100 & 0      & $-0.202$ & 0.293 \\
$q_\mu=2$   & Laplace  & 0.1100 & 0      & $-0.406$ & 0.446 \\
$q_\mu=2.5$ & Gaussian & 0.0766 & $-0.0334$ & $-0.468$ & 0.504 \\
$q_\mu=2.5$ & Laplace  & 0.0766 & $-0.0334$ & $-0.587$ & 0.620 \\
Unequal multipliers & Gaussian & 0.0473 & $-0.0627$ & $-0.632$ & 0.637 \\
Unequal multipliers & Laplace  & 0.0473 & $-0.0627$ & $-0.696$ & 0.703 \\
\bottomrule
\end{tabular}
\end{table}
%

\subsection{Estimating \texorpdfstring{$C_0^2/C_2$}{C0\string^2/C2}}\label{supp_sec:estimating_shape_constant_experiment}

For the Laplace sensitivity calculations, the standardized density is $f_0(x)=e^{-\|x\|}/(2\pi)$.
It satisfies $\int f_0^2=1/(8\pi)$ and
$\int\|\nabla f_0\|^2=1/(8\pi)$, so the identification constants are $C_0=1/(8\pi)$ and $C_2=-1/(16\pi)$ by the analytic condition in Section~\ref{sec:identification_at_the_origin}.
This density has square-integrable weak first derivatives, but its second derivatives contain a non-square-integrable $1/\|x\|$ term near zero. Consequently, the $C^2$ area smoothness used for the stated strong rates and Gaussian bandwidth example is not imposed on these Laplace sensitivity calculations.

The true value of the shape constant depends on the offspring family.
For Gaussian offspring,
\begin{equation*}
\frac{C_0^2}{C_2}
=
-\frac{1}{2\pi}
\approx -0.1592,
\end{equation*}
whereas for the bivariate isotropic Laplace distribution,
\begin{equation*}
\frac{C_0^2}{C_2}
=
-\frac{1}{4\pi}
\approx -0.0796.
\end{equation*}
These values are unchanged across $K$, $L$, and $c_\mu$.

\begin{figure}[t]
\centering
\includegraphics[width=0.96\textwidth]{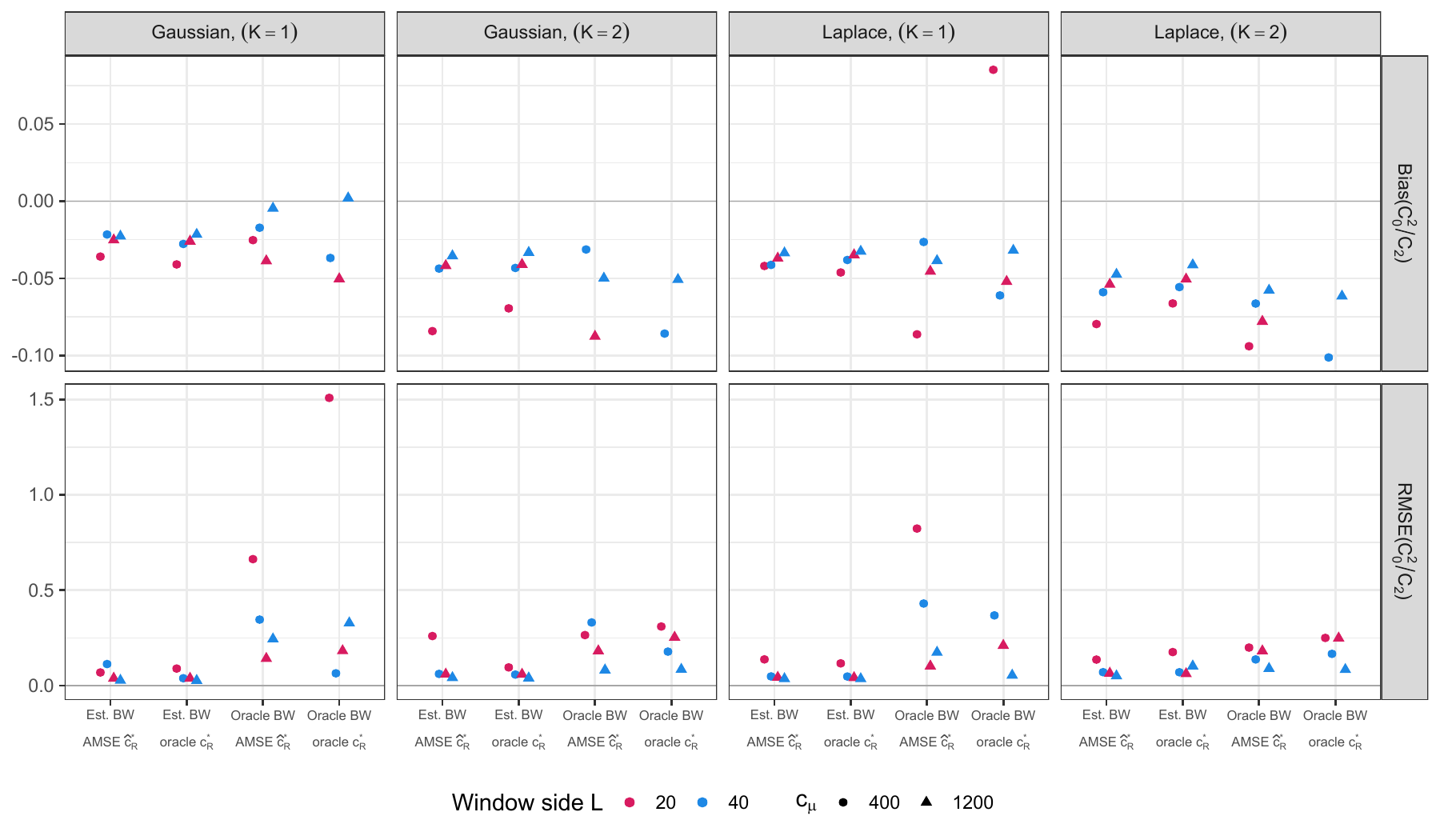}
\caption{Calibration of the shape constant $C_0^2/C_2$ by offspring
family, component count, selector combination, window side, and
$c_\mu$. Points show Monte Carlo bias and RMSE, with point symbols distinguishing
$c_\mu=400$ and $c_\mu=1200$. Six absolute bias values and one RMSE value exceeded their respective upper Tukey fences. We omitted these points from the display only.}
\par\smallskip\noindent\textit{Alt text:} Most displayed bias points are below
zero for both offspring families. The largest displayed RMSE points occur at
the smaller window with oracle bandwidth.
\label{fig:supp-shape-calibration}
\end{figure}

Figure~\ref{fig:supp-shape-calibration} summarises estimation under the
practical estimator (Remark~\ref{rem:calibration_of_constant}). When $L$ increases from $20$ to $40$, the
$(\text{bias},\text{RMSE})$ pairs for $c_\mu=400$ change from $(-0.036,0.069)$ to $(-0.022,0.113)$ and from $(-0.084,0.260)$ to
$(-0.044,0.061)$ for Gaussian offspring with $K=1$ and $K=2$, respectively, and from $(-0.042,0.137)$ to $(-0.041,0.048)$ and from
$(-0.080,0.136)$ to $(-0.059,0.070)$ for Laplace offspring. For $c_\mu=1200$, the corresponding changes are from $(-0.025,0.038)$ to $(-0.023,0.027)$ and from $(-0.042,0.059)$ to $(-0.035,0.041)$ for Gaussian offspring, and from $(-0.037,0.043)$ to $(-0.034,0.036)$ and
from $(-0.054,0.064)$ to $(-0.047,0.050)$ for Laplace offspring. Thus, increasing $L$ reduces absolute bias in all eight settings and
RMSE in seven, with the sole RMSE exception occurring for Gaussian offspring with $K=1$ and $c_\mu=400$. At fixed $L$, offspring family,
and $K$, increasing $c_\mu$ from $400$ to $1200$ reduces RMSE in all eight comparisons and absolute bias in seven; the only exception is Gaussian offspring with $K=1$ and $L=40$, where the absolute bias increases slightly from $0.022$ to $0.023$.

Combinations involving the oracle selectors remain more variable, particularly at $L=20$. This does not contradict their oracle
definitions: the oracle bandwidth minimizes integrated pair-correlation error, while oracle $c_R^\star$ minimizes the MSE of $\kappatothat$. Neither selector directly minimizes the error in an estimated ratio whose denominator depends on curvature near zero.
Consequently, estimation of $C_0^2/C_2$ can remain unstable even when estimation of $\kappatot$ improves. The largest RMSE is $3.587$, for Laplace offspring with $K=1$, $c_\mu=400$, and $L=20$, under the oracle-bandwidth/oracle-$c_R^\star$ combination.

For readability, Fig.~\ref{fig:supp-shape-calibration} omits six bias points whose absolute values exceed the Tukey upper display fence. All six occur at $L=20$. Under the oracle-bandwidth/oracle-$c_R^\star$ combination, the omitted biases are $-0.134$ for Gaussian offspring with $K=1$ and $c_\mu=400$; $-0.177$ and $-0.148$ for Gaussian offspring with $K=2$ and $c_\mu=400$ and $1200$, respectively; and $-0.120$ and $-0.118$ for Laplace offspring with $K=2$ and $c_\mu=400$ and $1200$, respectively. The remaining omitted bias is $-0.121$, for Gaussian offspring with $K=2$ and $c_\mu=400$, under the oracle-bandwidth/AMSE-$\widehat c_R^\star$ combination. The figure also omits one RMSE point beyond its Tukey upper display fence: the value $3.587$ for Laplace offspring with $K=1$, $c_\mu=400$, and $L=20$, under the oracle-bandwidth/oracle-$c_R^\star$ combination.
All omitted points remain part of the numerical summaries.

\subsection{Near Poisson}\label{supp_sec:near_poisson_experiment}

The near-Poisson experiment consists of one-component Thomas cluster processes. Each parent produces a Poisson number of offspring with mean
\begin{equation*}
  \mu=c_\mu\sigma^2=2.5(0.2)^2=0.1,
\end{equation*}
and the offspring have a Gaussian displacement scale $\sigma=0.2$. The intensity of the observed offspring process is
\begin{equation*}
  \lambda=\kappatot\mu
  \in\{0.2,1,5,20\}.
\end{equation*}
In the window of side $L=10$, these intensities correspond to expected
point counts of $20$, $100$, $500$, and $2000$, respectively.

For this Thomas process,
\begin{equation*}
  g(0)-1=\frac{1}{4\pi\kappatot\sigma^2},
\end{equation*}
which gives $0.9947$, $0.1989$, $0.03979$, and $0.009947$ over the four values of $\kappatot$. Thus, ``near Poisson'' refers to the normalized second-order behaviour $g(r)\to1$ as $\kappatot$ increases. Every simulated process nevertheless remains a cluster process, and the observed point intensity $\lambda$ also increases across the experiment.

The estimation becomes increasingly ill-conditioned as $g(0)-1$ approaches zero because $\kappatothat$ contains $\{\widehat g(0)-1\}^{-2}$. Small estimation errors can therefore make $\widehat g(0)\leq1$, produce an extremely small denominator, or prevent the plug-in AMSE from being finite at any candidate radius. Under the fully practical selector, the failure fractions were $52.4\%$, $32.4\%$, $27.2\%$, and $31.4\%$, while the corresponding nonpositive-estimate
fractions were $6.8\%$, $8.6\%$, $10.2\%$, and $15.0\%$. The non-monotone failure pattern reflects two competing effects: the pair-correlation signal $g(0)-1$ becomes weaker, while the expected number of observed
points increases.

Among the estimates that remained computable, the conditional relative
RMSE values were $359$, $38.7$, $310$, and $658$, respectively. The practical estimator failed least often at \(\kappa_{\rm tot}=50\) ($27.2\%$), but among the successful replicates its relative RMSE was much higher there than at \(\kappa_{\rm tot}=10\) ($310$ versus $38.7$). These values must be interpreted jointly with the failure fractions, as conditioning on successful estimation changes the set of replicates that contribute to the RMSE.

\begin{figure}[t]
\centering
\includegraphics[width=0.95\textwidth]{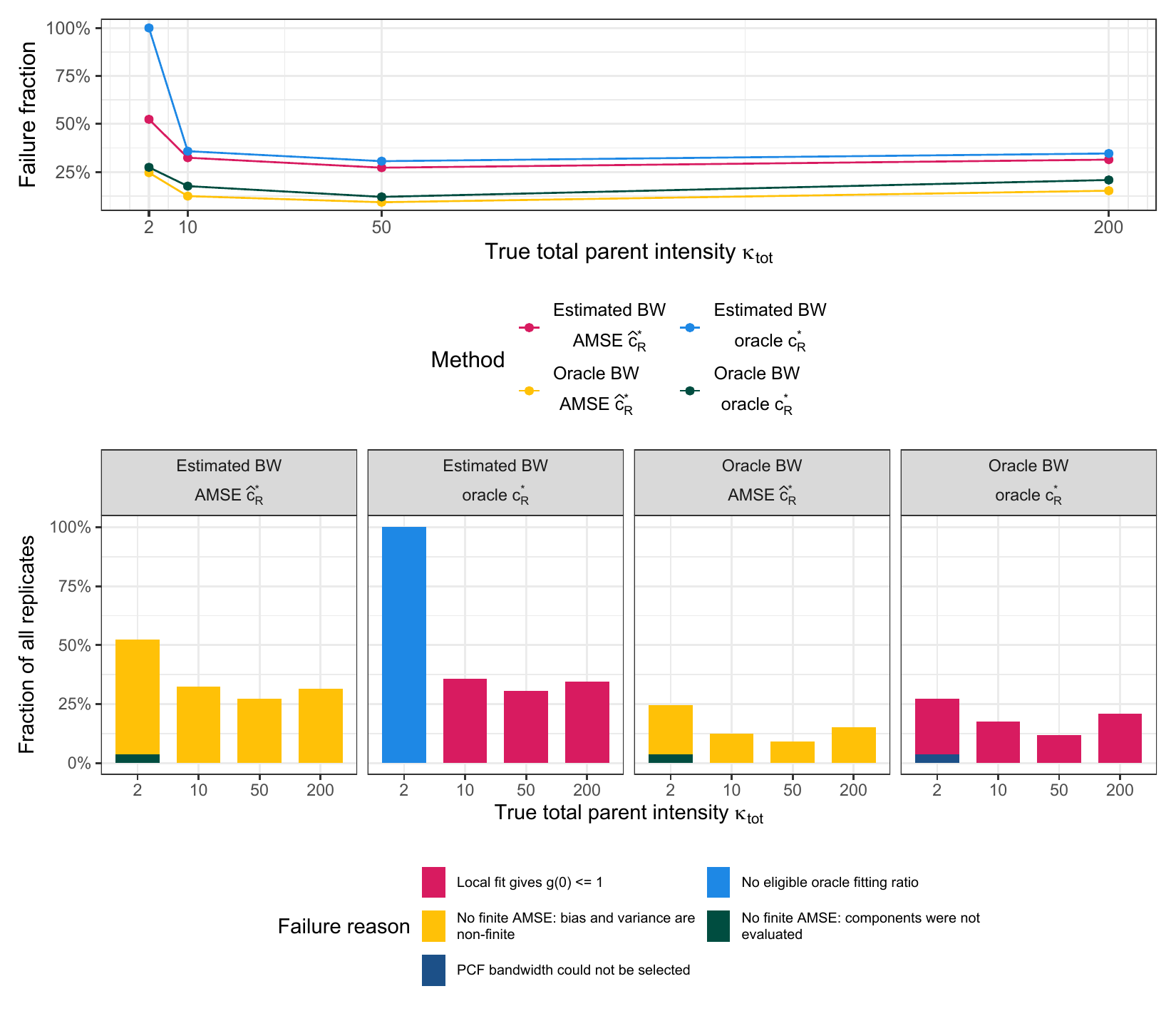}
\caption{Near-Poisson failure fractions and reasons against true parent intensity. The display excludes regular experiments, in which failures were absent or negligible.}
\par\smallskip\noindent\textit{Alt text:} Failure fractions are high
throughout the near-Poisson grid. The stacked bars show that non-finite AMSE
values dominate failures for the AMSE selector, while local fits giving $g(0)$
at or below one account for most failures with an oracle radius.
\label{fig:supp-near-poisson-failures}
\end{figure}

\begin{figure}[p]
\centering
\includegraphics[width=0.95\textwidth]{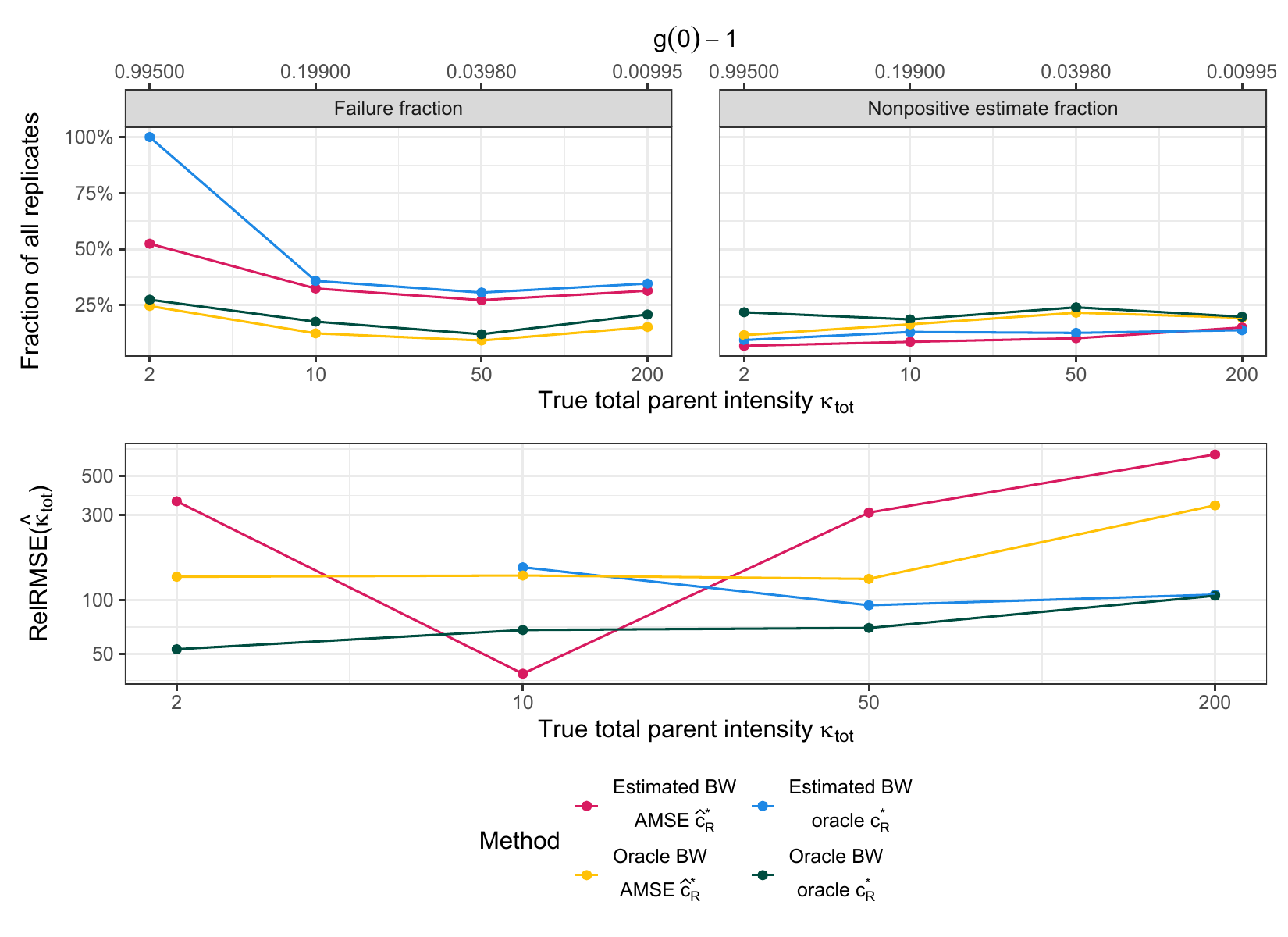}
\caption{Near-Poisson sensitivity for the one-component Thomas-process experiment. The lower horizontal labels give the total parent intensity $\kappatot$ and the upper labels give the corresponding $g(0)-1$. Failure and nonpositive-estimate fractions use linear vertical scales; conditional relative RMSE uses a logarithmic vertical scale and is calculated only from computable estimates. All finite relative-RMSE summaries are shown; one method and design combination has no relative-RMSE value because no estimate was computable.}
\par\smallskip\noindent\textit{Alt text:} Failure fractions fall from the
first setting and rise again at the last. Nonpositive estimates occur
throughout. The practical estimator's conditional relative RMSE is lowest at
$\kappatot=10$ and highest at $\kappatot=200$.
\label{fig:supp-near-poisson-sensitivity}
\end{figure}

Figure~\ref{fig:supp-near-poisson-sensitivity} plots the four design settings at equally spaced positions. The lower horizontal axis gives $\kappatot$, while the upper axis gives the corresponding value of
$g(0)-1$. The relative-RMSE panel uses a logarithmic vertical scale because its values span several orders of magnitude. All finite relative-RMSE summaries lie below the current Tukey upper display fence of $963.2$ and are therefore shown. The relative RMSE for the data-selected-bandwidth/oracle-$c_R^\star$ combination at $\kappatot=2$ is undefined because none of its replicates produced a computable estimate.

\subsection{Correctly specified Thomas benchmark}
\label{supp_sec:correctly_specified_thomas_experiment}

\begin{figure}[t]
\centering
\includegraphics[width=0.94\textwidth]{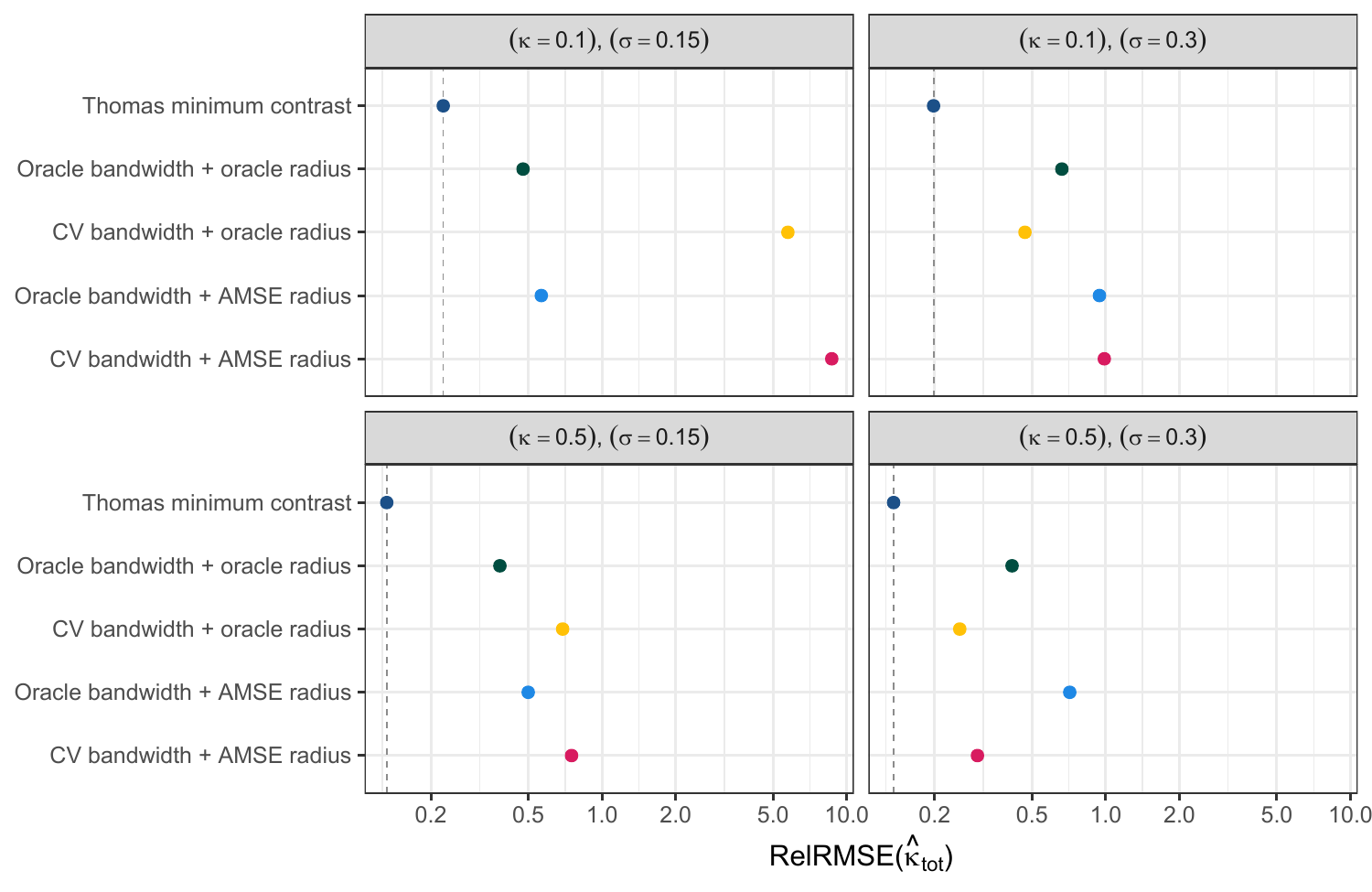}
\caption{Relative RMSE for four selector combinations of $\kappatothat$ and the correctly specified Thomas minimum-contrast
estimator in four one-component scenarios. Dashed vertical lines give the Thomas minimum-contrast RMSE in each panel. The horizontal axis is logarithmic. Relative RMSE is calculated from computable estimates.}
\par\smallskip\noindent\textit{Alt text:} In all four panels, the correctly
specified Thomas fit has the lowest relative RMSE. The gap is largest for the
practical estimator when $\kappa=0.1$ and $\sigma=0.15$.
\label{fig:supp-thomas-benchmark}
\end{figure}

The benchmark compares $\kappatothat$ with a correctly specified one-component Thomas fit via minimum contrast, using Ripley's $K$-function \citep{supp-ripley1977}. As shown in Fig.~\ref{fig:supp-thomas-benchmark}, at $(\kappa,\sigma)=(0.1,0.15),(0.1,0.30),(0.5,0.15),(0.5,0.30)$, the relative RMSE of the Thomas minimum contrast was $0.225$, $0.198$, $0.132$, and $0.136$, respectively. Under the practical estimator, comprising the data-selected bandwidth and AMSE $\widehat c_R^\star$, the corresponding values were $8.681$, $0.987$, $0.751$, and $0.299$. The Thomas minimum-contrast estimator had the lowest relative RMSE across all scenarios.

The Thomas estimator and the fully practical estimator were computable in all 500 replicates in every scenario. At \((\kappa,\sigma)=(0.1,0.15)\), the combination of the CV bandwidth and oracle fitting radius gave \(\widehat g(0)=0.832\) in one replicate. Its relative RMSE was therefore computed from the 499 replicates that met the threshold for estimating \(\kappa_{\rm tot}\). The parametric method's advantage is expected to hold because the generating family and the number of components are correctly specified.

%

\subsection{Normal approximation and interval coverage}\label{supp_sec:clt_coverage}

We used the two- and three-component Thomas scenarios from the nested-window
study. For $K=2$, the parent intensities and Gaussian displacement scales
were $(\kappa_1,\kappa_2)=(0.08,0.03)$ and $(s_1,s_2)=(0.15,0.35)$.
For $K=3$, they were $(\kappa_1,\kappa_2,\kappa_3)=(0.06,0.03,0.015)$ and
$(s_1,s_2,s_3)=(0.12,0.24,0.40)$. We set $\mu_i=400s_i^2$.
For each scenario and square window side $L\in\{20,40,80\}$,
we simulated 500 independent patterns.

We used the translation-corrected rectangular boundary kernel and the
uniform local-linear fit at $M=32$ equally spaced area locations between
zero and $a_R$. We fixed the area bandwidth at $h=0.5L^{-1/2}$ and set
$a_R=0.5625h$. For patterns with $N_n\geq2$ and $\widehat u_{0,n}>1$,
we formed a two-sided normal interval using $\widehat s_{\kappa,n}$ from
\eqref{eq:origin_se} and the $97.5$th percentile of the standard normal
distribution. We computed $Q_{11}$ by integrating the squared equivalent
slope kernel between successive support endpoints. The intervals were
reported as computed, including negative endpoints. As a diagnostic
for smoothing bias, we also checked whether the same intervals contained
$\kappa_n^\circ$ from \eqref{eq:origin_centres}, evaluated at the true PCF.

All 500 replicates in each setting yielded finite intervals
(Table~\ref{tab:supp-clt-coverage}). Coverage of $\kappatot$ ranged from
$94.4\%$ to $96.4\%$, with Monte Carlo standard errors between $0.8$ and
$1.0$ percentage points. Coverage of the smoothing centre ranged from
$96.6\%$ to $98.4\%$. Median widths fell with $L$. At $L=80$, they were
$0.122$ and $0.116$ for $K=2$ and $K=3$, respectively, about $1.1$ times
the corresponding true intensities.

\begin{figure}[p]
\centering
\includegraphics[width=\textwidth]{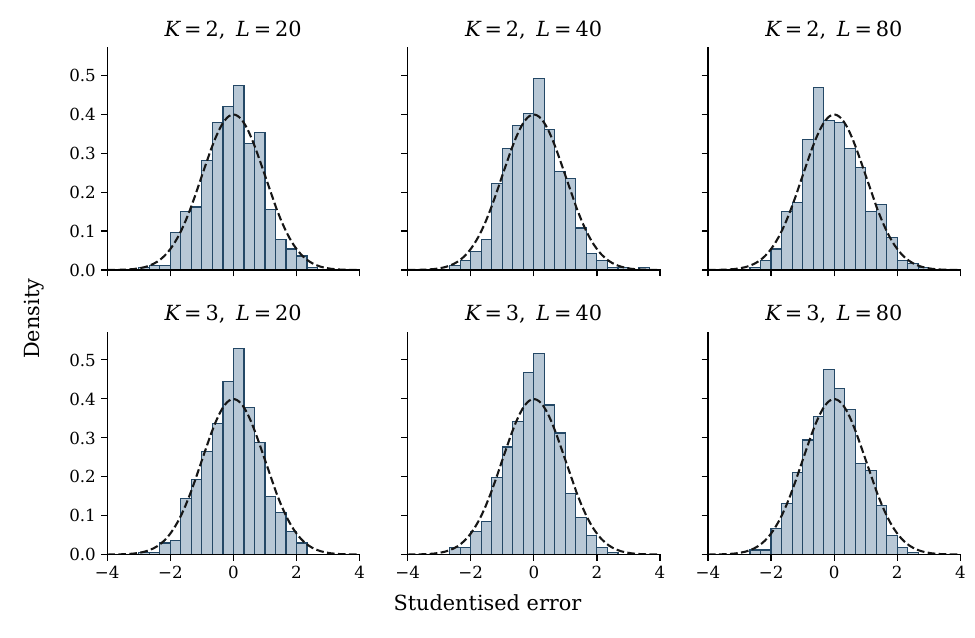}
\caption{Histograms of the studentized errors centred at $\kappa_n^\circ$
for the six settings. Each histogram uses 500 replicates. The dashed
curve is the standard normal density.}
\par\smallskip\noindent\textit{Alt text:} All six histograms peak near zero
and have less spread than the dashed standard normal curve. The narrower
spread is particularly visible for $K=3$ and $L=40$.
\label{fig:supp-clt-histograms}
\end{figure}

\begin{figure}[p]
\centering
\includegraphics[width=\textwidth]{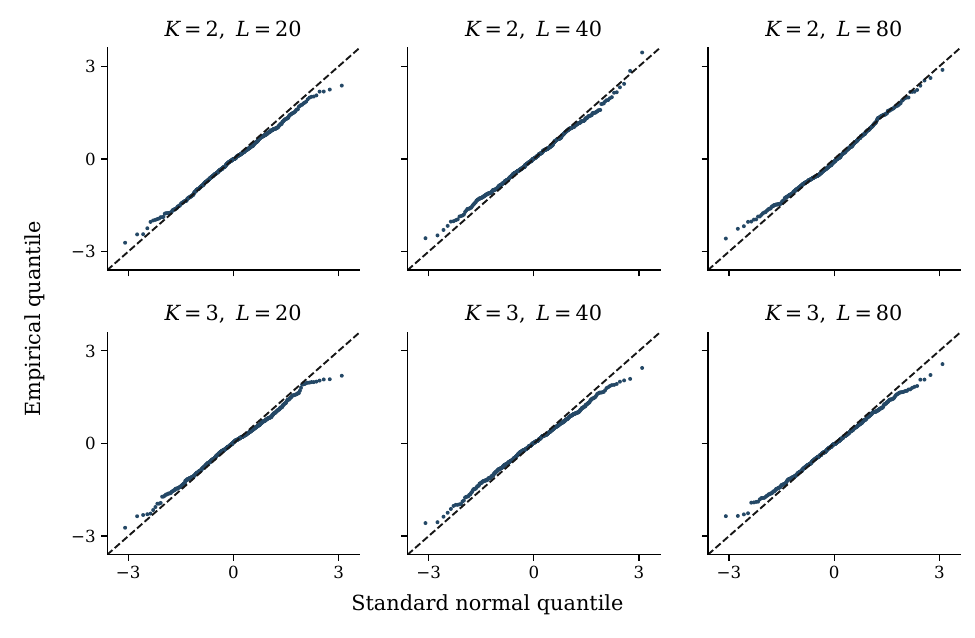}
\caption{Normal Q--Q plots of the same studentized errors. The dashed
line is the identity line, and the reference quantiles are from the
standard normal distribution.}
\par\smallskip\noindent\textit{Alt text:} The central quantiles in all six
panels follow the diagonal closely. At the ends, the points generally lie
above the line on the left and below it on the right.
\label{fig:supp-clt-qq}
\end{figure}

\begin{table}[t]
\centering
\small
\caption{Empirical coverage and median width of nominal $95\%$ normal intervals with deterministic tuning. Each setting uses 500 independent replicates. Coverage is calculated over the finite intervals. Shapiro--Wilk tests use the studentized errors centred at $\kappa_n^\circ$, with Holm adjustment across the six settings}
\label{tab:supp-clt-coverage}
\begin{tabular}{@{}rrrrrrrr@{}}
\toprule
& & & \multicolumn{2}{c}{Coverage (\%)} & & \multicolumn{2}{c}{Shapiro--Wilk $p$-value} \\
\cmidrule(lr){4-5}\cmidrule(l){7-8}
$K$ & $L$ & Finite intervals & $\kappatot$ & $\kappa_n^\circ$ & Median width
& Unadjusted & Holm-adjusted \\
\midrule
2 & 20 & 500 & 94.4 & 97.0 & 0.174 & 0.660 & 1.000 \\
2 & 40 & 500 & 96.4 & 97.0 & 0.145 & 0.681 & 1.000 \\
2 & 80 & 500 & 96.4 & 96.6 & 0.122 & 0.031 & 0.183 \\
3 & 20 & 500 & 95.2 & 96.8 & 0.165 & 0.298 & 1.000 \\
3 & 40 & 500 & 95.6 & 97.2 & 0.139 & 0.787 & 1.000 \\
3 & 80 & 500 & 96.2 & 98.4 & 0.116 & 0.798 & 1.000 \\
\bottomrule
\end{tabular}
\end{table}
We assessed the normal approximation using the studentized errors
\[
  \frac{\kappatothat-\kappa_n^\circ}{\widehat s_{\kappa,n}}.
\]
In each setting we applied the Shapiro--Wilk test to the 500 errors and
compared their distribution with the standard normal distribution
in Fig.~\ref{fig:supp-clt-histograms} and~\ref{fig:supp-clt-qq}.
After Holm adjustment across the six settings, no test rejected
normality at the $5\%$ level (Table~\ref{tab:supp-clt-coverage}).
The sample means ranged from $-0.043$ to $0.017$ and the sample
standard deviations from $0.856$ to $0.942$. The standard deviations
below one are consistent with the above-nominal coverage of the
smoothing centre.


\clearpage

\section{Proof of Theorem~\ref{thm:origin_clt}}
\label{Appendix:origin_clt}

The intercept and slope are computed from the same PCF estimates. Their
joint covariance can be obtained by writing each fitted coefficient as
a pair sum with its own equivalent kernel from \eqref{eq:origin_profiles}.
As in the proof of Proposition~\ref{prop:uniform_area_rates}, we first
use the true intensity $\lambda$ in the pair sum and then account for
its estimation.

\subsection{Regularity of the displacement densities}

\begin{lemma}\label{lem:clt_sobolev}
Under Assumptions~\ref{ass:same_scale_family} and~\ref{ass:phi0_smooth},
$f_0\in H^1(\R^2)$ and $f_i\in L^r(\R^2)$ for every component $i$ and
$1\leq r<\infty$. If $f_0\in H^2(\R^2)$, then
$u(a)=u_0+u_1a+O(a^2)$ as $a\downarrow0$.
\end{lemma}

The proof is in Section~\ref{sec:proof_clt_sobolev}.

\subsection{An integral bound for the density factors}

In the cumulant expansion for the pair sum, each displacement density links an observed point to its parent. After fixing the relative displacements within each connected group of observed pairs, we use one point from each group as an anchor. The vertices in the following lemma then represent these anchors and the latent parents, and the shifts $a_e$ record the offsets of the observed points from their anchors. The bound allows us to integrate over all parents and all but one anchor uniformly in those offsets.

\begin{lemma}\label{lem:clt_density_graph}
Let $G=(\mathcal V,\mathcal E)$ be a finite connected multigraph
without loops, with $m\geq1$ edges. Orient each edge and associate with
it a nonnegative function $f_e\in L^1(\R^2)\cap L^m(\R^2)$. Fix one
vertex location and integrate
\[
 \prod_{e=(v,w)\in\mathcal E} f_e(x_v-x_w+a_e)
\]
over all other vertex locations. The integral is bounded by a
product of $L^r$ norms of the $f_e$, with $1\leq r\leq m$, uniformly
in the fixed location and the shifts $a_e\in\R^2$.
\end{lemma}

The proof is in Section~\ref{sec:proof_clt_density_graph}.

\subsection{Expectation and factorial cumulants of the pair sum}

For a bounded Borel function $q$ supported on $[0,S]$, with $S$ as
in \eqref{eq:origin_profiles}, define
\begin{equation}\label{eq:clt_pair_statistic}
 T_n(q)=\lambda^{-2}\sum_{x,y\in X\cap W_n}^{\ne}
 e_n(y-x)h_n^{-1}q\{\pi\|y-x\|^2/h_n\}.
\end{equation}
This is the pair sum defining $\widetilde u_n$ in
Section~\ref{sm:rate_assumptions}, with the kernel replaced by the
rescaled $q$. Pairs are ordered. The support of $q$
restricts displacements to $\|v\|\leq\sqrt{Sh_n/\pi}$. On this set,
the overlap $(L_n-|v_1|)(L_n-|v_2|)$ gives, uniformly,
\begin{equation}\label{eq:clt_translation}
 L_n^2e_n(v)=1+O(\sqrt{h_n}/L_n).
\end{equation}
By the second-order Campbell formula, the ordered pair sum is
integrated against the product density $\lambda^2 g(\|y-x\|)$.
The factor $\lambda^2$ cancels the $\lambda^{-2}$ in
\eqref{eq:clt_pair_statistic}. With $v=y-x$, the conditions
$x,y\in W_n$ restrict $x$ to $W_n\cap(W_n-v)$. Integrating over
$x$ therefore gives
\[
 \E T_n(q)
 =\int_{\R^2} |W_n\cap(W_n-v)|\,e_n(v)
 h_n^{-1}q(\pi\|v\|^2/h_n)g(\|v\|)\,dv.
\]
For all sufficiently large $n$, the overlap is positive for every
$\|v\|\leq\sqrt{Sh_n/\pi}$, so its product with $e_n(v)$ is one
wherever $q$ contributes, by \eqref{eq:edge_unbiasedness}.
Using the area variable $a=\pi\|v\|^2$ in \eqref{eq:area_identity},
with $u(a)=g(\sqrt{a/\pi})$, and then setting $t=a/h_n$, we obtain
\begin{equation}\label{eq:clt_pair_expectation}
 \begin{aligned}
  \E T_n(q)
  &=\int_0^{Sh_n} h_n^{-1}q(a/h_n)u(a)\,da\\
  &=\int_0^S q(t)u(h_nt)\,dt.
 \end{aligned}
\end{equation}

The next lemma gives the density identities used in the covariance calculation and shows that $T_n(q)$ has moments of all orders for all sufficiently large $n$.
\begin{lemma}\label{lem:clt_pair_moments}
Let $c^{(r)}$ and $\rho_r$ be the factorial cumulant and product
densities of order $r$ for the superposition in
Theorem~\ref{thm:origin_clt}, and let $\mathfrak P_r$ be the set of
partitions of $\{1,\ldots,r\}$. For each $r\geq1$, both densities are
bounded and satisfy
\begin{equation}\label{eq:clt_factorial_cumulants}
 \begin{aligned}
  c^{(r)}(x_1,\ldots,x_r)
  &=\sum_{i=1}^K\kappa_i\mu_i^r
    \int_{\R^2}\prod_{j=1}^r f_i(x_j-y)\,dy,\\
  \rho_r(x_1,\ldots,x_r)
  &=\sum_{\mathcal P\in\mathfrak P_r}\prod_{B\in\mathcal P}
    c^{(|B|)}(x_j:j\in B).
 \end{aligned}
\end{equation}
In particular, $c^{(1)}=\lambda$ and
$\rho_2(x,y)=\lambda^2g(\|x-y\|)$. For $r\geq2$,
\begin{equation}\label{eq:clt_cumulant_mass}
 \int_{(\R^2)^{r-1}}c^{(r)}(0,x_2,\ldots,x_r)\,dx_2\cdots dx_r
 =\sum_i\kappa_i\mu_i^r.
\end{equation}
The count $N(B)$ in any bounded Borel set $B$ has moments of all
orders. For each bounded $q$ supported on $[0,S]$, the pair sum
$T_n(q)$ in \eqref{eq:clt_pair_statistic} also has moments of all
orders for all sufficiently large $n$.
\end{lemma}

The proof is in Section~\ref{sec:proof_clt_pair_moments}.

\subsection{Covariance and normal limit}\label{sec:clt_covariance}

We determine the limiting covariance of the centred pair sums and
bound their higher-order cumulants. Together these results give the
joint normal limit used in the next subsection for the fitted
coefficients.

For a random variable $Y$ with $\E|Y|^r<\infty$, its ordinary
cumulant of order $r$ is
\[
 \operatorname{cum}_r(Y)
 :=\sum_{\mathcal P\in\mathfrak P_r}(-1)^{|\mathcal P|-1}(|\mathcal P|-1)!
 \prod_{B\in\mathcal P}\E[Y^{|B|}],
\]
where $\mathfrak P_r$ is the set of partitions of $\{1,\ldots,r\}$.

\begin{lemma}\label{lem:clt_connected_cumulants}
For each fixed bounded profile $q$ supported on $[0,S]$ and each
fixed integer $r\geq2$,
\begin{equation}\label{eq:clt_ordinary_cumulant}
 \left|\operatorname{cum}_r\{T_n(q)\}\right|
 \leq C_{r,q}L_n^{2(1-r)}h_n^{1-r}.
\end{equation}
\end{lemma}

The proof is in Section~\ref{sec:proof_clt_connected_cumulants}.

\begin{lemma}\label{lem:clt_pair_covariance}
For two fixed bounded profiles $q_1,q_2$ supported on $[0,S]$,
\begin{equation}\label{eq:clt_pair_covariance}
 L_n^2h_n\Cov\{T_n(q_1),T_n(q_2)\}
 \longrightarrow \frac{2u_0}{\lambda^2}
 \int_0^S q_1(t)q_2(t)\,dt .
\end{equation}
\end{lemma}

The proof is in Section~\ref{sec:proof_clt_pair_covariance}.

For a fixed profile $q$, write
$Z_n(q)=L_n\sqrt{h_n}\{T_n(q)-\E T_n(q)\}$.
By centring and \eqref{eq:clt_pair_covariance},
\[
 \operatorname{cum}_1\{Z_n(q)\}=0,\qquad
 \operatorname{cum}_2\{Z_n(q)\}=\Var\{Z_n(q)\}
 \longrightarrow \sigma_q^2
 :=\frac{2u_0}{\lambda^2}\int_0^S q(t)^2\,dt.
\]
For $r\geq3$, \eqref{eq:clt_ordinary_cumulant} gives
\[
 \left|\operatorname{cum}_r\{Z_n(q)\}\right|
 \leq C_{r,q}(L_n^2h_n)^{1-r/2}\longrightarrow0,
\]
since $L_n^2h_n\to\infty$. The ordinary moment-cumulant identity
therefore gives, for every integer $m\geq1$,
\[
 \E[Z_n(q)^m]
 =\sum_{\mathcal P\in\mathfrak P_m}
   \prod_{B\in\mathcal P}\operatorname{cum}_{|B|}\{Z_n(q)\}
 \longrightarrow
 \begin{cases}
  0, & m \text{ odd},\\
  \dfrac{(2k)!}{2^k k!}(\sigma_q^2)^k, & m=2k .
 \end{cases}
\]
Only partitions into pairs contribute to the limit, since the
first cumulant and all cumulants of order three or higher tend to zero.
These are the moments of $N(0,\sigma_q^2)$. For $\sigma_q^2>0$,
the normal law is determined by its moments, so the method of
moments gives $Z_n(q)\xrightarrow{\mathcal D}N(0,\sigma_q^2)$.
For $\sigma_q^2=0$, Chebyshev's inequality gives
$Z_n(q)\xrightarrow{\Pp}0$.

For any fixed profiles $q_1,\ldots,q_m$ and
$\boldsymbol b=(b_1,\ldots,b_m)^\top\in\R^m$, the profile
$\sum_{j=1}^m b_jq_j$ is bounded and supported on $[0,S]$. By linearity,
\[
 \sum_{j=1}^m b_j Z_n(q_j)
 =Z_n\!\left(\sum_{j=1}^m b_jq_j\right),
 \qquad
 \sigma_{\sum_j b_jq_j}^2=\boldsymbol b^\top\Sigma\boldsymbol b,
 \qquad
 \Sigma_{ij}=\frac{2u_0}{\lambda^2}\int_0^S q_i(t)q_j(t)\,dt .
\]
By the Cram\'er--Wold device, the scalar limits give the joint
pair-sum limit
\begin{equation}\label{eq:clt_pair_joint_limit}
 (Z_n(q_1),\ldots,Z_n(q_m))^\top
 \xrightarrow{\mathcal D} N_m(0,\Sigma).
\end{equation}
%

\subsection{Joint limit for the fitted coefficients}

We apply the joint pair-sum limit to the fitted intercept and
slope and show that estimating the intensity normaliser has a
negligible effect at their respective scales.

Multiplying the weighted least squares
coefficient matrix (Section~\ref{sec:origin_clt}) by $Z$ gives
$\sum_m d_{\nu m}z_m^r=\1_{\{\nu=r\}}$ for $\nu=0,1$ and
$r=0,\ldots,p$. The kernel moment conditions in
Assumption~\ref{ass:kernel_moments}(ii) give
$\int_0^S k_{c_Rz_m}(t)\,dt=1$ and
$\int_0^S t k_{c_Rz_m}(t)\,dt=c_Rz_m$. It follows from
\eqref{eq:origin_profiles} that
\begin{equation}\label{eq:clt_profile_moments}
 \int_0^S\ell_0(t)\,dt=1,\quad
 \int_0^S t\ell_0(t)\,dt=0,\quad
 \int_0^S\ell_1(t)\,dt=0,\quad
 \int_0^S t\ell_1(t)\,dt=1.
\end{equation}
In particular, if $b_0\ell_0+b_1\ell_1=0$ almost everywhere,
integration against $1$ and $t$ gives $b_0=b_1=0$. Hence their
Gram matrix $Q$ is positive definite.

Let $\widetilde{\boldsymbol\theta}_n$ be the fitted vector formed
using the deterministically normalized estimator $\widetilde u_n$ from Section~\ref{sm:rate_assumptions}. By
\eqref{eq:origin_profiles} and \eqref{eq:clt_pair_expectation},
\[
 \widetilde{\boldsymbol\theta}_n
 =\{T_n(\ell_0),h_n^{-1}T_n(\ell_1)\}^{\top},
 \qquad \E\widetilde{\boldsymbol\theta}_n=\boldsymbol m_n,
\]
where the entries of $\boldsymbol m_n$ are given in
\eqref{eq:origin_centres}. Applying the joint pair-sum limit
\eqref{eq:clt_pair_joint_limit} with $q_1=\ell_0$ and $q_2=\ell_1$ gives
\begin{equation}\label{eq:clt_deterministic_joint}
 \begin{pmatrix}L_nh_n^{1/2}&0\\0&L_nh_n^{3/2}\end{pmatrix}
 (\widetilde{\boldsymbol\theta}_n-\boldsymbol m_n)
 \xrightarrow{\mathcal D}N_2\left(0,\frac{2u_0}{\lambda^2}Q\right).
\end{equation}

For the estimated normaliser $\widehat\lambda_{2,n}$ defined in
Section~\ref{sec:edge_corrected_pcf}, \eqref{eq:clt_cumulant_mass} gives
\[
 \Var(N_n)=\lambda L_n^2+\int_{W_n^2}c^{(2)}(x,y)\,dx\,dy
 \leq L_n^2\left(\lambda+\sum_i\kappa_i\mu_i^2\right).
\]
Chebyshev's inequality gives
$N_n/L_n^2-\lambda=O_{\Pp}(L_n^{-1})$ and $\Pp(N_n<2)\to0$.
On $\{N_n\geq2\}$, $\lambda^2/\widehat\lambda_{2,n}
=1+O_{\Pp}(L_n^{-1})$ and
\[
 \widehat{\boldsymbol\theta}_n
 =\frac{\lambda^2}{\widehat\lambda_{2,n}}
   \widetilde{\boldsymbol\theta}_n.
\]
To control the effect of this factor on the centres, write
$u(a)=u_0+u_1a+O\{a\omega(a)\}$ near zero, with $\omega$
nondecreasing and tending to zero. Such a bound follows from
differentiability at zero. Substituting into \eqref{eq:origin_centres}
and using \eqref{eq:clt_profile_moments} gives
\begin{equation}\label{eq:clt_mean_bounds}
 |m_{0,n}-u_0|\leq Ch_n\omega(Sh_n),\qquad
 |m_{1,n}-u_1|\leq C\omega(Sh_n).
\end{equation}
In particular, both centres are bounded. Multiplying each by
$\lambda^2/\widehat\lambda_{2,n}-1$ gives errors of order
$O_{\Pp}(L_n^{-1})$, which become $O_{\Pp}(\sqrt{h_n})$ and
$O_{\Pp}(h_n^{3/2})$ on the respective scales in
\eqref{eq:clt_deterministic_joint}. Thus Slutsky's theorem gives
the first limit in \eqref{eq:origin_joint_clt} and
\begin{equation}\label{eq:clt_coefficient_orders}
 \begin{aligned}
  \Delta_{0,n}:=\widehat u_{0,n}-m_{0,n}
  &=O_{\Pp}\{L_n^{-1}h_n^{-1/2}\},\\
  \Delta_{1,n}:=\widehat u_{1,n}-m_{1,n}
  &=O_{\Pp}\{L_n^{-1}h_n^{-3/2}\}.
 \end{aligned}
\end{equation}
%

\subsection{Studentization and centring}

By \eqref{eq:clt_mean_bounds} and \eqref{eq:clt_coefficient_orders},
$\widehat u_{0,n}\to u_0$ in probability, since $h_n\to0$ and
$L_n\sqrt{h_n}\to\infty$. The proof of Theorem~\ref{thm:sumkappa}
gives $u_0-1=c_\mu C_0/\lambda>0$. Together with
$\Pp(N_n<2)\to0$, this implies that the event
$\{N_n\geq2,\widehat u_{0,n}>1\}$ has probability tending to one.
On this event, subtracting the centre in \eqref{eq:origin_centres}
from the estimator in \eqref{eq:kappatot_hat} gives
\begin{align*}
 \kappatothat-\kappa_n^\circ
 &=\frac{D\Delta_{1,n}}{(\widehat u_{0,n}-1)^2}\\
 &\quad+Dm_{1,n}
 \left\{\frac{1}{(\widehat u_{0,n}-1)^2}
       -\frac{1}{(m_{0,n}-1)^2}\right\}.
\end{align*}
Here $D$ is the area-scale shape factor from Section~\ref{sec:est_kappatot}.
The second term is $O_{\Pp}\{(L_n\sqrt{h_n})^{-1}\}$ by
\eqref{eq:clt_coefficient_orders}, because $m_{1,n}$ is bounded
and both denominators are bounded away from zero with probability
tending to one. After multiplication by $L_nh_n^{3/2}$, this
term is $O_{\Pp}(h_n)$, and the first term gives
\[
 L_nh_n^{3/2}(\kappatothat-\kappa_n^\circ)
 \xrightarrow{\mathcal D}
 N\left(0,\frac{2D^2u_0Q_{11}}{\lambda^2(u_0-1)^4}\right).
\]
Since $\widehat u_{0,n}\to u_0$ and
$\widehat\lambda_{2,n}\to\lambda^2$ in probability,
$L_n^2h_n^3\widehat s_{\kappa,n}^{\,2}$ in \eqref{eq:origin_se}
converges in probability to the variance in this display.
This gives the studentized limit in \eqref{eq:origin_joint_clt}.

Finally, \eqref{eq:clt_mean_bounds} and
$\kappatot=Du_1/(u_0-1)^2$ give
$|\kappa_n^\circ-\kappatot|\leq C\omega(Sh_n)$. On their respective
scales, the two coefficient biases and the intensity bias therefore
vanish if $L_nh_n^{3/2}\omega(Sh_n)\to0$. The centres in
\eqref{eq:origin_joint_clt} can then be replaced by the true
coefficients and intensity. By Lemma~\ref{lem:clt_sobolev},
$f_0\in H^2(\R^2)$ gives $\omega(a)=Ca$, for which the bias
condition is $L_nh_n^{5/2}\to0$.

\subsection{Proof of Lemma~\ref{lem:clt_sobolev}}\label{sec:proof_clt_sobolev}

\begin{proof}
For either coordinate vector $e_j$, the autocorrelation expansion in
Assumption~\ref{ass:phi0_smooth} gives
\[
 \left\|\frac{f_0(\cdot+te_j)-f_0}{t}\right\|_2^2
 =\frac{2\{C_0-\phi_0(|t|)\}}{t^2}\longrightarrow -C_2 .
\]
The difference quotients are therefore bounded in $L^2$. Testing a
weakly convergent subsequence against a smooth compactly supported
function identifies the weak limit as $\partial_j f_0$. Thus
$f_0\in H^1(\R^2)$. The Sobolev embedding in dimension two gives
$f_0\in L^r$ for $2\leq r<\infty$, and interpolation with
$\|f_0\|_1=1$ covers $1\leq r<2$. Rescaling by the fixed $s_i$ in
Assumption~\ref{ass:same_scale_family} gives the same integrability
for each $f_i$.

If $f_0\in H^2$, the fourth weak derivatives of its autocorrelation
are convolutions of square-integrable second derivatives and are
therefore continuous. The restriction to a line through the origin
is even and $C^4$, so $\phi_0(r)=C_0+C_2r^2/2+O(r^4)$. By
\eqref{eq:g_general}, $g$ has the same order of remainder. Substitution
of $r=\sqrt{a/\pi}$ in the definition of $u$ in
Section~\ref{sec:local_lnear_estimation_area_scale} gives the result.
\end{proof}
%

\subsection{Proof of Lemma~\ref{lem:clt_density_graph}}\label{sec:proof_clt_density_graph}

\begin{proof}
For each edge, choose a spanning tree containing it. List these
trees as $\mathcal T_1,\ldots,\mathcal T_m$, allowing repetitions.
If edge $e$ appears in $n_e$ trees, set $p_e=m/n_e$. Then
\[
 \prod_e f_e
 =\prod_{j=1}^m\left(\prod_{e\in\mathcal T_j}f_e^{p_e}\right)^{1/m},
\]
where each factor has the argument in the statement of the lemma.
H\"older's inequality bounds the integral by the product of the
tree integrals raised to the power $1/m$. In each tree, integrate
the leaves successively, leaving the fixed vertex until last. Each
edge then contributes $\int_{\R^2} f_e^{p_e}$, independently of its
shift. Collecting the factors over all trees gives
$\prod_e\|f_e\|_{p_e}$. These norms are finite by interpolation since
$1\leq p_e\leq m$.
\end{proof}
%

\subsection{Proof of Lemma~\ref{lem:clt_pair_moments}}\label{sec:proof_clt_pair_moments}

\begin{proof}
The first identity in \eqref{eq:clt_factorial_cumulants} follows
from the factorial cumulant formula for a single Neyman--Scott
component \citep[Examples~6.2(a) and 6.3(a)]{supp-daley2003} and additivity under
independent superposition. The second is the factorial
moment-cumulant identity \citep[eq.~(5.5.11)]{supp-daley2003}.
See also \citet{supp-jalilian2016higher}.

By H\"older's inequality and Lemma~\ref{lem:clt_sobolev},
$0\leq c^{(r)}\leq\sum_i\kappa_i\mu_i^r\|f_i\|_r^r<\infty$.
The partition sum then bounds $\rho_r$ at each fixed order.
For \eqref{eq:clt_cumulant_mass}, set $x_1=0$ in the first
identity and integrate first over $x_2,\ldots,x_r$. Each of those
integrals is one, and the remaining integral of $f_i(-y)$ over
$y$ is also one.

For a bounded Borel set $B$, put
$p_{i,B}(y)=\int_B f_i(x-y)\,dx$. For $t>0$,
\begin{align*}
 \log\E e^{tN(B)}
 &=\sum_i\kappa_i\int_{\R^2}
   [\exp\{\mu_i(e^t-1)p_{i,B}(y)\}-1]\,dy\\
 &\leq |B|\sum_i\kappa_i[\exp\{\mu_i(e^t-1)\}-1]<\infty.
\end{align*}
The equality follows from the Poisson exponential formula applied
first to the offspring and then to the parents. The inequality
uses $0\leq p_{i,B}\leq1$, $\int_{\R^2}p_{i,B}(y)\,dy=|B|$ and
convexity. Thus $N(B)$ has moments of all orders.

For all sufficiently large $n$, \eqref{eq:clt_translation} bounds
$e_n$ on the support of the rescaled $q$. Since $q$ is bounded
and the sum has at most $N(W_n)^2$ ordered pairs, we have
$|T_n(q)|\leq C_n N(W_n)^2$ for some finite deterministic $C_n$.
The count moment bound for $B=W_n$ gives the result.
\end{proof}
%

\subsection{Proof of Lemma~\ref{lem:clt_connected_cumulants}}\label{sec:proof_clt_connected_cumulants}

\begin{proof}
Write the windowed summand in \eqref{eq:clt_pair_statistic} as
\[
 \mathcal H_{n,q}(x,y)=\lambda^{-2}\1_{W_n}(x)\1_{W_n}(y)
 e_n(y-x)h_n^{-1}q\{\pi\|y-x\|^2/h_n\}.
\]
Arrange the $2r$ argument positions of $T_n(q)^r$ in $r$ rows, one
for each pair. A partition $\sigma$ identifies positions occupied
by the same observed point. The two positions in a row must belong
to different blocks. If there are $b$ blocks, let $\iota(j)$ be the
block containing position $j$. The Campbell formula integrates
over the $b$ distinct locations against $\rho_b$. Expanding
$\rho_b$ by \eqref{eq:clt_factorial_cumulants} gives terms of the form
\begin{equation}\label{eq:clt_diagram_integral}
 \int_{(\R^2)^b}
 \prod_{l=1}^r \mathcal H_{n,q}
 (x_{\iota(2l-1)},x_{\iota(2l)})
 \prod_{B\in\mathcal P}c^{(|B|)}(x_j:j\in B)\,dx_1\cdots dx_b ,
 \qquad \mathcal P\in\mathfrak P_b .
\end{equation}
Substitute the parent integral for each factorial cumulant.
In the resulting graph, each row joins its two observed vertices,
and each observed vertex is joined to the parent of its block in
$\mathcal P$. The row partitions in the ordinary cumulant formula that produce
this term are precisely those that keep each connected component
together. If there are $k$ components, the total coefficient is
\[
 \sum_{\tau\in\mathfrak P_k}(-1)^{|\tau|-1}(|\tau|-1)!
 =\1_{\{k=1\}}.
\]
It therefore suffices to bound the integrals for connected graphs.

Keep a spanning forest of the row edges. If the row edges have $j$ connected components on the $b$ observed vertices, the forest has $d=b-j$ edges, with $1\leq d\leq r$. Bound every translation weight by $CL_n^{-2}$ on the support of its kernel and bound each of the $r-d$ kernel factors outside the forest by $h_n^{-1}\|q\|_\infty$. Within each tree, use one observed location as an anchor and use the edge displacements for the other coordinates. This change of variables has Jacobian one.

For fixed displacements, every density factor is a function of the difference between an anchor and a parent, shifted by a sum of forest displacements. The graph of these factors is connected after contracting the row trees to their anchors. It has $b$ edges and no loops, since the anchors and parents are distinct vertices. Keep one anchor in $W_n$ and drop the window restrictions on the other observed points. Lemmas~\ref{lem:clt_density_graph}
and~\ref{lem:clt_sobolev} bound the integral over the other anchors and all parents uniformly in the displacements and the fixed anchor. Integrating the latter over $W_n$ contributes $L_n^2$. Each of the remaining $d$ kernel factors integrates by \eqref{eq:area_identity} to
\begin{equation}\label{eq:clt_profile_norms}
 \int_{\R^2} h_n^{-1}|q(\pi\|v\|^2/h_n)|\,dv
 =\int_0^S |q(t)|\,dt.
\end{equation}
Combining the bounds gives $C_{r,q}L_n^{2(1-r)}h_n^{d-r}$ for each connected term, which is at most $C_{r,q}L_n^{2(1-r)}h_n^{1-r}$ for $h_n\leq1$. The number of terms depends only on the fixed $r$ and $K$, giving \eqref{eq:clt_ordinary_cumulant}.
\end{proof}
%

\subsection{Proof of Lemma~\ref{lem:clt_pair_covariance}}\label{sec:proof_clt_pair_covariance}

\begin{proof}
The summand $\mathcal H_{n,q}$ from
Section~\ref{sec:proof_clt_connected_cumulants} is symmetric in $x,y$.
Grouping the ordered pairs by the number
of distinct points and applying the Campbell formula gives
\[
 \Cov\{T_n(q_1),T_n(q_2)\}=A_{2,n}+A_{3,n}+A_{4,n},
\]
where, with each $x_j$ integrated over $\R^2$,
\begin{align*}
 A_{2,n}
 &=2\int \mathcal H_{n,q_1}(x_1,x_2)\mathcal H_{n,q_2}(x_1,x_2)
       \rho_2(x_1,x_2)\,dx_1\,dx_2,\\
 A_{3,n}
 &=4\int \mathcal H_{n,q_1}(x_1,x_2)\mathcal H_{n,q_2}(x_1,x_3)
       \rho_3(x_1,x_2,x_3)\,dx_1\,dx_2\,dx_3,\\
 A_{4,n}
 &=\int \mathcal H_{n,q_1}(x_1,x_2)\mathcal H_{n,q_2}(x_3,x_4)
       \Delta_4(x_1,x_2,x_3,x_4)\,dx_1\,dx_2\,dx_3\,dx_4 .
\end{align*}
The factor two counts the two orientations of the repeated pair,
and the factor four counts the choices of the shared endpoint in
the two pairs. Subtracting $\E T_n(q_1)\E T_n(q_2)$ gives
\[
 \Delta_4(x_1,x_2,x_3,x_4)
 =\rho_4(x_1,x_2,x_3,x_4)-\rho_2(x_1,x_2)\rho_2(x_3,x_4).
\]
By \eqref{eq:clt_factorial_cumulants}, this difference retains exactly
the partitions with a block meeting both $\{1,2\}$ and $\{3,4\}$.

For $A_{2,n}$, set $v=x_2-x_1$ and use
$\rho_2(x_1,x_2)=\lambda^2g(\|v\|)$. Integration over $x_1$ gives
the overlap $|W_n\cap(W_n-v)|$, which cancels one of the two
translation weights by \eqref{eq:edge_unbiasedness}. Hence
\begin{align*}
 A_{2,n}
 &=\frac{2}{\lambda^2}\int_{\R^2}e_n(v)h_n^{-2}
       q_1(\pi\|v\|^2/h_n)q_2(\pi\|v\|^2/h_n)g(\|v\|)\,dv,\\
 L_n^2h_n A_{2,n}
 &=\frac{2}{\lambda^2}\int_0^S q_1(t)q_2(t)u(h_nt)\,dt
   +O(\sqrt{h_n}/L_n),
\end{align*}
by \eqref{eq:clt_translation} and \eqref{eq:area_identity}.
Continuity of $u$ at zero gives the limit in
\eqref{eq:clt_pair_covariance} for this term.

For $A_{3,n}$, use $x_1$ and the two displacements from $x_1$ as
integration variables. The density $\rho_3$ is bounded by
Lemma~\ref{lem:clt_pair_moments}. For $A_{4,n}$, use the displacements
$v=x_2-x_1$, $w=x_4-x_3$ and the difference $z=x_3-x_1$ between
the first points of the two pairs. By stationarity and the density
integral bound in Section~\ref{sec:proof_clt_connected_cumulants},
\[
 \sup_{v,w\in\R^2}\int_{\R^2}|\Delta_4(0,v,z,z+w)|\,dz\leq C.
\]
Indeed, after contracting the two pair edges, each retained
partition connects the two pair locations through a common parent
in the density integral. In both cases, retain $x_1\in W_n$ and
drop the other window restrictions. The $x_1$ integral contributes
$L_n^2$, the two translation weights contribute $O(L_n^{-4})$ on the
kernel supports, and each displacement integral gives the
corresponding profile norm by \eqref{eq:clt_profile_norms}. Thus
\[
 |A_{3,n}|+|A_{4,n}|
 \leq C L_n^{-2}\prod_{j=1}^2\int_0^S |q_j(t)|\,dt,
 \qquad
 L_n^2h_n\bigl(|A_{3,n}|+|A_{4,n}|\bigr)=O(h_n)\to0.
\]
\end{proof}

\end{document}